\documentclass{article}

\usepackage[table,dvipsnames]{xcolor}

\usepackage{lmodern}

\usepackage[margin=2.5cm]{geometry}
\usepackage[utf8]{inputenc}
\usepackage[T1]{fontenc}
\usepackage{scrbase}
\usepackage{microtype}
\usepackage[shortlabels]{enumitem}
\usepackage{etoolbox}
\usepackage{graphicx}
\usepackage{tabularx}
\usepackage{booktabs}
\usepackage{arydshln}
\usepackage{multirow}
\usepackage{makecell}
\usepackage{pdflscape}
\usepackage{authblk}

\usepackage[
backend=biber,
style=alphabetic,
maxnames=99,
backref=true
]{biblatex}
\usepackage{amsmath}
\usepackage{amssymb}
\usepackage{amsthm}
\usepackage{thmtools}
\usepackage{mathtools}
\usepackage{braket}

\usepackage{todonotes}
\usepackage{lipsum}

\usepackage{array}
\newcolumntype{Y}{>{\centering\arraybackslash}X}

\definecolor{betterblue}{RGB}{0, 110, 230}
\definecolor{bettergreen}{RGB}{164, 180, 43}

\usepackage[most]{tcolorbox}
\newtcolorbox{mybox}{
    colback=orange!10, colframe=orange!40, arc=4mm, boxrule=1pt,
    left=6pt, right=6pt, top=6pt, bottom=6pt,
    width=0.95\textwidth, center
}

\usepackage{hyperref}
\hypersetup{%
	pdftoolbar=false,
	pdfmenubar=false,
	colorlinks=true,
	urlcolor={OliveGreen},
	linkcolor={betterblue},
	citecolor={orange}
}
\usepackage[capitalise,noabbrev]{cleveref}

\theoremstyle{plain}
\newtheorem{theorem}{Theorem}[section]
\newtheorem*{theorem*}{Theorem}
\newtheorem{lemma}[theorem]{Lemma}
\newtheorem{proposition}[theorem]{Proposition}
\newtheorem{corollary}[theorem]{Corollary}
\newtheorem*{corollary*}{Corollary}
\newtheorem{conjecture}[theorem]{Conjecture}

\newtheorem*{question*}{Question}

\newtheorem*{conjecture*}{Conjecture}
\newtheorem{claim}{Claim}
\AtEndEnvironment{proposition}{\setcounter{claim}{0}}
\AtEndEnvironment{lemma}{\setcounter{claim}{0}}
\AtEndEnvironment{theorem}{\setcounter{claim}{0}}

\theoremstyle{definition}
\newtheorem{definition}[theorem]{Definition}

\newtheorem{remark}[theorem]{Remark}
\newtheorem{examplex}[theorem]{Example}
\newenvironment{example}
  {\pushQED{\qed}\examplex}
  {\popQED\endexamplex}

\newenvironment{subproof}[1][\proofname]{%
  \begin{proof}[#1]%
}{%
  \end{proof}%
}

\renewcommand{\epsilon}{\varepsilon}

\newcommand{\C}{\ensuremath{\mathbb{C}}}

\newcommand{\N}{\ensuremath{\mathbb{N}}}

\DeclareMathOperator{\End}{End}
\newcommand{\FdHilb}{\mathbf{FdHilb}}
\newcommand{\TFdHilb}{\mathbf{2FdHilb}}

\DeclareMathOperator{\id}{id}
\DeclareMathOperator{\Tr}{Tr}

\DeclareMathOperator{\img}{img}

\newcommand{\transpose}{^\mathsf{T}}
\newcommand{\adjoint}{^\dagger}
\newcommand{\inverse}{^{-1}}
\newcommand{\identity}{I}

\newcommand{\op}{^{\operatorname{op}}}

\newcommand{\IFF}{\Longleftrightarrow}

\newcommand{\Implies}{\Longrightarrow}

\newcommand{\abs}[1]{\lvert #1 \rvert}
\newcommand{\norm}[1]{\lVert #1 \rVert}
\newcommand{\Cstar}{C\ensuremath{^*}}

\newcommand{\Hilb}{\mathcal{H}}
\newcommand{\psubseteq}{\sqsubseteq}
\newcommand{\pproj}[1]{\widetilde{#1}}

\DeclareRobustCommand{\pltranspose}{^{\text{\reflectbox{$\Gamma$}}}}
\newcommand{\prtranspose}{^\Gamma}

\newcommand{\corstate}{\mathfrak{c}}

\newcommand{\argp}{-}

\newcommand{\lrangle}[1]{\langle #1 \rangle}

\makeatletter
\let\amsmath@bigm\bigm

\renewcommand{\bigm}[1]{%
  \ifcsname fenced@\string#1\endcsname
    \expandafter\@firstoftwo
  \else
    \expandafter\@secondoftwo
  \fi
  {\expandafter\amsmath@bigm\csname fenced@\string#1\endcsname}%
  {\amsmath@bigm#1}%
}

\newcommand{\DeclareFence}[2]{\@namedef{fenced@\string#1}{#2}}
\makeatother

\DeclareFence{\mid}{|} 

\makeatletter
\DeclareRobustCommand\ket[1]{%
  \@ifnextchar\bra{\k@t{#1}\!}{\k@t{#1}}%
}
\newcommand\k@t[1]{{|{#1}\rangle}}
\makeatother

\makeatletter
\newcommand{\vast}{\bBigg@{3}}
\newcommand{\Vast}{\bBigg@{4}}
\newcommand{\VVast}{\bBigg@{5}}
\newcommand{\VAST}{\bBigg@{6}}
\makeatother

\makeatletter
\patchcmd{\@maketitle}{\LARGE \@title}{\fontsize{19}{21.2}\selectfont\@title}{}{}
\makeatother

\usetikzlibrary{patterns, patterns.meta}

\input{./style/my_tikzit.sty}

\tikzstyle{myBlue}=[draw={rgb,255: red,25; green,132; blue,232}]
\tikzstyle{myBlueFill}=[fill={rgb,255: red,25; green,132; blue,232}]
\tikzstyle{myGreen}=[draw={rgb,255: red,164; green,180; blue,43}]
\tikzstyle{myPink}=[draw={rgb,255: red,208; green,12; blue,133}]
\tikzstyle{myPinkFill}=[fill={rgb,255: red,208; green,12; blue,133}]
\tikzstyle{myYellow}=[draw={rgb,255: red,255; green,160; blue,0}]
\tikzstyle{myYellowFill}=[fill={rgb,255: red,255; green,160; blue,0}]
\tikzstyle{myBrown}=[draw={rgb,255: red,173; green,100; blue,82}]
\tikzstyle{myBrownFill}=[fill={rgb,255: red,173; green,100; blue,82}]
\tikzstyle{myOrange}=[draw={rgb,255: red,245; green,124; blue,0}]
\tikzstyle{myOrangeFill}=[fill={rgb,255: red,245; green,124; blue,0}]
\tikzstyle{myPurple}=[draw={rgb,255: red,178; green,121; blue,219}]
\tikzstyle{myPurpleFill}=[fill={rgb,255: red,178; green,121; blue,219}]
\tikzstyle{myPlum}=[draw={rgb,255: red,123; green,31; blue,162}]
\tikzstyle{myPlumFill}=[fill={rgb,255: red,123; green,31; blue,162}]
\tikzstyle{myTeal}=[draw={rgb,255: red,0; green,151; blue,167}]
\tikzstyle{map}=[myBlue, fill=white, shape=circle, thick, tikzit category=maps, minimum size=20pt, inner sep=1pt, tikzit draw={rgb,255: red,25; green,132; blue,232}]
\tikzstyle{wmap}=[myBlue, fill=white, shape=rectangle, rounded corners=10pt, thick, tikzit category=maps, minimum size=20pt, inner sep=1pt, tikzit draw={rgb,255: red,25; green,132; blue,232}]
\tikzstyle{correlation}=[map, myPink, tikzit draw={rgb,255: red,208; green,12; blue,133}, tikzit category=games]
\tikzstyle{game}=[map, myPurple, tikzit draw={rgb,255: red,104; green,159; blue,56}, tikzit category=games]
\tikzstyle{q-func}=[map, myPink, tikzit draw={rgb,255: red,208; green,12; blue,133}, tikzit category=games]
\tikzstyle{frob}=[fill=white, tikzit draw=black, shape=circle, very thick, tikzit category=frobenius, minimum size=4pt, inner sep=0pt]
\tikzstyle{x-frob}=[frob, myYellow, tikzit draw={rgb,255: red,255; green,160; blue,0}, tikzit category=frobenius]
\tikzstyle{dark-x-frob}=[frob, myYellow, myYellowFill, tikzit fill={rgb,255: red,255; green,160; blue,0}, tikzit draw={rgb,255: red,255; green,160; blue,0}, tikzit category=frobenius]
\tikzstyle{y-frob}=[frob, myBrown, tikzit draw={rgb,255: red,173; green,100; blue,82}, tikzit category=frobenius]
\tikzstyle{xy-frob}=[frob, myOrange, ultra thick, tikzit draw={rgb,255: red,245; green,124; blue,0}, tikzit category=frobenius]
\tikzstyle{half-xy-proj}=[xy-frob, shape=rectangle, minimum size=6pt, tikzit draw={rgb,255: red,245; green,124; blue,0}, tikzit category=frobenius, tikzit fill=white, tikzit shape=rectangle]
\tikzstyle{comp-half-xy-proj}=[xy-frob, shape=rectangle, minimum size=6pt, tikzit draw={rgb,255: red,245; green,124; blue,0}, tikzit category=frobenius, diagonal strike, tikzit fill=white, tikzit shape=rectangle]
\tikzstyle{half-xy-proj-flipped}=[half-xy-proj, myOrangeFill, tikzit draw={rgb,255: red,245; green,124; blue,0}, tikzit category=frobenius, tikzit fill={rgb,255: red,245; green,124; blue,0}, tikzit shape=rectangle]
\tikzstyle{twisted-xy-proj}=[myOrange, left color=white, right color={rgb,255: red,245; green,124; blue,0}, tikzit draw={rgb,255: red,245; green,124; blue,0}, shape=rectangle, thin, tikzit category=frobenius, minimum size=8pt, inner sep=0pt, tikzit fill=white, tikzit shape=rectangle]
\tikzstyle{twisted-xy-proj-flipped}=[myOrange, right color=white, left color={rgb,255: red,245; green,124; blue,0}, tikzit draw={rgb,255: red,245; green,124; blue,0}, shape=rectangle, thin, tikzit category=frobenius, minimum size=8pt, inner sep=0pt, tikzit fill={rgb,255: red,245; green,124; blue,0}, tikzit shape=rectangle]
\tikzstyle{a-frob}=[frob, myPurple, tikzit draw={rgb,255: red,178; green,121; blue,219}, tikzit category=frobenius]
\tikzstyle{dark-a-frob}=[frob, myPurple, myPurpleFill, tikzit fill={rgb,255: red,178; green,121; blue,219}, tikzit draw={rgb,255: red,178; green,121; blue,219}, tikzit category=frobenius]
\tikzstyle{b-frob}=[frob, myBlue, tikzit draw={rgb,255: red,25; green,118; blue,210}, tikzit category=frobenius]
\tikzstyle{ab-frob}=[frob, myPlum, ultra thick, tikzit draw={rgb,255: red,123; green,31; blue,162}, tikzit category=frobenius]
\tikzstyle{half-ab-proj}=[ab-frob, shape=rectangle, minimum size=6pt, tikzit draw={rgb,255: red,123; green,31; blue,162}, tikzit category=frobenius, tikzit shape=rectangle]
\tikzstyle{comp-half-ab-proj}=[ab-frob, shape=rectangle, diagonal strike, minimum size=6pt, tikzit draw={rgb,255: red,123; green,31; blue,162}, tikzit category=frobenius, tikzit shape=rectangle]
\tikzstyle{half-ab-proj-flipped}=[half-ab-proj, myPlumFill, tikzit category=frobenius, tikzit draw={rgb,255: red,123; green,31; blue,162}, tikzit fill={rgb,255: red,123; green,31; blue,162}, tikzit shape=rectangle]
\tikzstyle{twisted-ab-proj}=[myPlum, left color=white, right color={rgb,255: red,123; green,31; blue,162}, tikzit draw={rgb,255: red,123; green,31; blue,162}, shape=rectangle, thin, tikzit category=frobenius, minimum size=8pt, inner sep=0pt, tikzit fill=white, tikzit shape=rectangle]
\tikzstyle{twisted-ab-proj-flipped}=[myPlum, right color=white, left color={rgb,255: red,123; green,31; blue,162}, shape=rectangle, thin, tikzit category=frobenius, minimum size=8pt, inner sep=0pt, tikzit draw={rgb,255: red,123; green,31; blue,162}, tikzit fill={rgb,255: red,123; green,31; blue,162}, tikzit shape=rectangle]
\tikzstyle{trap}=[fill=white, myPink, shape=trapezium, thick, tikzit shape=rectangle, trapezium left angle=90, trapezium right angle=70, minimum height=16pt, minimum width=16pt, inner sep=2pt, draw={rgb,255: red,25; green,132; blue,232}, tikzit category=maps]
\tikzstyle{conj}=[trap, trapezium left angle=70, trapezium right angle=90, tikzit draw={rgb,255: red,25; green,132; blue,232}, tikzit shape=rectangle, tikzit category=maps]
\tikzstyle{dagger}=[conj, shape border rotate=180, tikzit draw={rgb,255: red,25; green,132; blue,232}, tikzit shape=rectangle, tikzit category=maps]
\tikzstyle{transpose}=[trap, shape border rotate=180, tikzit draw={rgb,255: red,25; green,132; blue,232}, tikzit shape=rectangle, tikzit category=maps]
\tikzstyle{strap}=[fill=white, myPink, shape=trapezium, thick, tikzit shape=rectangle, trapezium left angle=90, trapezium right angle=70, draw={rgb,255: red,25; green,132; blue,232}, tikzit category=maps]
\tikzstyle{sconj}=[strap, trapezium left angle=70, trapezium right angle=90, tikzit draw={rgb,255: red,25; green,132; blue,232}, tikzit shape=rectangle, tikzit category=maps]
\tikzstyle{sdagger}=[sconj, shape border rotate=180, tikzit draw={rgb,255: red,25; green,132; blue,232}, tikzit shape=rectangle, tikzit category=maps]
\tikzstyle{stranspose}=[strap, shape border rotate=180, tikzit draw={rgb,255: red,25; green,132; blue,232}, tikzit shape=rectangle, tikzit category=maps]
\tikzstyle{wbra}=[myTeal, fill=white, tikzit draw={rgb,255: red,0; green,151; blue,167}, isosceles triangle,
    isosceles triangle apex angle=95, tikzit category=maps, shape border rotate=90, inner sep=0pt, minimum size=20pt]
\tikzstyle{bra}=[myTeal, fill=white, tikzit draw={rgb,255: red,0; green,151; blue,167}, regular polygon, regular polygon sides=3, tikzit category=maps, inner sep=0pt, minimum size=20pt]
\tikzstyle{bra_s}=[myTeal, fill=white, tikzit draw={rgb,255: red,0; green,151; blue,167}, regular polygon, regular polygon sides=3, tikzit category=maps, inner sep=-1.25pt, minimum size=20pt]
\tikzstyle{bra_xs}=[myTeal, fill=white, tikzit draw={rgb,255: red,0; green,151; blue,167}, regular polygon, regular polygon sides=3, tikzit category=maps, inner sep=-1.75pt, minimum size=20pt]
\tikzstyle{bra_xxs}=[myTeal, fill=white, tikzit draw={rgb,255: red,0; green,151; blue,167}, regular polygon, regular polygon sides=3, tikzit category=maps, inner sep=-3pt, minimum size=1pt]
\tikzstyle{ket}=[bra, shape border rotate=180, tikzit draw={rgb,255: red,0; green,151; blue,167}, tikzit category=maps]
\tikzstyle{wket}=[wbra, shape border rotate=270, tikzit draw={rgb,255: red,0; green,151; blue,167}, tikzit category=maps]
\tikzstyle{ket_s}=[{bra_s}, shape border rotate=180, tikzit draw={rgb,255: red,0; green,151; blue,167}, tikzit category=maps]
\tikzstyle{ket_xs}=[{bra_xs}, shape border rotate=180, tikzit draw={rgb,255: red,0; green,151; blue,167}, tikzit category=maps]
\tikzstyle{ket_xxs}=[{bra_xxs}, shape border rotate=180, tikzit draw={rgb,255: red,0; green,151; blue,167}, tikzit category=maps]
\tikzstyle{map_multi}=[myGreen, thick, shape=rectangle, tikzit draw={rgb,255: red,25; green,132; blue,232}, tikzit shape=rectangle, minimum width=1.5cm, tikzit category=maps]
\tikzstyle{small_map_multi}=[{map_multi}, minimum width=1cm, tikzit category=maps, shape=rectangle, tikzit draw={rgb,255: red,25; green,132; blue,232}]
\tikzstyle{proj}=[fill=white, shape=rectangle, tikzit category=maps, myGreen]
\tikzstyle{cket}=[bra, shape=cut triangle down, tikzit draw={rgb,255: red,0; green,128; blue,128}, apex angle=110, minimum width=.9cm]
\tikzstyle{cbra}=[cket, tikzit draw={rgb,255: red,0; green,128; blue,128}, shape=cut triangle up]
\tikzstyle{wcket}=[cket, apex angle=135, vertical offset=.8, minimum width=1.6cm]
\tikzstyle{wcbra}=[cbra, apex angle=135, vertical offset=0, minimum width=1.6cm]
\tikzstyle{ccket}=[cket, shape=cut triangle down alt, tikzit draw={rgb,255: red,0; green,128; blue,128}, tikzit shape=circle]
\tikzstyle{ccbra}=[cbra, shape=cut triangle up alt, tikzit draw={rgb,255: red,0; green,128; blue,128}, tikzit shape=circle]
\tikzstyle{idendo}=[fill=white, draw={black!80}, shape=circle, dashed, inner sep=0.1]
\tikzstyle{selfadj}=[trap, signal, signal pointer angle=120, signal to=east, fill=white, tikzit shape=rectangle, draw={rgb,255: red,25; green,132; blue,232}]
\tikzstyle{selfconj}=[trap, trapezium left angle=70, trapezium right angle=70, fill=white, tikzit shape=rectangle, draw={rgb,255: red,25; green,132; blue,232}]
\tikzstyle{selfadj-conj}=[selfadj, signal to=west, fill=white, tikzit draw=blue, tikzit shape=rectangle]
\tikzstyle{sym}=[trap, trapezium, trapezium left angle=110, trapezium right angle=70, fill=white, tikzit shape=rectangle, draw={rgb,255: red,25; green,132; blue,232}]
\tikzstyle{sselfconj}=[strap, trapezium left angle=70, trapezium right angle=70, fill=white, tikzit shape=rectangle, draw={rgb,255: red,25; green,132; blue,232}]
\tikzstyle{sselfconj-adj}=[strap, trapezium left angle=70, trapezium right angle=70, shape border rotate=180, fill=white, tikzit shape=rectangle, draw={rgb,255: red,25; green,132; blue,232}, tikzit draw={rgb,255: red,132; green,25; blue,232}]
\tikzstyle{pselfadj}=[selfadj, myGreen, tikzit draw={rgb,255: red,64; green,161; blue,0}, tikzit shape=rectangle]
\tikzstyle{pconjselfadj}=[selfadj, signal to=west, myGreen, tikzit draw={rgb,255: red,64; green,161; blue,0}, tikzit shape=rectangle]
\tikzstyle{pselfadjselfdual}=[tikzit draw={rgb,255: red,64; green,161; blue,0}, signal, signal pointer angle=120, signal to=east and west, fill=white, tikzit shape=circle, myGreen]
\tikzstyle{x-action}=[myOrange, fill=white, shape=rectangle, tikzit draw={rgb,255: red,245; green,124; blue,0}]
\tikzstyle{a-action}=[myPurple, fill=white, shape=rectangle, tikzit draw={rgb,255: red,178; green,121; blue,219}]
\tikzstyle{y-action}=[myBrown, fill=white, shape=rectangle, tikzit draw={rgb,255: red,173; green,100; blue,82}]

\tikzstyle{makesgaps}=[preaction={draw=white, line width=2.5pt}]
\tikzstyle{makeslargegaps}=[preaction={draw=white, line width=3.5pt}]
\tikzstyle{hilbert}=[-, myTeal, thick, tikzit draw={rgb,255: red,0; green,151; blue,167}]
\tikzstyle{hilbert2}=[-, myGreen, thick, tikzit draw={rgb,255: red,148; green,210; blue,75}]
\tikzstyle{x-wire}=[-, myYellow, very thick, tikzit draw={rgb,255: red,255; green,160; blue,0}]
\tikzstyle{x-gap-wire}=[-, makesgaps, myYellow, very thick, tikzit draw={rgb,255: red,255; green,160; blue,0}]
\tikzstyle{y-wire}=[-, myBrown, very thick, tikzit draw={rgb,255: red,173; green,100; blue,82}]
\tikzstyle{xy-wire}=[-, myOrange, line width=2pt, tikzit draw={rgb,255: red,245; green,124; blue,0}]
\tikzstyle{xy-gap-wire}=[-, makeslargegaps, myOrange, line width=2pt, tikzit draw={rgb,255: red,245; green,124; blue,0}]
\tikzstyle{a-wire}=[-, myPurple, very thick, tikzit draw={rgb,255: red,178; green,121; blue,219}]
\tikzstyle{a-gap-wire}=[-, makesgaps, myPurple, very thick, tikzit draw={rgb,255: red,178; green,121; blue,219}]
\tikzstyle{b-wire}=[-, myBlue, very thick, tikzit draw={rgb,255: red,25; green,118; blue,210}]
\tikzstyle{ab-wire}=[-, myPlum, tikzit draw={rgb,255: red,123; green,31; blue,162}, line width=2pt]
\tikzstyle{ab-gap-wire}=[-, makeslargegaps, myPlum, tikzit draw={rgb,255: red,123; green,31; blue,162}, line width=2pt]
\tikzstyle{hilbertnoarrow}=[-, tikzit draw={rgb,255: red,0; green,151; blue,167}, thick, myTeal]
\tikzstyle{dirwire}=[-]
\tikzstyle{wire}=[-]
\tikzstyle{dirwire02}=[-, tikzit draw=magenta]
\tikzstyle{invis}=[-, draw=none, tikzit draw={rgb,255: red,128; green,128; blue,128}]
\tikzstyle{z-wire}=[-, dashed, draw={rgb,255: red,64; green,64; blue,64}, very thick]
\tikzstyle{dir-a-wire}=[-, a-wire, tikzit draw={rgb,255: red,178; green,121; blue,219}]
\tikzstyle{dir-b-wire}=[-, b-wire, tikzit draw={rgb,255: red,25; green,118; blue,210}]
\tikzstyle{dir-x-wire}=[-, x-wire, tikzit draw={rgb,255: red,255; green,160; blue,0}]
\tikzstyle{dir-y-wire}=[-, y-wire, tikzit draw={rgb,255: red,173; green,100; blue,82}]
\tikzstyle{f-dir-a-wire}=[-, a-wire, tikzit draw={rgb,255: red,178; green,121; blue,219}]
\tikzstyle{f-dir-x-wire}=[-, x-wire, tikzit draw={rgb,255: red,255; green,160; blue,0}]
\tikzstyle{f-dir-y-wire}=[-, y-wire, tikzit draw={rgb,255: red,173; green,100; blue,82}]
\tikzstyle{b-dir-a-wire}=[-, a-wire, tikzit draw={rgb,255: red,178; green,121; blue,219}]
\tikzstyle{b-dir-x-wire}=[-, x-wire, tikzit draw={rgb,255: red,255; green,160; blue,0}]
\tikzstyle{b-dir-y-wire}=[-, y-wire, tikzit draw={rgb,255: red,173; green,100; blue,82}]

\input{./style/tikz_adjustments.sty}

\input{./style/shapes.tex}

\title{Quantum Homomorphisms from Perfect Correlations, and Other Games on Quantum Graphs}

\author[1,2]{Gian Luca Spitzer \thanks{\href{mailto:gian-luca.spitzer@u-bordeaux.fr}{gian-luca.spitzer@u-bordeaux.fr}}}
\affil[1]{LaBRI, Universit\'e de Bordeaux, CNRS, Bordeaux INP, UMR-5800, France}
\affil[2]{Laboratoire de Physique Th\'eorique, Universit\'e de Toulouse, CNRS, UPS, France}

\date{}

\begin{document}

  \maketitle

  \begin{abstract}
    We show that perfect correlations realised by quantum tensor strategies for the graph homomorphism game in the sense of Goldberg are in one-to-one correspondence with quantum homomorphisms in the sense of Musto, Reutter, and Verdon. This resolves an open problem by Goldberg (Quantum, 2026). We proceed by introducing natural modifications of the homomorphism game: the \emph{strong homomorphism game}, the \emph{subgraph game}, and the \emph{induced subgraph game}. 
    Like the homomorphism game, these games are played on quantum graphs $G$ and $H$. We show that deterministic winning strategies for the strong homomorphism game correspond to homomorphisms that additionally preserve non-edges, while winning strategies for the latter two correspond to injective homomorphisms witnessing respectively that $G$ is a subgraph or an induced subgraph of $H$. We also study quantum strategies of these games, and find that they yield natural quantisations of these notions. Subsequently, we show how the \emph{isomorphism game} may be extended to the quantum setting and show that perfect deterministic strategies correspond to classical isomorphisms of quantum graphs.
    Finally, we revisit the colouring game as a special case of the homomorphism game and show that perfect correlations realised by quantum tensor strategies are in one-to-one correspondence with quantum colourings in the sense of Brannan, Ganesan, and Harris (J. Math. Phys, 2022).
  \end{abstract}

  \tableofcontents
  \pagebreak

  \section{Introduction}
  Non-local games are a central tool to study both the power and the limitations of quantum entanglement. The idea is that two players, call them Alice and Bob, have to answer questions posed by a referee. The players are separated and are not allowed to communicate once they have received their questions. The valid answers are encoded by a rule function $\lambda \colon A \times B \times X \times Y \to \{0, 1\}$, such that $\lambda(a, b, x, y) = 1$ if it is valid for Alice to answer $a$ when receiving question $x$ and for Bob to answer $b$ when receiving $y$.  Although they are not allowed to communicate during the game, they may agree on a strategy beforehand. 

The strategies that the players may follow can be partitioned into three general classes. The first are \emph{local strategies}: Here, Alice and Bob do not have access to any additional resources, and their answers must be determined by local procedures. In the simplest case, such procedures are simply functions $X \to A$ and $Y \to B$. The players may also use randomised procedures, but by convexity such a strategy can never beat a deterministic one.
A class of strictly more powerful strategies is given by \emph{quantum strategies}. Here Alice and Bob share an entangled quantum state. Based on the questions they receive, they perform compatible measurements on the state and base their answers on the results of their respective measurements. These strategies subsume the local ones, but are generally strictly more powerful. This is famously illustrated by the \emph{CHSH game} \cite{chsh1969,cleve_2004_consequences}: In this game, the questions and answers are individual bits, and it is $\lambda_{\mathrm{CHSH}}(a, b, x, y) = 1$ if 
\begin{equation*}
  a + b = x \cdot y
\end{equation*}
in $\mathbb{F}_2$. The highest winning probability that can be achieved by classical players is $3/4$, while quantum players can achieve a winning probability of $\approx 0.85$. 
The most general form of strategies are the \emph{non-signalling} strategies. Here the only requirement is that no information is communicated between the players once the game starts. This is encoded as the requirement that $\sum_b p(a, b | x, y) =  \sum_b p(a, b | x, y')$ and $\sum_a p(a, b | x, y) =  \sum_a p(a, b | x', y)$. In other words, Alice's answers do not depend on Bob's questions and vice versa. It turns out that there exist non-signalling strategies that cannot be simulated by quantum strategies, and in particular that there exist games that Alice and Bob can win with probability $1$ with a non-signalling strategy but not with a quantum strategy \cite{popescu1994quantum}. 

\smallskip

In recent years, non-local games on \emph{graphs} have received particular attention. The first example of such a game was the \emph{colouring game}, formally introduced in \cite{cleve_2004_consequences}. Here the question sets consist of the vertices of a graph $G$, and the answer sets are both $\{1, \dots, k\}$ for some $k \in \N$. Given identical vertices, the players have to answer with the same number, and given vertices adjacent in $G$, they have to answer with different numbers. One may then show two central facts: (1) There exists a classical strategy that wins with probability $1$ if and only if $G$ is $k$-colourable; and (2) there exist graphs $G$ and $k \in \N$ such that there exists a quantum strategy that wins with probability $1$, but no classical strategy does. This motivates the definition of a new graph parameter, the \emph{quantum chromatic number} $\chi_q(G)$, defined as the smallest $k$ such that there exists a quantum strategy that wins the colouring game with probability $1$.\footnote{Some care is required to make this definition formal. The compatibility condition on measurements can take different forms of decreasing strictness, which in turn induce corresponding quantum chromatic numbers.}

This idea was then subsequently generalised to other graph theoretic notions. First, Man\v{c}inska and Roberson introduced the \emph{homomorphism game} \cite{mancinska_quantum_2016}, for which classical winning strategies capture the existence of a homomorphism $G \to H$. The colouring game is then recovered by letting $H = K_k$. In particular, this game then defines the weaker notion of a \emph{quantum homomorphism} $G \to_q H$. Similarly, considering $G = K_k$ defines a notion of \emph{quantum cliques} and correspondingly \emph{quantum independent sets}. Building on this, the authors of \cite{atserias_quantum_2019} then studied the \emph{isomorphism game}, resulting in a notion of \emph{quantum isomorphism} of graphs. 

These quantum notions of classical graphs have turned out to fit naturally into our existing knowledge of graphs. The quantum chromatic number turns out to naturally upper-bound the \emph{Lovász theta number} of a graph, while quantum homomorphisms provide a finer ordering than the classical homomorphism ordering \cite{mancinska_quantum_2016} under which the theta number is monotonic. Most surprisingly, quantum isomorphism turns out to be equivalent to having equal homomorphism counts from planar graphs \cite{mancinska2020planar}. In the same vein, \emph{non-signalling isomorphism}, the isomorphism notion induced by the existence of a winning non-signalling strategy, is equivalent to fractional isomorphism of graphs \cite{atserias_quantum_2019}, which is defined as the existence of a doubly stochastic matrix intertwining the adjacency operators. It corresponds to equal homomorphism counts from forests \cite{dell2018lovasz}.

\smallskip

Motivated by these elegant results, non-local games have attracted increasing interest in the area of \emph{quantum graph theory}. Quantum graphs are obtained when instead of quantising graph properties, we quantise the graph itself. They were introduced independently by Weaver \cite{weaver_quantum_2010} and Duan, Severini, and Winter \cite{duan_zero-error_2013} in the context of quantum metric spaces and quantum Shannon theory respectively. To define quantum graphs, the vertex set is replaced by a \Cstar-algebra $V$, called the \emph{quantum vertex set}, while the edges are encoded either by a linear adjacency operator $A \colon V \to V$ or a projector $E \colon V \otimes V \to V \otimes V$ encoding the edge relation. 
The challenge in defining non-local games on quantum graphs is that there is no longer a classical set of vertices. Instead, one has to define non-local games with quantum questions and answers. There exist various approaches to this problem in the literature: The rank-one and finite-rank projection games due to \cite{cooney2015rank} and \cite{crann_values_2023}, projection lattice quantum games \cite{todorov_quantum_2024}, or approaches based on quantum hypergraphs \cite{hoefer2025hypergraphs}. Some of these games, namely the projection lattice games and the \emph{quantum-to-classical homomorphism game} by Brannan, Ganesan, and Harris \cite{brannan_quantumclassical_2022}, have already been used to define non-local games on quantum graphs. 

The framework that we will be interested in are the quantum games by Goldberg \cite{goldberg_quantum_2026}. Goldberg's framework is much closer to the classical definitions than previous approaches. It achieves this by building on the categorical framework by Musto, Reutter, and Verdon \cite{musto_compositional_2018}, which provides quantisations of fundamental set-theoretic notions such as sets, functions, and relations. The quantum vertex sets of quantum graphs are instances of quantised sets in this sense. Based on this, classical strategies for a non-local game played on a quantum graph can simply be defined as classical functions on the quantum vertex set. Musto, Reutter, and Verdon's work moreover introduces a notion of ``entanglement-assisted'' functions, called \emph{quantum functions}, which for classical sets correspond precisely to the action of performing a quantum measurement based on the input and returning its result as an output. Quantum strategies are thus naturally defined in terms of these objects. 

Our goal in this paper is to explore Goldberg's framework more deeply. Importantly, we prove a missing link connecting quantum strategies for Goldberg's version of the homomorphism game to quantum homomorphisms in the sense of Musto, Reutter, and Verdon. To understand our result, we note that Goldberg's framework distinguishes between strategies themselves and the \emph{correlations} between answers they induce. A correlation that allows the players to win the game with probability $1$ is called \emph{perfect}. For quantum strategies this is a weaker condition than the strategy itself being perfect, as a perfect quantum strategy is required to induce a perfect correlation for any choice of shared quantum state. This presents an obstacle, as we are usually interested in the constraints a game imposes on strategies. To remedy this, we prove the following theorem.

\begin{theorem*}[\cref{thm:qcorsgiveqpstrats}, informal]
  Let $\Lambda$ be a game that is sufficiently classical. Let $\Phi$ be a quantum strategy for $\Lambda$ that induces a correlation $P$. If $P$ is perfect for $\Lambda$, then $\Phi$ is ``almost perfect'' for $\Lambda$.
\end{theorem*}

The theorem has the following corollary, which was conjectured in \cite{goldberg_quantum_2026}.

\begin{corollary*}[\cref{prop:homqcorsgiveqhoms}, informal]
  There is a winning quantum strategy for the homomorphism game $\Lambda_{G \to H}$ if and only if there exists a quantum homomorphism from $G$ to $H$.
\end{corollary*}

We then proceed to explore the landscape of Goldberg's non-local games. We show that the rule functions of games are often nicely interpretable: They can be written as a sum of terms which individually correspond to simple ``if-then statements'' describing which answers are valid based on properties of the questions that were asked. This allows us to easily modify the games: Adding an injectivity constraint turns the homomorphism game into the \emph{subgraph game}, while adding the requirement to preserve non-adjacency of the input vertices turns it into the \emph{strong homomorphism game}. We show that classical and quantum winning strategies for these games capture the corresponding properties of quantum graphs. The two games moreover combine by means of the \emph{commuting product} to form the \emph{induced subgraph game}. At the same time, we find that this approach falls short when trying to define an \emph{isomorphism game} for quantum graphs. The reason is that surjectivity a priori cannot be encoded in the rules of a non-local game. We get around this problem by closely translating the approach of \cite{atserias_quantum_2019}, resulting in an isomorphism game for quantum graphs. We show that the game recovers the correct notion of classical isomorphisms as defined by Musto, Reutter, and Verdon \cite{musto_compositional_2018}. We leave open whether quantum strategies for the game correspond to quantum isomorphisms. We expect this to be the case, but we show that the proof strategy based on our theorem breaks down. We conclude by studying the colouring game as a special case of the homomorphism game. We show that its quantum strategies correspond to quantum colourings in the sense of Brannan, Ganesan, and Harris \cite{brannan_quantumclassical_2022,ganesan_spectral_2023}, connecting Goldberg's colouring game to that of \cite{brannan_quantumclassical_2022} and extending a result in \cite{spitzer_unification_2026}.

\medskip

The paper is structured as follows. In \cref{sec:games}, we begin by recalling the central definitions of Musto, Reutter, and Verdon. We keep our exposition very brief and instead refer to their original paper and other treatments in the literature. We then proceed to recall Goldberg's framework of quantum games and its central results in detail. This leads us to the homomorphism game and our main theorem in \cref{ssec:homgame}. In \cref{sec:beyondhom}, we study quantum games beyond the homomorphism game. We begin in \cref{ssec:qsettheory} by introducing natural notions of injectivity and surjectivity for quantum functions, which we need for the subsequent definitions. In Sections \ref{ssec:injfuncgame} to \ref{ssec:isogame}, we introduce our new quantum games, each definition building on the previous, eventually culminating in the isomorphism game. \cref{ssec:colouring} treats the colouring game. Finally, in \cref{sec:conclusion} we summarise our findings and discuss open questions.

  \allowdisplaybreaks
  \section{Games on Quantum Graphs}\label{sec:games}
   We begin by recalling the fundamental notions of the quantum game framework by Goldberg. The framework is based on the graphical formalism for quantum sets and functions introduced by Musto, Reutter, and Verdon \cite{musto_compositional_2018}. In the interest of brevity, we refrain from formally introducing it here and instead refer to their original paper and the now ubiquitous expositions in the literature \cite{goldberg_quantum_2026,spitzer2026quantumgraphtheory,spitzer_unification_2026}. We nevertheless recall the most important definitions and fix some conventions, starting with quantum sets.

 \begin{definition}
   A \emph{quantum set} is given by a special symmetric $\dagger$-Frobenius monoid in $\FdHilb$.
 \end{definition}

 Viewing quantum sets as objects in a $\dagger$-compact category like $\FdHilb$ is what allows us to use string diagrams and graphical derivations as rigorous tools in proofs. Recall that in the graphical calculus, taking adjoints corresponds to mirroring the diagram across a horizontal axis, taking conjugates corresponds to mirroring across a vertical axis, and transposition corresponds to rotating the diagram by 180 degrees. For this reason, we will sometimes encode invariance under these operations in the symmetries of the shapes of boxes representing morphisms. For example, a self-adjoint map $f\colon X \to X$ and a self-conjugate map $x\colon \C \to X$ may be represented as 
 \begin{equation*}
   \begin{tikzpicture}
	\begin{pgfonlayer}{nodelayer}
		\node [style=selfadj] (0) at (0, 0) {$f$};
		\node [style=none] (1) at (0, 0.75) {};
		\node [style=none] (2) at (0, -0.75) {};
	\end{pgfonlayer}
	\begin{pgfonlayer}{edgelayer}
		\draw [style=x-wire] (2.center) to (0);
		\draw [style=x-wire, in=270, out=90] (0) to (1.center);
	\end{pgfonlayer}
\end{tikzpicture}
  \qquad\qquad\text{and}\qquad\qquad \begin{tikzpicture}
	\begin{pgfonlayer}{nodelayer}
		\node [style={ket_s}] (0) at (0, -0.25) {$\;x\;$};
		\node [style=none] (2) at (0, 0.5) {};
	\end{pgfonlayer}
	\begin{pgfonlayer}{edgelayer}
		\draw [style=x-wire] (0) to (2.center);
	\end{pgfonlayer}
\end{tikzpicture}

 \end{equation*}
 while general such maps would be represented as
 \begin{equation*}
   \begin{tikzpicture}
	\begin{pgfonlayer}{nodelayer}
		\node [style=trap] (0) at (0, 0) {$f$};
		\node [style=none] (1) at (0, -0.75) {};
		\node [style=none] (2) at (0, 0.75) {};
	\end{pgfonlayer}
	\begin{pgfonlayer}{edgelayer}
		\draw [style=x-wire] (1.center) to (0);
		\draw [style=x-wire] (0) to (2.center);
	\end{pgfonlayer}
\end{tikzpicture}
  \qquad\qquad\text{and}\qquad\qquad \begin{tikzpicture}
	\begin{pgfonlayer}{nodelayer}
		\node [style=cket] (0) at (0, -0.25) {$x$};
		\node [style=none] (1) at (0, 0.5) {};
	\end{pgfonlayer}
	\begin{pgfonlayer}{edgelayer}
		\draw [style=x-wire] (0) to (1.center);
	\end{pgfonlayer}
\end{tikzpicture}

 \end{equation*}
 respectively. To reduce visual clutter, we employ this notation sparingly and otherwise represent morphisms by circles.

 \smallskip

 Apart from $\dagger$-SSFMs in $\FdHilb$, quantum sets are equivalently given by finite-dimensional \Cstar-algebras. The two perspectives are complementary, and we will sometimes pass to the algebraic formalism if it makes proofs or statements cleaner. The validity of this correspondence is formalised by the following result due to Vicary. 

 \begin{proposition}[Theorem 4.7 in \cite{vicary_categorical_2011}]
   The category of finite-dimensional \Cstar-algebras is equal to the category of special symmetric $\dagger$-Frobenius monoids in $\FdHilb$. In particular, every $\dagger$-SSFM in $\FdHilb$ admits a norm that turns it into a \Cstar-algebra whose involution is represented by the conjugate functor. 
 \end{proposition}

Classical sets are recovered as the special commutative $\dagger$-Frobenius monoids, or equivalently as the finite-dimensional commutative \Cstar-algebras $\C^n$. Another central notion is that of a quantum function between quantum sets. 

 \begin{definition}
   Let $X$ and $Y$ be quantum sets and $\Hilb$ a finite-dimensional Hilbert space. A linear map $\varphi \colon \Hilb \otimes X \to Y \otimes \Hilb$ is called a \emph{quantum function}, in symbols $\varphi \colon X \to_\Hilb Y$, if
  \begin{equation*}
    \input{./diagrams/qfunc-comult.tikz} \qquad\qquad \input{./diagrams/qfunc-counit.tikz} \qquad\qquad \input{./diagrams/qfunc-real.tikz}\enspace.
  \end{equation*}
  If $\Hilb = \C$, we call $\varphi$ a \emph{classical function}.
 \end{definition}

  We will refer to the three properties as comultiplicativity, counitality, and reality respectively, even in the presence of a non-trivial Hilbert space wire.\footnote{In fact, this terminological shortcut can be made rigorous. Any quantum function $X \to_\Hilb Y$ can be turned into a classical function $X \otimes (\Hilb \otimes \Hilb^*) \to Y$, where the pair of pants map equips $\Hilb \otimes \Hilb^*$ with the structure of a $\dagger$-SSFM. We will use this fact implicitly at multiple points in this paper.}

  \subsection{Games} 

  We can now recall Goldberg's quantum games. Recall that a classical non-local game is defined by four sets $X, Y, A, B$---respectively one question and one answer set for each player---and a rule function $\lambda\colon A \times B \times X \times Y \to \{0, 1\}$ such that $\lambda(a, b, x, y) = 1$ if and only if the answers $a$ and $b$ are valid when given questions $x$ and $y$. The natural way to quantise this definition is to replace the question and answer sets by quantum sets, and the rule function by a linear map. To that end, note that a classical $\lambda$ can be represented as a $0$-$1$ valued matrix whose rows and columns are indexed by $A \times B$ and $X \times Y$ respectively. When viewing the sets as quantum sets by considering the commutative \Cstar-algebra spanned by their elements, such a matrix is then naturally seen as a linear map $X \otimes Y \to A \otimes B$. The nature of the matrix entries is captured by requiring that $\lambda$ be a Schur idempotent and real. This leads to the following definition.

  \begin{definition}[Definition 1.10 in \cite{goldberg_quantum_2026}]
    A \emph{game} $\Lambda$ with question set $X \otimes Y$ and answer set $A \otimes B$ is given by a linear map $\lambda\colon X \otimes Y \to A \otimes B$, called the \emph{rule function}, satisfying
    \begin{equation*}
      \input{./diagrams/game-schuridemp.tikz} \qquad\qquad\qquad \input{./diagrams/game-real.tikz}\enspace.
    \end{equation*}
    We denote the class of these games by $\mathfrak{G}(A, B | X, Y)$.
  \end{definition}

  The second object we need is an analogue of the players' strategies. Classically, a strategy is simply a procedure that given questions $x \in X$ and $y \in Y$ produces answers $a_x \in A$ and $b_y \in B$. It is \emph{perfect} if $\lambda(a_x, b_y, x, y) = 1$ for all $x \in X$, $y \in Y$. The procedure need not be deterministic. A natural candidate to represent strategies in our setting are quantum functions $X \otimes Y \to_\Hilb A \otimes B$.

  \begin{definition}[Definition 1.12 in \cite{goldberg_quantum_2026}]
    A \emph{strategy} for a game $\Lambda \in \mathfrak{G}(A, B | X, Y)$ is given by a quantum function $\varphi\colon X \otimes Y \to_\Hilb A \otimes B$.
  \end{definition}

  Strategies of this form represent a subclass of all possible strategies. In particular, if $A, B, X, Y$ are classical, then $\varphi$ represents a collection of projective measurements on $\Hilb$ indexed by $X \times Y$ with outcomes in $A \times B$, see \cite[Remark III.5]{musto_compositional_2018}. These strategies thus correspond to the players jointly performing the measurement corresponding to the input and answering with the measured outcome. However, as the term ``non-local'' suggests, we are interested in settings where the players are spacelike separated and cannot communicate. This restricts the measurements they can perform and results in the following classification of strategies.
  \pagebreak

  \begin{definition}[Definitions 1.28, 1.29, 1.31 in \cite{goldberg_quantum_2026}]
    A strategy $\varphi\colon X \otimes Y \to_\Hilb A \otimes B$ is called
    \begin{enumerate}
      \item a \emph{quantum commuting} strategy if there exist quantum functions $E \colon X \to_\Hilb A$ and $F \colon Y \to_\Hilb B$ such that
        \begin{equation*}
          \input{./diagrams/strat-qc.tikz} \qquad\quad\text{and}\quad\qquad \input{./diagrams/strat-qc-coh.tikz}
        \end{equation*}
      \item a \emph{quantum tensor strategy} if $\Hilb = \Hilb_A \otimes \Hilb_B$ and there exist quantum functions $E\colon X \to_{\Hilb_A} A$ and $F \colon Y \to_{\Hilb_B} B$ such that
        \begin{equation*}
          \input{./diagrams/strat-qt.tikz} 
        \end{equation*}
      \item a \emph{deterministic strategy} if there exist classical functions $E \colon X \to A$ and $F \colon Y \to B$ such that
        \begin{equation*}
          \input{./diagrams/strat-det.tikz}
        \end{equation*}
    \end{enumerate}
    In each case, the (quantum) functions $E, F$ are called the \emph{marginals} of the strategy.
  \end{definition}

  \begin{remark}
  As in the original paper, we will assume that the Hilbert space $\Hilb$ is always finite-dimensional. In this case it can be shown that passing from quantum tensor strategies to the more general quantum commuting strategies does not yield better strategies. For this reason, we will restrict our attention to quantum tensor and deterministic strategies.
  \end{remark}

  The condition that a strategy be perfect can be represented diagrammatically as follows.

  \begin{definition}[Definition 1.24 in \cite{goldberg_quantum_2026}]
    A strategy $\varphi$ for a game $\Lambda$ is called \emph{perfect} if 
    \begin{equation*}
      \input{./diagrams/strat-perfect.tikz}
    \end{equation*}
  \end{definition}

  \begin{example}\label{ex:repgame}
    The easiest example of a game is the \emph{repetition game} $\Lambda_{\text{rep}}$, whose rule function $\lambda_{\text{rep}}$ is the identity map. In order to win, the players have to simply repeat the question as their answer. Formally, a perfect deterministic strategy is given by the identity map, which follows from Schur idempotence of $\lambda_{\text{rep}}$.
  \end{example}

  Instead of looking at strategies explicitly, corresponding to the perspective of the players, one also often considers the perspective of the referee, which simply consists of the correlation matrix between questions and answers induced by the players' strategy. Classically, such a correlation matrix has rows indexed by $X \times Y$ and columns indexed by $A \times B$. It has non-negative entries and their rows sum to $1$ by the law of total probability. The quantum analogues of these notions are complete positivity and counitality respectively.

  \begin{definition}[Definition 1.18 in \cite{goldberg_quantum_2026}]
    A \emph{quantum set correlation}, or simply \emph{correlation}, is a completely positive counital map $X \otimes Y \to A \otimes B$.
  \end{definition}

  The correlation induced by a quantum strategy depends on the resource state of $\Hilb$. Given such a state $\psi$, the correlation \emph{realised by} $\varphi$ is given by
  \begin{equation}\label{eq:realisedcor}
    \input{./diagrams/corr-realised.tikz}
  \end{equation}
  That the resulting map is really a correlation is proved in \cite[Remark 1.21]{goldberg_quantum_2026}. Note that \cref{eq:realisedcor} implies that perfect deterministic strategies and correlations realised by deterministic strategies are represented by the same object. On the level of correlations, perfectness takes the following form.

  \begin{definition}[Definition 1.22 in \cite{goldberg_quantum_2026}]
    A correlation $P$ for a game $\Lambda$ is called \emph{perfect} if
    \begin{equation*}
      \input{./diagrams/corr-perfect.tikz}
    \end{equation*}
  \end{definition}

  \subsection{Synchronicity and Commuting Games}

  Two concepts of games will be of central importance in what follows. The first one is the \emph{commuting product} of games. 
  
  \begin{definition}[Definition 1.35 in \cite{goldberg_quantum_2026}]\label{def:commprod}
    Let $\Lambda_1$ and $\Lambda_2$ be games with the same question and answer set satisfying 
    \begin{equation*}
      \input{./diagrams/comm-games.tikz}
    \end{equation*}
    Then we denote the game whose rule function is given by the above product by $\Lambda_1 \star \Lambda_2$ and call it the \emph{commuting product} of games.
  \end{definition}
  
  \begin{remark}
    Note that non-commuting games, games whose commuting product is not defined, are a purely quantum phenomenon.
  \end{remark}

  As the next result shows, the commuting product acts as the logical \textsc{and} of games.

  \begin{proposition}[Proposition 1.36 in \cite{goldberg_quantum_2026}]\label{prop:commprodadd}
    Let $\Lambda_1, \Lambda_2$  be games for which $\Lambda_1 \star \Lambda_2$ is defined. Then $\varphi\colon X \otimes Y \to_\Hilb A \otimes B$ is a perfect strategy for $\Lambda_1 \star \Lambda_2$ if and only if $\varphi$ is a perfect strategy for both $\Lambda_1$ and $\Lambda_2$.
  \end{proposition}

  The second important concept are \emph{synchronous games}. Classically these are games where the players, in order to win, have to respond with the same answers when receiving the same questions. In the quantum setting, this idea is implemented in terms of the \emph{sharing map}
  \begin{equation*}
    \input{./diagrams/sharing.tikz}.
  \end{equation*}
  For classical sets, this is precisely the projector onto the diagonal of $X \times X$. The sharing map has a number of useful properties, which we recall next.
  
  \begin{lemma}[Lemma 2.3 in \cite{goldberg_quantum_2026}]
    The sharing map $\Delta\colon X \otimes X \to X \otimes X$ has the following properties.
    \begin{enumerate}
      \item Sharing the unit gives the cup state of $X \otimes X$, $\Delta \circ u = m\adjoint \circ u$,
      \item $\Delta$ is a projector, $\Delta^2 = \Delta\adjoint = \Delta$,
      \item $\Delta$ commutes with the right leg of multiplication, $\Delta \circ m = m \circ (\id \otimes \Delta)$.
    \end{enumerate}
  \end{lemma}

  Point 1 motivates us to represent the cup state on a thick wire by graphically absorbing the unit into the sharing map.
  \begin{equation*}
    \input{./diagrams/cup-state-thick-wire.tikz}
  \end{equation*}
  The cup state is a projection in $X \otimes X\op$ and thus has an orthogonal complement, which we denote correspondingly by
  \begin{equation*}
    \input{./diagrams/cup-state-comp-thick-wire.tikz}\enspace.
  \end{equation*}

We can now state the definition of synchronous games. For the notion of equal questions and answers to be meaningful, the question and answer sets must respectively coincide for the players. The only difference that arises in the quantum setting is that Bob's question and answer settings are given by the \emph{opposite} of Alice's quantum sets. The opposite of a quantum set $X$ is the quantum set $X\op$ which has the same underlying Hilbert space, but swapped multiplication and comultiplication. Since the underlying Hilbert spaces are the same, $\Delta$ is also a linear map $X \otimes X\op \to X \otimes X\op$, which enables the following definition.

  \begin{definition}[Definitions 2.4 and 2.7 in \cite{goldberg_quantum_2026}]
    A \emph{synchronous} game $\Lambda$ is a game in $\mathfrak{G}(A, A\op | X, X\op)$ satisfying 
    \begin{equation*}
      \input{./diagrams/game-sync.tikz}\enspace.
    \end{equation*}
    Similarly, correlations $P \colon X \otimes X\op \to A \otimes A\op$ and strategies $\varphi$ are called synchronous if respectively
    \begin{equation*}
      \input{./diagrams/corr-sync.tikz} \qquad\quad\text{and}\quad\qquad \input{./diagrams/strat-sync.tikz}\enspace.
    \end{equation*}
  \end{definition}

  As was shown in \cite[Proposition 2.5]{goldberg_quantum_2026}, this definition reduces to the established notion of synchronicity for classical non-local games as defined in \cite{paulsen_2016_estimating}. Synchronicity has very useful consequences.

  \begin{proposition}[Theorem 3.1, Corollary 3.2, Proposition 3.5 in \cite{goldberg_quantum_2026}]
    Let $\Lambda$ be a synchronous game. Then 
    \begin{enumerate}
      \item Perfect strategies for $\Lambda$ are synchronous,
      \item Perfect correlations for $\Lambda$ are synchronous,
      \item Whenever it is defined, $\Lambda \star \Lambda'$ is synchronous.
    \end{enumerate}
  \end{proposition}

  Synchronicity of correlations in turn imposes strong constraints on the marginals of realising strategies.

  \begin{proposition}[Theorem 3.14 in \cite{goldberg_quantum_2026}]\label{prop:qcsynccons}
    If a synchronous correlation is realised by a quantum commuting strategy with marginals $E\colon X \to_\Hilb A$ and $F\colon X\op \to_\Hilb A\op$ with respect to a resource state $\ket{\psi} \in \Hilb$, then it holds that
    \begin{equation*}
      \input{./diagrams/sync-strat-eq-marginal.tikz}
    \end{equation*}
  \end{proposition}

  A particularly useful resource state is the maximally entangled state, which corresponds to the cup state of $\Hilb$. In this case we obtain the following corollary.

  \begin{corollary}\label{cor:qtensorcorsmargconst}
    If a synchronous correlation is realised by a quantum tensor strategy with marginals $E\colon X \to_{\Hilb} A$ and $F\colon X\op \to_{\Hilb^*} A\op$ with respect to a cup state $\Hilb \otimes \Hilb^*$, then it holds that
    \begin{equation*}
      \input{./diagrams/sync-strat-qt-marginal.tikz}
    \end{equation*}
    \begin{proof}
      Clearly, a quantum tensor strategy is a quantum commuting strategy with marginals
      \begin{equation*}
        \input{./diagrams/strat-qt-marg-1.tikz} \qquad\quad\text{and}\qquad\quad \input{./diagrams/strat-qt-marg-2.tikz}
      \end{equation*}
      It thus follows from \cref{prop:qcsynccons} that 
      \begin{equation*}
        \input{./diagrams/cup-state-eq-margs.tikz}\enspace.
      \end{equation*}
      Bending down the left Hilbert space wire on the right-hand side to recover $F$ yields the result.
    \end{proof}
  \end{corollary}

  Observe that by reality of $E$, the term on the right-hand side is precisely its conjugate $\overline{E}$. 

  \subsection{Parallelisable Games}
  We will later see that many games of interest are of the particularly simple form 
  \begin{equation}\label{eq:nicegames}
    \lambda \enspace=\enspace \sum_{i}\enspace \input{./diagrams/nice-game-summand.tikz}
  \end{equation}
  where the $q_i$ are projections and the $p_i$ are projections satisfying $p_ip_j = \delta_{ij} p_i$. Clearly, any such map is a game: The constraint $p_i p_j = \delta_{ij} p_i$ annihilates the cross terms of $\lambda \star \lambda$, while the idempotence of the $p_i$ and $q_i$ ensures that the summands themselves are Schur idempotent. Reality follows summand-wise from the fact that the \Cstar-involution is given by the conjugate functor. 

  Games like this have a particularly nice interpretation. The projections $p_i$ may be seen as subsets of the question set, while the $q_i$ are subsets of the answer set. This idea can be made rigorous: For a game with question set $X \otimes Y$ and answer set $A \otimes B$, the $p_i$ correspond precisely to projective subsets $P_i \psubseteq X \otimes Y$ in the sense of \cite{spitzer_unification_2026} by letting $p_i = \pproj{P_i}$. Analogously, the $q_i$ correspond to $Q_i \psubseteq A \otimes B$. The condition $p_ip_j = \delta_{ij} p_i$ is equivalent to the $P_i$ being mutually disjoint \cite[Definition 3.16]{spitzer_unification_2026}. In order to win the game, the players must, when receiving a question in $P_i$, respond with an answer in $Q_i$. 

  An important subclass of these games are those for which $\sum_i p_i = \mathbf{1}$. In the language of projective subsets this means that the $P_i$ form a partition of $X \otimes Y$ \cite[Lemma 4.16]{spitzer_unification_2026}. These games correspond to \emph{fair} games, where the players have a way to win regardless of the question they receive. 

  \begin{example}
    An example of an \emph{unfair} game was given in \cite[Example 6.2]{goldberg_quantum_2026}. Its rule function is given by
    \begin{equation*}
      \lambda \enspace=\enspace\; \input{./diagrams/game-unfair-func.tikz} \enspace.
    \end{equation*}
    Given equal inputs, the players have to answer with equal outputs. However, there is no way for the players to win if they receive different inputs.
  \end{example}

  A natural question is whether we can characterise the games that can be written as in \cref{eq:nicegames}. The first observation is that all games on classical sets can be expressed in this way. Indeed, for classical sets, the rule function $\lambda$ can be expanded in the standard basis as a matrix $\breve{\lambda} \in \{0, 1\}^{\abs{X} \abs{Y} \times \abs{A} \abs{B}}$. We thus have
  \begin{equation*}
    \lambda \enspace=\enspace \sum_{ijkl} \enspace\breve{\lambda}_{ij, k\ell} \enspace \input{./diagrams/ijkl-exp.tikz}.
  \end{equation*}
  This is also clear in the subset interpretation: Choose the $P_i$ as the singleton subsets of the question set, and choose the corresponding $Q_i$ as the set of corresponding valid answers. It follows that games that cannot be written as in \cref{eq:nicegames} are a purely quantum phenomenon.

  We next introduce another property that is only violated in the non-classical setting.
  
  \begin{definition}\label{def:parallelisable}
    A game $\Lambda$ is called \emph{parallelisable} if
    \begin{equation*}
      \input{./diagrams/parallelisable-cond.tikz}\enspace.
    \end{equation*}
  \end{definition}

  Intuitively, the definition means that if we play two copies of the same game in parallel then it behaves as expected: For identical questions, any pair of valid answers will be valid. It is easily seen on an algebraic level why this is always the case for classical games. Indeed, we may pull the rule functions through the swap, which yields $(\lambda \otimes \lambda) \sigma m\adjoint$. Since the comultiplication of $\C^n$ is cocommutative, the two sides are equal. For the same reason, it is easy to see that there exist non-parallelisable games: On non-classical quantum sets, the comultiplication is not cocommutative and thus the repetition game of \cref{ex:repgame} is not parallelisable. It turns out that a game is parallelisable if and only if it can be written as in \cref{eq:nicegames}.
  
  \begin{proposition}\label{prop:nicegameschar}
    A game $\Lambda$ admits a decomposition as in \cref{eq:nicegames} if and only if it is parallelisable.
    \begin{proof}
      The forward direction is straightforward. We prove the backward direction. For brevity, let $S = X \otimes Y$ and $T = A \otimes B$, so $\lambda$ is a map $S \to T$. Since $\lambda$ is parallelisable, it satisfies
      \begin{equation}\label{eq:parcondmod}
        \input{./diagrams/parallelisable-cond-alt.tikz}\enspace, 
      \end{equation}
      where we simply moved $\lambda \otimes \lambda$ through the flip.

      Consider $\img \lambda$. Reality of $\lambda$ is equivalent to $\lambda$ being $*$-preserving, so it follows that $\img \lambda$ is $*$-closed. Choose a self-involutive orthonormal basis basis $t_1, \dots, t_k \in T$ of $\img \lambda$. Then there exist $s_1, \dots, s_k \in S$ such that we can write
      \begin{equation}\label{eq:lambdaexp}
        \lambda \quad=\quad \sum_{i = 1}^k \enspace \input{./diagrams/notnice-game-summand.tikz}.
      \end{equation}
      \cref{eq:parcondmod} now implies that the $s_i$ commute. Indeed, expanding the equation and coevaluating at $t_i \otimes t_j$ yields 
      \begin{equation*}
        \input{./diagrams/prop-par-char/sij-mult-swap.tikz} \quad=\quad \sum_{x, y = 1}^k \enspace \input{./diagrams/prop-par-char/parcond-exp.tikz} \quad=\quad \sum_{x, y = 1}^k \enspace \input{./diagrams/prop-par-char/parcond-exp-2.tikz} \quad=\quad \input{./diagrams/prop-par-char/sij-mult.tikz}
      \end{equation*}
      Moreover, by reality of $\lambda$ the $s_i$ satisfy $s_i^* = s_i$: We have 
      \begin{equation*}
        \begin{tikzpicture}
	\begin{pgfonlayer}{nodelayer}
		\node [style=cbra] (0) at (0, 0.15) {$s_i^*$};
		\node [style=none] (1) at (0, -0.6) {};
	\end{pgfonlayer}
	\begin{pgfonlayer}{edgelayer}
		\draw [style=xy-wire] (1.center) to (0);
	\end{pgfonlayer}
\end{tikzpicture}
 \quad=\quad \sum_{x = 1}^k\enspace \input{./diagrams/prop-par-char/reality.tikz} \quad=\quad \sum_{x = 1}^k\enspace \input{./diagrams/prop-par-char/reality-2.tikz} \enspace=\quad \begin{tikzpicture}
	\begin{pgfonlayer}{nodelayer}
		\node [style=cbra] (0) at (0, 0.15) {$s_i$};
		\node [style=none] (1) at (0, -0.6) {};
	\end{pgfonlayer}
	\begin{pgfonlayer}{edgelayer}
		\draw [style=xy-wire] (1.center) to (0);
	\end{pgfonlayer}
\end{tikzpicture}

      \end{equation*}
      since the \Cstar-involution is given by the conjugate functor.

      We can now consider the subalgebra generated by $\{s_1, \dots, s_k\}$. Since the $s_i$ are self-involutive and commute pairwise, the resulting algebra is a finite-dimensional commutative \Cstar-algebra. Consequently, it is isomorphic to $\C^n$ for some $n$. Let $p_1, \dots, p_n$ be the images of the standard basis under this isomorphism. Then the $p_i$ satisfy $p_ip_j = \delta_{ij} p_i$ and $p_i^* = p_i$ as desired. Now rewrite the $s_i$ in \cref{eq:lambdaexp} in terms of the $p_i$. Factoring then yields elements $q_1, \dots, q_n \in T$ such that
      \begin{equation}\label{eq:lambdarewr}
        \lambda \quad=\quad \sum_{i = 1}^n \enspace \input{./diagrams/sortofnice-game-summand.tikz}
      \end{equation}
      The $q_i$ must then be projections. Indeed, Schur idempotency implies 
      \begin{equation*}
        \input{./diagrams/prop-par-char/q-mult.tikz} \quad=\quad \sum_{x, y = 1}^n \enspace \input{./diagrams/prop-par-char/q-mult-2.tikz} \quad=\quad \sum_{x = 1}^n\enspace \input{./diagrams/prop-par-char/q-mult-3.tikz} \enspace=\quad \begin{tikzpicture}
	\begin{pgfonlayer}{nodelayer}
		\node [style=cket] (0) at (0, -0.325) {$q_x$};
		\node [style=none] (1) at (0, 0.425) {};
	\end{pgfonlayer}
	\begin{pgfonlayer}{edgelayer}
		\draw [style=ab-wire] (1.center) to (0);
	\end{pgfonlayer}
\end{tikzpicture}
\enspace.
      \end{equation*}
      Similarly, reality implies
      \begin{equation*}
        \begin{tikzpicture}
	\begin{pgfonlayer}{nodelayer}
		\node [style=cket] (0) at (0, -0.325) {$q_i^*$};
		\node [style=none] (1) at (0, 0.425) {};
	\end{pgfonlayer}
	\begin{pgfonlayer}{edgelayer}
		\draw [style=ab-gap-wire] (1.center) to (0);
	\end{pgfonlayer}
\end{tikzpicture}
 \quad=\quad \sum_{x = 1}^n \enspace \input{./diagrams/prop-par-char/q-real-2.tikz} \quad=\quad \sum_{x = 1}^n \enspace \input{./diagrams/prop-par-char/q-mult-3.tikz} \enspace=\quad \begin{tikzpicture}
	\begin{pgfonlayer}{nodelayer}
		\node [style=cket] (0) at (0, -0.325) {$q_x$};
		\node [style=none] (1) at (0, 0.425) {};
	\end{pgfonlayer}
	\begin{pgfonlayer}{edgelayer}
		\draw [style=ab-wire] (1.center) to (0);
	\end{pgfonlayer}
\end{tikzpicture}
\enspace.
      \end{equation*}
      Consequently, \cref{eq:lambdarewr} is a decomposition of $\lambda$ as in \cref{eq:nicegames}, which completes the proof.
    \end{proof}
  \end{proposition}

  \begin{remark}
    We can offer some explanation why parallelisability fails in general for quantum sets. While for classical sets, the comultiplication is indeed a copying map for the set elements, on genuinely quantum sets it will create entanglement between the two legs. The parallelisable games simply ignore the entangled part. This matches the characterisation of \cref{prop:nicegameschar}, given that the decomposition of \cref{eq:nicegames} is reminiscent of entanglement-breaking channels.
  \end{remark}

  \subsection{The Homomorphism Game}\label{ssec:homgame}

  So far we have only seen very simple examples of games. We have seen the repetition game, where the players simply have to repeat their questions, and an example of an unfair game for which no perfect strategies exist. In what follows, we will be interested in games played on quantum graphs. 

  \begin{definition}[cf. Definition V.1 in \cite{musto_compositional_2018}]\label{def:qgraphsadj}
    A \emph{quantum graph} is a tuple $(X, G)$, where $X$ is a quantum set, called the \emph{vertex set}, and $G\colon X \to X$ is a linear map, called the \emph{adjacency operator}, satisfying
    \begin{equation*}
      \input{./diagrams/adj-op-schur-idemp.tikz} \qquad\qquad\qquad \input{./diagrams/adj-op-real.tikz}\enspace.
    \end{equation*}
  \end{definition}

  Unless otherwise specified, we assume quantum graphs to be undirected and loopless. This corresponds to the conditions
  \begin{equation*}
    \input{./diagrams/adj-op-undirected.tikz} \qquad\qquad\qquad \input{./diagrams/adj-op-irreflexive.tikz}.
  \end{equation*}

  The above definitions quantise classical graphs and their properties by generalising the concept of an adjacency matrix. There exist other equivalent definitions. For a more comprehensive treatment, we refer the reader to \cite{musto_compositional_2018} or \cite{daws_quantum_2024}, here we only briefly recall the definitions we will need. Firstly, we can turn the adjacency operator into an element of $V(G) \otimes V(G)\op$ by bending wires, defining
  \begin{equation*}
    \input{./diagrams/adj-op-to-state.tikz}\enspace.
  \end{equation*}
  Schur idempotency and reality of $G$ translate to this element being a projection. Right multiplication by the state then yields a projector $V(G) \otimes V(G) \to V(G) \otimes V(G)$.
  \begin{equation*}
    \input{./diagrams/edge-proj-def.tikz}
  \end{equation*}
  It can be shown that this projector is a quantisation of the edge relation of a graph, see \cite[Proposition VII.1]{musto_compositional_2018}. In both cases, looplessness can be phrased in terms of the sharing map as
  \begin{equation*}
    \input{./diagrams/edge-proj-loopless.tikz} \qquad\quad\qquad
    \input{./diagrams/graph-state-loopless.tikz}.
  \end{equation*}

  An important definition to study the structure of quantum graphs are \emph{homomorphisms} and the more general \emph{quantum homomorphisms}. 

  \begin{definition}[Definition V.4 in \cite{musto_compositional_2018}]\label{def:qhoms}
    Let $G$ and $H$ be quantum graphs. A \emph{quantum homomorphism} $G \to_\Hilb H$ is given by a quantum function $\varphi\colon V(G) \to_\Hilb V(H)$ satisfying 
    \begin{equation*}
      \input{./diagrams/hom-cond-phi.tikz}.
    \end{equation*}
    If $\varphi$ is a classical function, then we simply call it a \emph{homomorphism} $G \to H$.
  \end{definition}

  It is not hard to verify that for classical $G$ and $H$, the definition of homomorphisms reduces to the standard notion of classical graph theory. Similarly, it was shown in \cite[Proposition V.7]{musto_compositional_2018} that quantum homomorphisms correspond precisely to perfect quantum strategies for the \emph{homomorphism game} introduced by Man\v{c}inska and Roberson \cite{mancinska_quantum_2016}.

  This brings us to the first game on quantum graphs that we will consider. In the classical setting, the homomorphism game is played on two graphs, $G$ and $H$. The players receive vertices of $G$ and have to answer with vertices in $H$. In order to win, the players' answers have to be compatible: when receiving the same vertex they need to answer with the same vertex, and if the input vertices were adjacent, then their responses must be adjacent vertices in $H$. As the name suggests, there exists a perfect deterministic strategy if and only if there exists a homomorphism $G \to H$. As Musto, Reutter, and Verdon have shown, there moreover exists a \emph{quantum} homomorphism from $G$ to $H$ if and only if the players can win using a quantum strategy. 

  A natural question is whether the homomorphism game and its winning strategies can be generalised to the quantum setting. The following definition was proposed by Goldberg.

  \begin{definition}[cf. Definition 5.2 in \cite{goldberg_quantum_2026}]\label{def:gamehom}
    The \emph{homomorphism game} $\Lambda_{G \to H}$ is given by
    \begin{equation*}
      \lambda_{G \to H} \quad=\quad \input{./diagrams/game-hom.tikz}
    \end{equation*}
  \end{definition}

  Observe that this is a close translation of the classical definition. The question and answer sets, classically the vertex sets of $G$ and $H$ respectively, have simply been replaced by the quantum vertex sets of the quantum graphs $G$ and $H$. It is also a parallelisable game, and can be interpreted in terms of subsets: The $G$ and $H$ states are respectively the subset of pairs of vertices adjacent in $G$ and $H$; the cup states, represented in terms of the sharing map, are the subset of pairs of equal vertices;\footnote{Classically, this is just the diagonal relation, and this can also be made rigorous in the quantum case, see \cite[Section 4.1]{spitzer_unification_2026}.} and the unit is simply all pairs of vertices. The rule function thus says that when given an edge in $G$, respond with an edge in $H$; and when given the same vertex, respond with equal vertices in $H$. Otherwise, respond with any two vertices in $H$.
  Goldberg showed that this game recovers classical homomorphisms between quantum graphs as desired.

  \begin{proposition}[Theorems 5.7 and 5.12 in \cite{goldberg_quantum_2026}]\label{prop:homgameclstratchar}
    There is a one-to-one correspondence between perfect deterministic strategies for the homomorphism game $\Lambda_{G \to H}$ and homomorphisms $G \to H$.
  \end{proposition}

  Naturally, the quantum strategies for $\Lambda_{G \to H}$ provide a notion of quantum homomorphisms between $G \to H$. A natural question, posed by Goldberg, is whether this notion is the same as the one in \cref{def:qhoms}. The answer to this question has remained elusive in the original paper, but it was shown that the notion obtained from non-local games must be the same or weaker than \cref{def:qhoms}.
  
  \begin{proposition}[Theorem 5.7 in \cite{goldberg_quantum_2026}]\label{prop:homgameqcharfwd}
    Let $G$ and $H$ be quantum graphs. For any quantum homomorphism $\varphi\colon G \to_\Hilb H$, the quantum tensor strategy $\varphi \otimes \overline{\varphi}$ realises a perfect correlation for $\Lambda_{G \to H}$ with respect to the cup state of $\Hilb$.
  \end{proposition}

  We prove here the converse direction, showing that the two notions are equivalent. This will be a corollary of the following theorem, which holds for all parallelisable games. 

  \begin{theorem}\label{thm:qcorsgiveqpstrats}
    Let $\Lambda \in \mathfrak{G}(A, B\op|X, Y\op)$ be a parallelisable game and $P$ be a perfect correlation for $\Lambda$ arising from a quantum tensor strategy with marginals $\varphi_1\colon X \to_\Hilb A$ and $\varphi_2 \colon Y\op \to_{\Hilb^*} B\op$ with respect to a cup state. Then the quantum function $\Phi\colon X \otimes Y \to_\Hilb A \otimes B$ defined as
    \begin{equation*}
      \input{./diagrams/thm-main/Phi-def.tikz}
    \end{equation*}
    satisfies  
    \begin{equation*}
      \input{./diagrams/Phi-cond.tikz}.
    \end{equation*}
    \begin{proof}
      By \cref{prop:nicegameschar}, the rule function $\lambda$ can be written as
      \begin{equation*}
        \lambda \enspace=\enspace \sum_{i = 1}^k\enspace \input{./diagrams/nice-game-summand.tikz}.
      \end{equation*}
      The condition that $P$ is perfect for $\Lambda$ then reads 
      \begin{equation*}
        \begin{tikzpicture}
	\begin{pgfonlayer}{nodelayer}
		\node [style=correlation] (0) at (0, 0) {$P$};
		\node [style=none] (1) at (0, 0.75) {};
		\node [style=none] (2) at (0, -0.75) {};
	\end{pgfonlayer}
	\begin{pgfonlayer}{edgelayer}
		\draw [style=xy-wire] (2.center) to (0);
		\draw [style=ab-wire] (0) to (1.center);
	\end{pgfonlayer}
\end{tikzpicture}
 \quad=\quad \sum_{i =1}^k \quad \input{./diagrams/thm-main/pgame-wincond-summand.tikz}.
      \end{equation*}
      Rearranging and passing to the thin-wire representation yields 
      \begin{equation*}
        0 \quad=\quad \sum_{i = 1}^k\enspace\input{./diagrams/thm-main/pgame-wincond-summand.tikz} \enspace-\enspace \begin{tikzpicture}
	\begin{pgfonlayer}{nodelayer}
		\node [style=correlation] (0) at (0, 0) {$P$};
		\node [style=none] (1) at (0, 0.75) {};
		\node [style=none] (2) at (0, -0.75) {};
	\end{pgfonlayer}
	\begin{pgfonlayer}{edgelayer}
		\draw [style=xy-wire] (2.center) to (0);
		\draw [style=ab-wire] (0) to (1.center);
	\end{pgfonlayer}
\end{tikzpicture}
 \quad=\quad \sum_{i = 1}^{k + 1} \enspace \input{./diagrams/thm-main/pgame-wincond-rewr-summand.tikz} \quad=\quad \sum_{i = 1}^{k + 1} \enspace \input{./diagrams/thm-main/pgame-wincond-rewr-summand-2.tikz}\enspace,
      \end{equation*}
      where we let $r_i = p_i$ and $s_i = q_i$ for all $i \in [k]$, $r_{k + 1} = u_X \otimes u_Y$ and $s_{k + 1} = - u_A \otimes u_B$.
      The last equality follows from the fact that the $r_i$ are self-involutive, and that the \Cstar-involution is represented in the categorical setting by comultiplying the unit and applying the adjoint of the element map to one of the legs, see \cite[Theorem II.6]{musto_compositional_2018} and \cite{vicary_categorical_2011}. By the Frobenius equations, this implies that left comultiplication by a self-involutive element is the same as left multiplication by the same element.
      Finally, plugging in the definition of $P$ in terms of the quantum tensor strategy and the resource state, we get
      \begin{equation*}
        \sum_{i = 1}^{k + 1} \enspace \input{./diagrams/thm-main/pgame-strat-cond.tikz} \enspace=\quad 0
      \end{equation*}
      By the same reasoning, we have to show that
      \begin{equation}\label{eq:qfuncgoalnonadj}
        \sum_{i = 1}^{k + 1} \enspace \input{./diagrams/thm-main/pgame-qfunc-cond.tikz} \quad=\quad 0.
      \end{equation}

      Taking the adjoint of both sides, this is equivalent to 
      \begin{equation}\label{eq:qfuncgoal}
        \sum_{i = 1}^{k + 1}\enspace \input{./diagrams/thm-main/pgame-qfunc-cond-adj.tikz} \quad=\quad 0
      \end{equation}
      for all $w \in A \otimes B\op$.
      For simplicity, let us denote $\psi_1 \coloneqq \varphi_1\adjoint$ and $\psi_2 \coloneqq \overline{\varphi_2}\adjoint$. Since $\varphi_1$ and $\overline{\varphi_2}$ are quantum functions, $\psi_1$ and $\psi_2$ are multiplicative. Using associativity, the summands hence satisfy 
      \begin{equation*}
        \input{./diagrams/qfunc-cond-rewr.tikz}
      \end{equation*}
      Consequently, when bending up the rightmost Hilbert space wire, \cref{eq:qfuncgoal} is precisely the action of the element
      \begin{equation*}
        \input{./diagrams/thm-main/w-elem.tikz} \quad\in\quad B(\Hilb) \otimes X \otimes Y\op \otimes B(\Hilb)\op
      \end{equation*}
      on the element
      \begin{equation*}
        \corstate_\Lambda \quad\coloneqq\quad \sum_{i = 1}^{k + 1}\enspace \input{./diagrams/thm-main/g-elem.tikz} \quad\in\quad \Hilb \otimes X \otimes Y\op \otimes \Hilb^*
      \end{equation*}
      where the action of $X \otimes Y\op$ on itself is given by the $\dagger$-SSFM multiplication, and the action of $B(\Hilb) \otimes B(\Hilb)\op$ on $\Hilb \otimes \Hilb^* \cong B(\Hilb)$ is given by sandwiching. It follows that for \cref{eq:qfuncgoal} to hold, it suffices that $\corstate_\Lambda = 0$.

      We show that $\norm{\corstate_\Lambda}^2 = 0$ and thus $\corstate_\Lambda = 0$. First, recall that $\corstate_\Lambda$ is a sum over the original $p_i, q_i$ defining $\Lambda$ minus the term corresponding to the correlation itself, for which $r_i$, $s_i$ are the units of $X \otimes Y$ and $A \otimes B$ respectively. Denote the sum term by $\corstate_\Lambda'$ and the correlation term by $\corstate_\Lambda''$. Then we have
      \begin{equation*}
        \norm{\corstate_\Lambda}^2 = \Tr [(\corstate_\Lambda' - \corstate_\Lambda'')^*(\corstate_\Lambda' - \corstate_\Lambda'')] = \Tr [\corstate_\Lambda'^* \corstate_\Lambda'] - \Tr  [\corstate_\Lambda'^* \corstate_\Lambda''] - \Tr [\corstate_\Lambda''^* \corstate_\Lambda'] + \Tr  [\corstate_\Lambda''^* \corstate_\Lambda''].
      \end{equation*}
      We derive the four terms individually. We begin with $\Tr [\corstate_\Lambda'^* \corstate_\Lambda']$. We have
      \allowdisplaybreaks
      \begin{equation*}
        \Tr [\corstate_\Lambda'^* \corstate_\Lambda'] \quad=\quad \input{./diagrams/thm-main/g-elem1-norm.tikz} \quad=\quad \sum_{i,j = 1}^k\enspace \input{./diagrams/thm-main/g-elem1-norm-2.tikz}
      \end{equation*}
        We can pull the $p_j^*$ around the trace, which annihilates the cross terms, since $p_i p_j^* = \delta_{ij} p_i$. We can also pull $\psi_1$ and $\psi_2$ around the trace and simplify using reality. The equation thus continues as
        \pagebreak
        \begin{equation*}
                                                           =\quad \sum_{i = 1}^k \input{./diagrams/thm-main/g-elem1-norm-3.tikz} \!\!=\quad \sum_{i = 1}^k \input{./diagrams/thm-main/g-elem1-norm-4.tikz} =\quad \sum_{i = 1}^k\enspace \input{./diagrams/thm-main/g-elem1-norm-5.tikz}.
      \end{equation*}
      where we used associativity and multiplicativity of $\psi_1, \psi_2$ to pull the multiplication down. The $q_i$ simplify since $q_iq_i^* = q_i$.
      Similarly, using the counitality of $\psi_1\adjoint$ and $\psi_2\adjoint$, we derive 
      \begin{equation*}
        \Tr [\corstate_\Lambda''^* \corstate_\Lambda'] \quad=\quad \sum_{i = 1}^k\quad \input{./diagrams/thm-main/g-elem2-norm.tikz} \quad=\quad \sum_{i = 1}^k \input{./diagrams/thm-main/g-elem2-norm-2.tikz} \enspace=\quad \sum_{i = 1}^k\enspace \input{./diagrams/thm-main/g-elem1-norm-5.tikz}.
      \end{equation*}
      Now observe that this term is real. Indeed, using reality of $\psi_1, \psi_2$ and the fact that $p_i$ and $q_i$ are self-involutive, we have 
      \begin{align*}
        \overline{\Tr [\corstate_\Lambda''^* \corstate_\Lambda']} \quad&=\quad \Tr [\corstate_\Lambda''^* \corstate_\Lambda']\adjoint\\
        &=\quad\sum_{i = 1}^k \input{./diagrams/thm-main/g-elem1-norm-adj.tikz} \enspace=\quad \sum_{i = 1}^k \input{./diagrams/thm-main/g-elem1-norm-real.tikz}\\
                                                                                                                                          &=\quad \sum_{i = 1}^k\enspace \input{./diagrams/thm-main/g-elem1-norm-real-2.tikz} \quad=\quad \sum_{i = 1}^k \input{./diagrams/thm-main/g-elem1-norm-real-3.tikz}\\
                                                                                                                                          &=\quad \Tr [\corstate_\Lambda''^* \corstate_\Lambda'].
      \end{align*}
       It follows that $\Tr [\corstate_\Lambda''^* \corstate_\Lambda'] = \overline{\Tr [\corstate_\Lambda'^* \corstate_\Lambda'']} = \Tr [\corstate_\Lambda'^* \corstate_\Lambda'']$.
      Finally, the remaining term is easily derived using counitality to be
      \begin{equation*}
        \Tr [\corstate_\Lambda''^* \corstate_\Lambda''] \quad=\quad \input{./diagrams/thm-main/g-elem3-norm.tikz}.
      \end{equation*}
      Putting the results together, we find that
      \begin{equation*}
        \norm{\corstate_\Lambda}^2 \enspace=\enspace \input{./diagrams/thm-main/g-elem3-norm.tikz} \enspace-\quad \sum_{i = 1}^k\enspace \input{./diagrams/thm-main/g-elem1-norm-5.tikz} \enspace= \input{./diagrams/thm-main/g-elem3-norm-rewr.tikz} \!-\quad \sum_{i = 1}^k\! \input{./diagrams/thm-main/g-elem1-norm-5-rewr.tikz}
      \end{equation*}
      But this is precisely the adjoint of
      \begin{equation*}
        \input{./diagrams/thm-main/g-elem3-adj.tikz} \!-\quad \sum_{i =1}^k \input{./diagrams/thm-main/g-elem1-adj.tikz}\;=\quad \begin{tikzpicture}
	\begin{pgfonlayer}{nodelayer}
		\node [style=correlation] (0) at (0, 0) {$P$};
		\node [style=ab-frob] (1) at (0, 0.875) {};
		\node [style=xy-frob] (2) at (0, -0.875) {};
	\end{pgfonlayer}
	\begin{pgfonlayer}{edgelayer}
		\draw [style=xy-wire] (2) to (0);
		\draw [style=ab-wire] (0) to (1);
	\end{pgfonlayer}
\end{tikzpicture}
 \quad-\quad \sum_{i = 1}^k\enspace\input{./diagrams/thm-main/pgame-wincond-summand-units.tikz}  \quad=\quad 0.
      \end{equation*}
    It follows that \cref{eq:qfuncgoal} and consequently \cref{eq:qfuncgoalnonadj} hold, which completes the proof.
    \end{proof}
  \end{theorem}

  \begin{remark}
  The result might look surprising, since it seems to claim that $\Phi$ is a perfect strategy for $\Lambda$. Perfect strategies have very strong consequences, in particular for synchronous games, see \cite[Remark 1.25 and Corollary 3.18]{goldberg_quantum_2026}. The nuance lies in the choice of opposite quantum sets in the type of $\Lambda$: it is not a valid strategy for $\Lambda$ since it is not a quantum function $X \otimes Y\op \to_\Hilb A \otimes B\op$. 
  \end{remark}

  \begin{remark}
    The reader might also wonder why we chose $\Lambda$ in $\mathfrak{G}(A, B\op | X, Y\op)$ instead of in $\mathfrak{G}(A, B | X, Y)$ in the statement of the theorem. This is merely for notational convenience. It allows us to expand the multiplication by the $p_i, q_i$ without any wires crossing. Clearly, this is done without loss of generality.
  \end{remark}

  Since the homomorphism game is parallelisable, it satisfies the conditions of \cref{thm:qcorsgiveqpstrats}. We thus obtain the following result, answering the question by Goldberg affirmatively.

  \begin{corollary}\label{prop:homqcorsgiveqhoms}
    A perfect correlation for the homomorphism game $\Lambda_{G \to H}$ arising from a quantum tensor strategy and a cup state gives rise to a quantum homomorphism $\varphi \colon G \to_\Hilb H$.
    \begin{proof}
      Let $P$ be a perfect correlation for the homomorphism game arising from a quantum tensor strategy and a cup state. The homomorphism game is in $\mathfrak{G}(V(H), V(H)\op | V(G), V(G)\op)$ and is synchronous, so by \cref{cor:qtensorcorsmargconst} the strategy's marginals are $\varphi\colon V(G) \to_\Hilb V(H)$ and $\overline{\varphi}\colon V(G)\op \to_{\Hilb^*} V(H)\op$. 
      By \cref{thm:qcorsgiveqpstrats}, we thus have
      \begin{equation}\label{eq:homthmcons}
        \begin{tikzpicture}
	\begin{pgfonlayer}{nodelayer}
		\node [style=q-func] (0) at (-3.875, -0.1) {$\varphi$};
		\node [style=q-func] (1) at (-2.875, 0.1) {$\varphi$};
		\node [style=none] (2) at (-2.875, 0.5) {};
		\node [style=none] (3) at (-3.875, 0.5) {};
		\node [style=none] (4) at (-3.875, -0.5) {};
		\node [style=none] (5) at (-2.875, -0.5) {};
		\node [style=map] (6) at (-1.375, 0) {$\lambda_{G \to H}$};
		\node [style=none] (7) at (-1.625, 0.25) {};
		\node [style=none] (8) at (-1.125, 0.25) {};
		\node [style=none] (9) at (-1.625, -0.25) {};
		\node [style=none] (10) at (-1.125, -0.25) {};
		\node [style=none] (11) at (-1.625, 0.5) {};
		\node [style=none] (12) at (-2.75, 1.25) {};
		\node [style=none] (13) at (-1.125, 0.5) {};
		\node [style=none] (14) at (-2, 1.25) {};
		\node [style=none] (15) at (-2.75, 1.75) {};
		\node [style=none] (16) at (-2, 1.75) {};
		\node [style=none] (17) at (-1.625, -0.5) {};
		\node [style=none] (18) at (-1.125, -0.25) {};
		\node [style=none] (19) at (-1.125, -0.5) {};
		\node [style=none] (20) at (-2, -1.25) {};
		\node [style=none] (21) at (-2.75, -1.25) {};
		\node [style=none] (22) at (-2.75, -1.75) {};
		\node [style=none] (23) at (-2, -1.75) {};
		\node [style=none] (24) at (-4.625, -1.5) {};
		\node [style=none] (25) at (-1.5, 1.75) {};
		\node [style=q-func] (26) at (1.375, -0.1) {$\varphi$};
		\node [style=q-func] (27) at (2.375, 0.1) {$\varphi$};
		\node [style=none] (28) at (2.375, 1.25) {};
		\node [style=none] (29) at (1.375, 1.25) {};
		\node [style=none] (30) at (1.375, -1.25) {};
		\node [style=none] (31) at (2.375, -1.25) {};
		\node [style=none] (32) at (0.75, -1.25) {};
		\node [style=none] (33) at (3.125, 1.25) {};
		\node [style=none] (34) at (0, 0) {=};
	\end{pgfonlayer}
	\begin{pgfonlayer}{edgelayer}
		\draw [style=x-wire] (5.center) to (1);
		\draw [style=x-wire] (4.center) to (0);
		\draw [style=a-wire] (0) to (3.center);
		\draw [style=a-wire] (1) to (2.center);
		\draw [style=a-wire] (7.center) to (11.center);
		\draw [style=a-wire, in=0, out=90] (11.center) to (12.center);
		\draw [style=a-wire, in=180, out=90] (3.center) to (12.center);
		\draw [style=a-wire] (8.center) to (13.center);
		\draw [style=a-wire, in=0, out=90] (13.center) to (14.center);
		\draw [style=a-wire, in=90, out=-180] (14.center) to (2.center);
		\draw [style=a-wire] (14.center) to (16.center);
		\draw [style=a-wire] (12.center) to (15.center);
		\draw [style=x-wire, in=-180, out=-90] (5.center) to (20.center);
		\draw [style=x-wire, in=-90, out=0] (20.center) to (19.center);
		\draw [style=x-wire] (19.center) to (10.center);
		\draw [style=x-wire] (17.center) to (9.center);
		\draw [style=x-wire, in=0, out=-90] (17.center) to (21.center);
		\draw [style=x-wire, in=-90, out=180] (21.center) to (4.center);
		\draw [style=x-wire] (23.center) to (20.center);
		\draw [style=x-wire] (22.center) to (21.center);
		\draw [style=hilbert, in=-150, out=90] (24.center) to (0);
		\draw [style=hilbert] (0) to (1);
		\draw [style=hilbert, in=-90, out=15] (1) to (25.center);
		\draw [style=x-wire] (31.center) to (27);
		\draw [style=x-wire] (30.center) to (26);
		\draw [style=a-wire] (26) to (29.center);
		\draw [style=a-wire] (27) to (28.center);
		\draw [style=hilbert, in=-150, out=90] (32.center) to (26);
		\draw [style=hilbert] (26) to (27);
		\draw [style=hilbert, in=-90, out=15] (27) to (33.center);
	\end{pgfonlayer}
\end{tikzpicture}

      \end{equation}
      Now it was shown in \cite[Proposition 5.11]{goldberg_quantum_2026} that $P$ is perfect for $\Lambda_{G \to H}$ if and only if 
      \begin{equation*}
        \begin{tikzpicture}
	\begin{pgfonlayer}{nodelayer}
		\node [style=correlation] (0) at (-1, 0) {$P$};
		\node [style=none] (1) at (-1.3, 0) {};
		\node [style=none] (2) at (-0.7, 0) {};
		\node [style=pselfadj] (3) at (-1, -0.875) {$E(G)$};
		\node [style=pselfadj] (4) at (-1, 0.875) {$E(H)$};
		\node [style=none] (5) at (-1.3, 1.5) {};
		\node [style=none] (6) at (-0.7, 1.5) {};
		\node [style=none] (7) at (-1.3, 0.625) {};
		\node [style=none] (8) at (-0.7, 0.625) {};
		\node [style=none] (9) at (-1.3, 1.125) {};
		\node [style=none] (10) at (-0.7, 1.125) {};
		\node [style=none] (11) at (-1.3, 0.625) {};
		\node [style=none] (12) at (-1.3, 0) {};
		\node [style=none] (13) at (-0.7, 0) {};
		\node [style=none] (14) at (-0.7, -0.625) {};
		\node [style=none] (15) at (-1.3, -0.625) {};
		\node [style=none] (16) at (-1.3, -1.125) {};
		\node [style=none] (18) at (-1.3, -1.5) {};
		\node [style=none] (19) at (-0.7, -1.5) {};
		\node [style=none] (20) at (-0.7, -1.125) {};
		\node [style=none] (42) at (0, 0) {=};
		\node [style=correlation] (43) at (1.05, 0) {$P$};
		\node [style=none] (44) at (0.75, 0) {};
		\node [style=none] (45) at (1.35, 0) {};
		\node [style=pselfadj] (46) at (1.05, -0.875) {$E(G)$};
		\node [style=none] (51) at (1.35, 1.5) {};
		\node [style=none] (54) at (0.75, 1.5) {};
		\node [style=none] (55) at (0.75, 0) {};
		\node [style=none] (56) at (1.35, 0) {};
		\node [style=none] (57) at (1.35, -0.625) {};
		\node [style=none] (58) at (0.75, -0.625) {};
		\node [style=none] (59) at (0.75, -1.125) {};
		\node [style=none] (60) at (0.75, -1.5) {};
		\node [style=none] (61) at (1.35, -1.5) {};
		\node [style=none] (62) at (1.35, -1.125) {};
	\end{pgfonlayer}
	\begin{pgfonlayer}{edgelayer}
		\draw [style=a-wire] (1.center) to (11.center);
		\draw [style=a-wire] (2.center) to (8.center);
		\draw [style=a-wire] (9.center) to (5.center);
		\draw [style=a-wire] (10.center) to (6.center);
		\draw [style=x-wire] (19.center) to (20.center);
		\draw [style=x-wire] (18.center) to (16.center);
		\draw [style=x-wire] (15.center) to (12.center);
		\draw [style=x-wire] (14.center) to (13.center);
		\draw [style=a-wire] (44.center) to (54.center);
		\draw [style=a-wire] (45.center) to (51.center);
		\draw [style=x-wire] (61.center) to (62.center);
		\draw [style=x-wire] (60.center) to (59.center);
		\draw [style=x-wire] (58.center) to (55.center);
		\draw [style=x-wire] (57.center) to (56.center);
	\end{pgfonlayer}
\end{tikzpicture}

      \end{equation*}
      The same reasoning shows that \cref{eq:homthmcons} is equivalent to
      \begin{equation*}
        \input{./diagrams/hom-cond-phi.tikz},
      \end{equation*}
      which is precisely the condition that $\varphi$ is a quantum homomorphism $G \to_\Hilb H$.
    \end{proof}
  \end{corollary}

  The converse of \cref{prop:homqcorsgiveqhoms} was already established in \cref{prop:homgameqcharfwd}, so we obtain the following correspondence.

  \begin{corollary}\label{cor:homqcorsqhomcor}
    There is a one-to-one correspondence between perfect correlations for the homomorphism game $\Lambda_{G \to H}$ arising from quantum tensor strategies with respect to a cup state and quantum homomorphisms $\varphi \colon G \to_\Hilb H$.
  \end{corollary}

  \pagebreak
  \section{Beyond the Homomorphism Game}\label{sec:beyondhom}
    Of course the homomorphism game is not the only game we can play on quantum graphs. Goldberg for example introduces the ``isomorphism game'' as the commuting product of the homomorphism game and its adjoint, and proceeds to show that perfect correlations arising from so called deterministic \emph{bistrategies} are in one-to-one correspondence with classical isomorphisms between quantum graphs. Here, we construct new games by making use of the interpretability of the graphical definitions of the rule function. We can add additional terms that naturally correspond to injectivity or preservation of non-edges of quantum graphs. By adding these terms to the homomorphism game, we obtain the \emph{subgraph game} and the \emph{strong homomorphism game}. Combining both yields the \emph{induced subgraph game}. We will see that the induced subgraph game is exactly what Goldberg calls the isomorphism game. This informs us why bistrategies are necessary in their setting to recover isomorphisms. We show that ordinary deterministic strategies witness induced subgraphs.

  \subsection{Prelude: Quantum Set Theory}\label{ssec:qsettheory}
  Before we look at extensions of the homomorphism game, we introduce some additional quantum set theoretic notions. In \cite{musto_compositional_2018}, the authors introduce the concept of \emph{quantum bijections}. 

  \begin{definition}[Definition IV.3 in \cite{musto_compositional_2018}]
    A quantum function $\varphi\colon X \to_\Hilb Y$ is called \emph{bijective}, or a \emph{quantum bijection} if 
    \begin{align*}
      \input{./diagrams/qfunc-mult.tikz} \qquad\quad\qquad \input{./diagrams/qfunc-unit.tikz}.
    \end{align*}
  \end{definition}

  A natural question is then what injective or surjective quantum functions should be. We follow the philosophy of \cite{musto_compositional_2018}: Our intuition is based on classical functions between classical sets. To obtain a definition on quantum sets, we simply relax the types of the wires. Finally, to turn the definition into a statement about quantum functions, we add a Hilbert space wire to the diagram in a suitable way. For injectivity, we obtain this way the following definition.

  \begin{definition}\label{def:inj}
    A quantum function $\varphi\colon X \to_\Hilb Y$ is called \emph{injective} if 
    \begin{equation*}
      \input{./diagrams/qfunc-injective.tikz}\enspace.
    \end{equation*}
  \end{definition}

  The idea behind the classical part of the diagram is that starting with two arbitrary elements and comparing them for equality should be the same as applying the injective function to both, and then checking for equality. Injectivity can be stated equivalently, albeit less suggestively, as follows.

  \begin{lemma}\label{lem:injqfunciso}
    Let $X$ and $Y$ be quantum sets and let $\varphi\colon X \to_\Hilb Y$ be a quantum function. Then $\varphi$ is injective if and only if the underlying map $\varphi \colon \Hilb \otimes X \to Y \otimes \Hilb$ is an isometry.
    \begin{proof}
      By the snake equations, the injectivity condition is equivalent to
      \begin{equation*}
        \input{./diagrams/qfunc-isometry-cap.tikz}\enspace.
      \end{equation*}
      Reality of quantum functions then yields the equivalent condition
      \begin{equation*}
        \input{./diagrams/qfunc-isometry.tikz}\enspace,
      \end{equation*}
      which says that $\varphi\colon \Hilb \otimes X \to Y \otimes \Hilb$ is an isometry.
    \end{proof}
  \end{lemma}

  It turns out that for classical functions between quantum sets, injectivity coincides with injectivity of the underlying $*$-cohomomorphisms, making the definition compatible with the existing literature, for example with \cite[Definition 3.1]{matsuda_algebraic_2024}.

  \begin{corollary}\label{cor:injclfuncsareinjcohoms}
    Let $\varphi \colon X \to Y$ be a classical function between quantum sets. Then $\varphi$ is injective in the sense of \cref{def:inj} if and only if it is injective as a $*$-cohomomorphism between \Cstar-algebras.
    \begin{proof}[Proof (Sketch)]
      The forward direction follows immediately from \cref{lem:injqfunciso}. For the backward direction, we recall that every finite-dimensional \Cstar-algebra decomposes as a direct sum of simple algebras. Given an injective $*$-cohomomorphism $\varphi\colon X \to Y$, its adjoint $\varphi\adjoint\colon Y \to X$ is a surjective $*$-homomorphism and thus a quotient map, which must send some of the direct summands to zero. Consequently $\varphi = (\varphi\adjoint)\adjoint$ must embed the summands of $X$ into $Y$, padding the remaining summands with zeros. Since multiplication is summand-wise, $\varphi$ is a (non-unital) $*$-homomorphism. The equation in \cref{def:inj} for a trivial $\Hilb$-wire then follows from multiplicativity and counitality of $\varphi$.
    \end{proof}
  \end{corollary}

  Another very useful lemma is that injectivity is moreover equivalent to $\varphi$ being multiplicative.
  
  \begin{lemma}\label{lem:injqfuncmult}
    Let $X$ and $Y$ be quantum sets and let $\varphi \colon X \to_\Hilb Y$ be a quantum function. Then $\varphi$ is injective if and only if
    \begin{equation*}
      \input{./diagrams/qfunc-mult.tikz} 
    \end{equation*}
    \begin{proof}
      By the snake equations, we have
      \begin{equation*}
        \input{./diagrams/inj-adding-caps.tikz}\enspace.
      \end{equation*}
      At the same time, it holds that
      \allowdisplaybreaks
      \begin{align*}
        \input{./diagrams/inj-implies-mult-pres-deriv-1.tikz} \quad&=\quad \input{./diagrams/inj-implies-mult-pres-deriv-2.tikz}\\
                                                     &=\quad \input{./diagrams/inj-implies-mult-pres-deriv-3.tikz}
      \end{align*}
      which completes the proof.
    \end{proof}
  \end{lemma}

  We will mostly be interested in injective functions, but for completeness we also propose a definition of surjective quantum functions.

  \begin{definition}\label{def:qfuncsurj}
    A quantum function $\varphi \colon X \to_\Hilb Y$ is called \emph{surjective} if
    \begin{equation*}
      \input{./diagrams/qfunc-surjective.tikz}
    \end{equation*}
    as elements in $Y \otimes B(\Hilb)$. 
  \end{definition}

  Note that when bending down the left Hilbert space wire, the equality case reduces to unitality. The intuition is again classical. For classical sets, positivity corresponds to entrywise positivity, so the diagram says that applying $\varphi$ to all elements of $X$ hits every element of $Y$ at least once. This definition is also compatible with the literature, in the sense that for classical functions between quantum sets, we recover surjectivity of $*$-cohomomorphisms. We only give a proof sketch, since this is not the focus of our work.

  \begin{lemma}
    Let $\varphi \colon X \to Y$ be a classical function between quantum sets. Then $\varphi$ is surjective in the sense of \cref{def:qfuncsurj} if and only if it is surjective as a $*$-cohomomorphism between \Cstar-algebras.
    \begin{proof}[Proof (Sketch)]
      The statement is equivalent to proving that the statement in \cref{def:qfuncsurj} holds if and only if the $*$-homomorphism $\varphi\adjoint\colon Y \to X$ is injective. Denote $\psi \coloneqq \varphi\adjoint$. Suppose the condition held but $\psi$ was not injective, that is there exists some non-zero $b \in \ker \psi$. By multiplicativity of $\psi$ we may assume without loss of generality that $b = b^*b \geq 0$. Then $0 = \Tr_X(\psi(b)) = \Tr_Y(b\varphi(\mathbf{1})) = \Tr_Y(b^{1/2} \varphi(\mathbf{1}_X) b^{1/2}) \geq \Tr_Y (b^{1/2}\mathbf{1}_Y b^{1/2}) = \Tr_Y(b) > 0$. Contradiction. For the converse, using multiplicativity of $\psi$ and symmetry of $X$, one shows that $\varphi(\mathbf{1})$ is central and thus equal to $\sum_i c_i p_i$, where the $p_i$ are the minimal central projections of $Y$. The $c_i$ can then be written as $\lrangle{p_i, \varphi(\mathbf{1})} / \lrangle{p_i, p_i} = \Tr \psi(p_i) / \Tr p_i = \dim \psi(p_i)X / \dim p_i Y$. At the same time, we have $\dim \psi(p_i)X \geq \dim \psi(p_iY) = \dim p_iY$, since $\psi(p_i Y)$ is contained in $\psi(p_i)X$ and $\psi$ is injective by assumption. It follows that $c_i \geq 1$, and thus $\varphi(\mathbf{1}_X) \geq \mathbf{1}_Y$.
    \end{proof}
  \end{lemma}

  Finally, we show that a quantum function is bijective if and only if it is both injective and surjective.

  \begin{proposition}\label{prop:injsurimpliesbij}
    A quantum function $\varphi \colon X \to_\Hilb Y$ is a quantum bijection if and only if it is injective and surjective.
    \begin{proof}
      By \cref{lem:injqfuncmult}, injectivity is equivalent to multiplicativity. Further, the equality case of the surjectivity inequality is just unitality, so every quantum bijection is surjective. This proves the forward direction. For the backward direction, observe that it follows from multiplicativity that 
      \begin{equation*}
        \input{./diagrams/unit-img-proj.tikz}.
      \end{equation*}
      This means that the left-hand side of the surjectivity condition is a projection. The only projection $\geq \mathbf{1} \otimes \id_\Hilb$ is $\mathbf{1} \otimes \id_\Hilb$ itself, so we must have equality. It follows that $\varphi$ is also unital and hence a quantum bijection.
    \end{proof}
  \end{proposition}

  \subsection{The Injective Function Game}\label{ssec:injfuncgame}
    Let us now turn our attention back to games. As a warmup, we consider the easiest synchronous game and show how we may naturally extend it. 

  \begin{definition}
    The \emph{function game} $\Lambda_\rightarrow$ is given by
    \begin{equation*}
      \lambda_\rightarrow \enspace=\quad \input{./diagrams/game-func.tikz}\enspace.
    \end{equation*}
  \end{definition}

  Note that $\lambda_\rightarrow$ is as in \cref{eq:nicegames}, so $\Lambda_\rightarrow$ is a parallelisable game. It is also readily seen to be synchronous and fair. Intuitively, the game requires that if Alice and Bob are given the same input, they must answer with the same output. In other words, Alice and Bob must have agreed on a function $X \to Y$. Observe that the function game intuitively imposes no constraints other than synchronicity and may thus be seen as the ``easiest'' synchronous game. This statement can be made rigorous as follows.

  \begin{proposition}[cf. Proposition 3.4 in \cite{goldberg_quantum_2026}]\label{prop:funcgameeasy}
    Let $\Lambda$ be an arbitrary synchronous game. Then $\Lambda$ commutes with $\Lambda_\rightarrow$ and $\Lambda \star \Lambda_\rightarrow = \Lambda$. In particular, any perfect correlation for $\Lambda$ is also a perfect correlation for $\Lambda_\rightarrow$.
  \end{proposition}

  It follows from \cref{prop:qcsynccons} that every synchronous correlation arising from a deterministic strategy is of the form
  \begin{equation*}
    \input{./diagrams/corr-det-sync.tikz}\enspace.
  \end{equation*}
  Consequently, any perfect correlation arising from deterministic strategies yields a function from the question set to the answer set, namely $E$. The converse is also not hard to show: every correlation of the above form is perfect for the function game.
  
  \begin{proposition}\label{prop:funcgameclcorresp}
    There is a one-to-one correspondence between perfect correlations for the function game $\Lambda_\rightarrow$ arising from deterministic strategies and classical functions $X \to A$.
    \begin{proof}
      It remains to show that for all $E \colon X \to A$,
      \begin{equation*}
        \input{./diagrams/corr-det-sync.tikz}\enspace.
      \end{equation*}
      is a perfect correlation for $\Lambda_\rightarrow$. First, we show that $P$ is synchronous. Indeed, we have
      \begin{equation*}
        \input{./diagrams/ee-sync.tikz}.
      \end{equation*}
      We then get
      \begin{equation*}
        \input{./diagrams/sp-boxbox.tikz} \quad+\quad \input{./diagrams/sp-cboxunit.tikz} \quad=\quad \input{./diagrams/func-game-deriv.tikz} 
      \end{equation*}
      as desired.
    \end{proof}
  \end{proposition}

  We have seen that perfect correlations for the function game are in one-to-one correspondence with classical functions or quantum functions depending on whether the correlation is realised by a deterministic or a quantum tensor strategy. Moreover, by \cref{prop:funcgameeasy}, this is the case for any synchronous game $\Lambda$. The additional constraints that $\Lambda$ imposes will then correspond to additional properties of the functions. To illustrate this idea, we introduce the following game.

  \begin{definition}
    The \emph{injective function game} $\Lambda_{\hookrightarrow}$ is given by
    \begin{equation*}
      \lambda_{\hookrightarrow} \enspace=\quad \input{./diagrams/game-inj-func.tikz}\enspace.
    \end{equation*}
  \end{definition}

  Again, $\lambda_{\hookrightarrow}$ is as in \cref{eq:nicegames}, so the injective function game is a parallelisable game.
   The first summand captures synchronicity: given the same input, the players must answer with the same output, just as for the ordinary function game. The second summand captures the injectivity: given different inputs, the players must answer with different outputs. Compare this with the function game, where on different inputs the players may answer with arbitrary outputs.
   
   As noted above, perfect correlations for the injective function game arising from deterministic strategies will correspond to a subclass of classical functions. As one would hope, this class is precisely the class of injective classical functions.

   \begin{proposition}\label{prop:injfuncgameclcorresp}
   There is a one-to-one correspondence between perfect deterministic strategies for the injective function game $\Lambda_{\hookrightarrow}$ and injective classical functions $X \to A$.
   \begin{proof}
     Firstly, $P$ is perfect for $\Lambda_{\hookrightarrow}$ if and only if
     \begin{align*}
       \begin{tikzpicture}
	\begin{pgfonlayer}{nodelayer}
		\node [style=correlation] (0) at (0, 0) {$P$};
		\node [style=none] (1) at (0, 0.75) {};
		\node [style=none] (2) at (0, -0.75) {};
	\end{pgfonlayer}
	\begin{pgfonlayer}{edgelayer}
		\draw [style=xy-wire] (2.center) to (0);
		\draw [style=ab-wire] (0) to (1.center);
	\end{pgfonlayer}
\end{tikzpicture}
 \quad&=\quad \input{./diagrams/sp-boxbox.tikz} \enspace+\enspace \input{./diagrams/sp-unitunit.tikz} \enspace-\enspace \input{./diagrams/sp-boxunit.tikz} \enspace-\enspace \input{./diagrams/sp-unitbox.tikz} \enspace+\enspace \input{./diagrams/sp-boxbox.tikz}\\
                                  &=\quad \input{./diagrams/p-boxbox.tikz} \enspace+\enspace \begin{tikzpicture}
	\begin{pgfonlayer}{nodelayer}
		\node [style=correlation] (0) at (0, 0) {$P$};
		\node [style=none] (3) at (0, 1.375) {};
		\node [style=none] (4) at (0, -1.375) {};
	\end{pgfonlayer}
	\begin{pgfonlayer}{edgelayer}
		\draw [style=xy-wire] (4.center) to (0);
		\draw [style=ab-wire] (0) to (3.center);
	\end{pgfonlayer}
\end{tikzpicture}
 \enspace-\enspace \input{./diagrams/p-boxunit.tikz} \enspace-\enspace \input{./diagrams/p-unitbox.tikz} \enspace+\enspace \input{./diagrams/p-boxbox.tikz}
     \end{align*}
     Cancelling the terms with sharing and rearranging yields
     \begin{equation*}
       \input{./diagrams/p-unitbox.tikz} \quad=\quad \input{./diagrams/p-boxbox.tikz}
     \end{equation*}
     which by synchronicity implies that $P$ commutes with the sharing map. 
     This is equivalent to $E$ being injective. Indeed, plugging in counits at the top, we get
     \begin{equation*}
       \begin{tikzpicture}
	\begin{pgfonlayer}{nodelayer}
		\node [style=q-func] (0) at (1.625, 0.375) {$E$};
		\node [style=q-func] (1) at (0.875, 0.375) {$E$};
		\node [style=none] (5) at (1.625, 0.125) {};
		\node [style=none] (6) at (0.875, 0.125) {};
		\node [style=none] (7) at (1.25, -0.25) {};
		\node [style=none] (8) at (1.25, -0.525) {};
		\node [style=none] (9) at (1.625, -0.9) {};
		\node [style=none] (10) at (0.875, -0.9) {};
		\node [style=a-frob] (11) at (0.875, 0.975) {};
		\node [style=a-frob] (12) at (1.625, 0.975) {};
		\node [style=q-func] (13) at (-0.875, -0.375) {$E$};
		\node [style=q-func] (14) at (-1.625, -0.375) {$E$};
		\node [style=none] (15) at (-0.875, -0.125) {};
		\node [style=none] (16) at (-1.625, -0.125) {};
		\node [style=none] (17) at (-1.25, 0.25) {};
		\node [style=none] (18) at (-1.25, 0.5) {};
		\node [style=a-frob] (19) at (-0.875, 1) {};
		\node [style=a-frob] (20) at (-1.625, 1) {};
		\node [style=none] (21) at (-0.875, -0.875) {};
		\node [style=none] (22) at (-1.625, -0.875) {};
		\node [style=none] (23) at (0, 0) {=};
		\node [style=x-frob] (26) at (3.875, 0.675) {};
		\node [style=x-frob] (27) at (3.125, 0.675) {};
		\node [style=none] (28) at (3.5, 0.175) {};
		\node [style=none] (29) at (3.5, -0.2) {};
		\node [style=none] (30) at (3.875, -0.575) {};
		\node [style=none] (31) at (3.125, -0.575) {};
		\node [style=x-frob] (32) at (5.5, 0.375) {};
		\node [style=none] (33) at (5.5, 0.125) {};
		\node [style=none] (34) at (5.875, -0.25) {};
		\node [style=none] (35) at (5.125, -0.25) {};
		\node [style=q-func] (36) at (-3.375, 0) {$E$};
		\node [style=q-func] (37) at (-4.125, 0) {$E$};
		\node [style=none] (38) at (-3.375, 0.25) {};
		\node [style=none] (39) at (-4.125, 0.25) {};
		\node [style=none] (40) at (-3.75, 0.625) {};
		\node [style=a-frob] (41) at (-3.75, 0.875) {};
		\node [style=none] (44) at (-3.375, -0.625) {};
		\node [style=none] (45) at (-4.125, -0.625) {};
		\node [style=none] (46) at (-2.5, 0) {=};
		\node [style=none] (47) at (2.5, 0) {=};
		\node [style=none] (48) at (4.5, 0) {=};
	\end{pgfonlayer}
	\begin{pgfonlayer}{edgelayer}
		\draw [style=x-wire, in=-90, out=0] (7.center) to (5.center);
		\draw [style=x-wire, in=-90, out=180] (7.center) to (6.center);
		\draw [style=x-wire] (1) to (6.center);
		\draw [style=x-wire] (0) to (5.center);
		\draw [style=x-wire] (8.center) to (7.center);
		\draw [style=x-wire, in=180, out=90] (10.center) to (8.center);
		\draw [style=x-wire, in=0, out=90] (9.center) to (8.center);
		\draw [style=a-wire] (1) to (11);
		\draw [style=a-wire] (0) to (12);
		\draw [style=a-wire, in=90, out=0] (17.center) to (15.center);
		\draw [style=a-wire, in=90, out=180] (17.center) to (16.center);
		\draw [style=a-wire] (14) to (16.center);
		\draw [style=a-wire] (13) to (15.center);
		\draw [style=a-wire] (18.center) to (17.center);
		\draw [style=a-wire, in=180, out=-90] (20) to (18.center);
		\draw [style=a-wire, in=0, out=-90] (19) to (18.center);
		\draw [style=x-wire] (21.center) to (13);
		\draw [style=x-wire] (22.center) to (14);
		\draw [style=x-wire, in=-90, out=0] (28.center) to (26);
		\draw [style=x-wire, in=-90, out=180] (28.center) to (27);
		\draw [style=x-wire] (29.center) to (28.center);
		\draw [style=x-wire, in=180, out=90] (31.center) to (29.center);
		\draw [style=x-wire, in=0, out=90] (30.center) to (29.center);
		\draw [style=x-wire] (33.center) to (32);
		\draw [style=x-wire, in=180, out=90] (35.center) to (33.center);
		\draw [style=x-wire, in=0, out=90] (34.center) to (33.center);
		\draw [style=a-wire, in=90, out=0] (40.center) to (38.center);
		\draw [style=a-wire, in=90, out=180] (40.center) to (39.center);
		\draw [style=a-wire] (37) to (39.center);
		\draw [style=a-wire] (36) to (38.center);
		\draw [style=a-wire] (41) to (40.center);
		\draw [style=x-wire] (44.center) to (36);
		\draw [style=x-wire] (45.center) to (37);
	\end{pgfonlayer}
\end{tikzpicture}

     \end{equation*}
     Conversely, by \cref{lem:injqfuncmult} an injective classical function is multiplicative, so we get
     \begin{equation*}
      \begin{tikzpicture}
	\begin{pgfonlayer}{nodelayer}
		\node [style=q-func] (0) at (2.625, 0.375) {$E$};
		\node [style=q-func] (1) at (1.875, 0.375) {$E$};
		\node [style=none] (2) at (2.625, 0.125) {};
		\node [style=none] (3) at (1.875, 0.125) {};
		\node [style=none] (4) at (2.25, -0.25) {};
		\node [style=none] (5) at (2.25, -0.525) {};
		\node [style=none] (6) at (2.625, -0.9) {};
		\node [style=none] (7) at (1.875, -0.9) {};
		\node [style=none] (8) at (1.875, 0.875) {};
		\node [style=none] (9) at (2.625, 0.875) {};
		\node [style=q-func] (10) at (-1.875, -0.375) {$E$};
		\node [style=q-func] (11) at (-2.625, -0.375) {$E$};
		\node [style=none] (12) at (-1.875, -0.125) {};
		\node [style=none] (13) at (-2.625, -0.125) {};
		\node [style=none] (14) at (-2.25, 0.25) {};
		\node [style=none] (15) at (-2.25, 0.5) {};
		\node [style=none] (16) at (-1.875, 0.875) {};
		\node [style=none] (17) at (-2.625, 0.875) {};
		\node [style=none] (18) at (-1.875, -0.875) {};
		\node [style=none] (19) at (-2.625, -0.875) {};
		\node [style=none] (20) at (1, 0) {=};
		\node [style=none] (23) at (0.375, -0.875) {};
		\node [style=none] (24) at (-0.375, -0.875) {};
		\node [style=none] (25) at (0, -0.5) {};
		\node [style=none] (26) at (0, 0.5) {};
		\node [style=none] (27) at (0.375, 0.875) {};
		\node [style=none] (28) at (-0.375, 0.875) {};
		\node [style=q-func] (29) at (0, 0) {$E$};
		\node [style=none] (30) at (-1, 0) {=};
	\end{pgfonlayer}
	\begin{pgfonlayer}{edgelayer}
		\draw [style=x-wire, in=-90, out=0] (4.center) to (2.center);
		\draw [style=x-wire, in=-90, out=180] (4.center) to (3.center);
		\draw [style=x-wire] (1) to (3.center);
		\draw [style=x-wire] (0) to (2.center);
		\draw [style=x-wire] (5.center) to (4.center);
		\draw [style=x-wire, in=180, out=90] (7.center) to (5.center);
		\draw [style=x-wire, in=0, out=90] (6.center) to (5.center);
		\draw [style=a-wire] (1) to (8.center);
		\draw [style=a-wire] (0) to (9.center);
		\draw [style=a-wire, in=90, out=0] (14.center) to (12.center);
		\draw [style=a-wire, in=90, out=180] (14.center) to (13.center);
		\draw [style=a-wire] (11) to (13.center);
		\draw [style=a-wire] (10) to (12.center);
		\draw [style=a-wire] (15.center) to (14.center);
		\draw [style=a-wire, in=180, out=-90] (17.center) to (15.center);
		\draw [style=a-wire, in=0, out=-90] (16.center) to (15.center);
		\draw [style=x-wire] (18.center) to (10);
		\draw [style=x-wire] (19.center) to (11);
		\draw [style=x-wire, in=90, out=0] (25.center) to (23.center);
		\draw [style=x-wire, in=90, out=180] (25.center) to (24.center);
		\draw [style=a-wire, in=180, out=-90] (28.center) to (26.center);
		\draw [style=a-wire, in=0, out=-90] (27.center) to (26.center);
		\draw [style=x-wire] (25.center) to (29);
		\draw [style=a-wire] (29) to (26.center);
	\end{pgfonlayer}
\end{tikzpicture}

     \end{equation*}  
     as desired.
   \end{proof}
 \end{proposition}

 Since $\Lambda_{\hookrightarrow}$ is parallelisable, \cref{thm:qcorsgiveqpstrats} applies. We can thus lift \cref{prop:injfuncgameclcorresp} to quantum strategies.

 \begin{proposition}\label{prop:injgameqcorchar}
    There is a one-to-one correspondence between perfect correlations for the injective function game arising from quantum tensor strategies with respect to a cup state and injective quantum functions $X \to_\Hilb A$.
    \begin{proof}
      Since $\Lambda_{\hookrightarrow}$ is synchronous, the correlation has marginals $\varphi$ and $\overline{\varphi}$. By \cref{thm:qcorsgiveqpstrats}, the map
      \begin{equation*}
        \begin{tikzpicture}
	\begin{pgfonlayer}{nodelayer}
		\node [style=q-func] (0) at (-1.25, 0) {$\Phi$};
		\node [style=none] (1) at (-1.25, 1) {};
		\node [style=none] (2) at (-1.25, -1) {};
		\node [style=none] (3) at (-1.875, -1) {};
		\node [style=none] (4) at (-0.625, 1) {};
		\node [style=none] (5) at (0, 0) {=};
		\node [style=q-func] (6) at (1.25, -0.075) {$\varphi$};
		\node [style=q-func] (7) at (2.125, 0.075) {$\varphi$};
		\node [style=none] (8) at (1.25, 1) {};
		\node [style=none] (9) at (2.125, 1) {};
		\node [style=none] (10) at (1.25, -1) {};
		\node [style=none] (11) at (2.125, -1) {};
		\node [style=none] (12) at (0.625, -1) {};
		\node [style=none] (13) at (2.75, 1) {};
	\end{pgfonlayer}
	\begin{pgfonlayer}{edgelayer}
		\draw [style=xy-wire] (2.center) to (0);
		\draw [style=ab-wire] (0) to (1.center);
		\draw [style=hilbert, in=-90, out=30] (0) to (4.center);
		\draw [style=hilbert, in=-150, out=90] (3.center) to (0);
		\draw [style=x-wire] (10.center) to (6);
		\draw [style=x-wire] (11.center) to (7);
		\draw [style=a-wire] (7) to (9.center);
		\draw [style=a-wire] (6) to (8.center);
		\draw [style=hilbert, in=-150, out=90] (12.center) to (6);
		\draw [style=hilbert, in=-90, out=15] (7) to (13.center);
		\draw [style=hilbertnoarrow] (6) to (7);
	\end{pgfonlayer}
\end{tikzpicture}

      \end{equation*}
      satisfies 
      \begin{equation*}
        \begin{tikzpicture}
	\begin{pgfonlayer}{nodelayer}
		\node [style=q-func] (8) at (-1.9, 0) {$\Phi$};
		\node [style=map] (9) at (-0.9, 0) {$\lambda_{\hookrightarrow}$};
		\node [style=none] (10) at (-1.4, 1) {};
		\node [style=none] (11) at (-1.4, 0.75) {};
		\node [style=none] (12) at (-0.9, 0.25) {};
		\node [style=none] (13) at (-1.9, 0.25) {};
		\node [style=none] (14) at (-1.4, -1) {};
		\node [style=none] (15) at (-1.4, -0.75) {};
		\node [style=none] (16) at (-0.9, -0.25) {};
		\node [style=none] (17) at (-1.9, -0.25) {};
		\node [style=none] (18) at (-2.4, -1) {};
		\node [style=none] (19) at (-0.9, 1) {};
		\node [style=none] (20) at (-0.025, 0) {$=$};
		\node [style=q-func] (21) at (0.975, 0) {$\Phi$};
		\node [style=none] (22) at (0.975, 1) {};
		\node [style=none] (23) at (0.975, 0.25) {};
		\node [style=none] (24) at (0.975, -1) {};
		\node [style=none] (25) at (0.975, -0.25) {};
		\node [style=none] (26) at (0.475, -1) {};
		\node [style=none] (27) at (1.6, 1) {};
	\end{pgfonlayer}
	\begin{pgfonlayer}{edgelayer}
		\draw [style=ab-wire] (11.center) to (10.center);
		\draw [style=ab-wire, in=0, out=90] (12.center) to (11.center);
		\draw [style=ab-wire, in=180, out=90] (13.center) to (11.center);
		\draw [style=ab-wire] (9) to (12.center);
		\draw [style=ab-wire] (8) to (13.center);
		\draw [style=xy-wire] (15.center) to (14.center);
		\draw [style=xy-wire, in=0, out=-90] (16.center) to (15.center);
		\draw [style=xy-wire, in=-180, out=-90] (17.center) to (15.center);
		\draw [style=xy-wire] (16.center) to (9);
		\draw [style=xy-wire] (17.center) to (8);
		\draw [style=hilbert, in=-135, out=90] (18.center) to (8);
		\draw [style=hilbert, in=-90, out=30] (8) to (19.center);
		\draw [style=ab-wire] (23.center) to (22.center);
		\draw [style=ab-wire] (21) to (23.center);
		\draw [style=xy-wire] (25.center) to (24.center);
		\draw [style=xy-wire] (25.center) to (21);
		\draw [style=hilbert, in=-135, out=90] (26.center) to (21);
		\draw [style=hilbert, in=-90, out=30] (21) to (27.center);
	\end{pgfonlayer}
\end{tikzpicture}

      \end{equation*}
      The same reasoning as in \cref{prop:injfuncgameclcorresp} then shows that this is equivalent to 
      \begin{equation}\label{eq:injgameperfcor}
        \begin{tikzpicture}
	\begin{pgfonlayer}{nodelayer}
		\node [style=q-func] (0) at (-1.125, 0) {$\Phi$};
		\node [style=none] (1) at (-1.125, 1.125) {};
		\node [style=none] (2) at (-1.125, -1.125) {};
		\node [style=none] (3) at (-1.75, -1.125) {};
		\node [style=none] (4) at (-0.5, 1.125) {};
		\node [style=none] (5) at (0, 0) {=};
		\node [style=q-func] (6) at (1.125, 0) {$\Phi$};
		\node [style=none] (7) at (1.125, 1.125) {};
		\node [style=none] (8) at (1.125, -1.125) {};
		\node [style=none] (9) at (0.5, -1.125) {};
		\node [style=none] (10) at (1.75, 1.125) {};
		\node [style=half-ab-proj] (11) at (-1.125, 0.725) {};
		\node [style=half-xy-proj] (12) at (1.125, -0.725) {};
	\end{pgfonlayer}
	\begin{pgfonlayer}{edgelayer}
		\draw [style=xy-wire] (2.center) to (0);
		\draw [style=ab-wire] (0) to (1.center);
		\draw [style=hilbert, in=-90, out=30] (0) to (4.center);
		\draw [style=hilbert, in=-150, out=90] (3.center) to (0);
		\draw [style=xy-wire] (8.center) to (6);
		\draw [style=ab-wire] (6) to (7.center);
		\draw [style=hilbert, in=-90, out=30] (6) to (10.center);
		\draw [style=hilbert, in=-150, out=90] (9.center) to (6);
	\end{pgfonlayer}
\end{tikzpicture}
\enspace.
      \end{equation}
      Adding Hilbert space wires to the last two equations in the proof of \cref{prop:injfuncgameclcorresp} then shows that this is in turn equivalent to 
      \begin{equation*}
        \input{./diagrams/qfunc-injective.tikz},
      \end{equation*}
      that is $\varphi \colon X \to_\Hilb A$ being injective. Conversely, we can recover a perfect correlation for $\Lambda_{\hookrightarrow}$ as in the proof of \cite[Theorem 5.7]{goldberg_quantum_2026}: We trace out the Hilbert space wire in \cref{eq:injgameperfcor} and slide the right-hand $\varphi$ around the resulting Hilbert space cap. This establishes the desired correspondence.
    \end{proof}
  \end{proposition}

  \subsection{The Subgraph Game}
    We have seen in \cref{def:commprod} that we may combine compatible games by means of the commuting product. The resulting game can then be seen as capturing the logical conjunction of the constraints imposed by the two original games, see \cref{prop:commprodadd}. With the injective function game in hand, a natural candidate to combine it with is the homomorphism game. Assuming the two games commute, this should yield an ``injective homomorphism game''. However, note that on classical graphs $G$ and $H$, the existence of an injective homomorphism $G \to H$ is equivalent to $G \subseteq H$. We will see that this continues to hold for quantum graphs, so we call the resulting game the \emph{subgraph game} instead.

  \begin{definition} 
    The \emph{subgraph game} $\Lambda_{G \subseteq H}$ is given by
    \begin{equation*}
      \lambda_{G \subseteq H} \quad=\quad \input{./diagrams/game-subgraph.tikz} 
    \end{equation*}
  \end{definition}

  Indeed, as defined above the subgraph game is equal to the commuting product of $\Lambda_{\hookrightarrow}$ and $\Lambda_{G \to H}$ and hence a game. 

  \begin{proposition}
    It holds that $\Lambda_{G \subseteq H} = \Lambda_{G \to H} \star \Lambda_{\hookrightarrow}$.
    \begin{proof}
      Straightforward computation, noting that by looplessness of $G$ and $H$ all the projections commute.
    \end{proof}
  \end{proposition}

  Moreover, $\Lambda_{G \subseteq H}$ is easily seen to be parallelisable. As we have mentioned previously, parallelisable games have particularly nice interpretations, and indeed this is the case here: The first summand says that if the players receive an edge in $G$ then they must answer with an edge in $H$. The second summand again captures synchronicity: given the same input, the players must answer with the same output. The last summand says that if the players receive a pair of vertices in $V(G)$ that are not the same and not an edge in the graph, then they must answer with distinct vertices in $V(H)$.

  We now show that the game is aptly named, in the sense that there exists a perfect deterministic strategy for $\Lambda_{G \subseteq H}$ if and only if $G \subseteq H$. First note that it follows immediately from \cref{prop:injfuncgameclcorresp,prop:homgameclstratchar} and \cref{prop:commprodadd} that deterministic strategies are in one-to-one correspondence with injective homomorphisms $G \to H$. The statement thus follows from our previous claim that $G \subseteq H$ if and only if there exists an injective homomorphism $G \to H$. To show this, we first need to recall some basic definitions.
  
  \begin{definition}[Definition 2.7 in \cite{gromada_examples_2022}]
    Let $X$ and $Y$ be quantum sets. Then $Y$ is a \emph{subset} of $X$, in symbols $Y \subseteq X$, if $Y$ is a quotient of $X$ when viewed as \Cstar-algebras.
  \end{definition}

  \begin{definition}[Definitions 2.9 and 2.10 in \cite{gromada_examples_2022}]\label{def:subgraph}
    Let $G$ and $H$ be quantum graphs such that $V(G) \subseteq V(H)$, witnessed by a surjective $*$-homomorphism $\phi\colon V(H) \to V(G)$. Then $G$ is
    \begin{itemize}
      \item a \emph{subgraph} of $H$, in symbols $G \subseteq H$, if
        \begin{equation*}
          \input{./diagrams/subgraph.tikz}\enspace.
        \end{equation*}
      \item an \emph{induced subgraph} of $H$, in symbols $G \leq H$, if
        \begin{equation*}
          \input{./diagrams/inducedsubgraph.tikz}\enspace.
        \end{equation*}
    \end{itemize}
  \end{definition}

  We can now prove the following result.

  \begin{proposition}\label{prop:injhomequivsubgraph}
    Let $G$ and $H$ be quantum graphs. Then $G \subseteq H$ if and only if there exists an injective homomorphism $G \to H$.
    \begin{proof}
      \cref{def:subgraph} can equivalently be written as 
      \begin{equation*}
        \begin{tikzpicture}
	\begin{pgfonlayer}{nodelayer}
		\node [style=ket] (20) at (1.375, -0.5) {$G$};
		\node [style=none] (21) at (1.625, -0.3) {};
		\node [style=none] (22) at (1.125, -0.3) {};
		\node [style=none] (27) at (0, 0) {=};
		\node [style=ket] (28) at (-1.875, -1.25) {$G$};
		\node [style=none] (29) at (-1.625, -1.05) {};
		\node [style=none] (30) at (-2.125, -1.05) {};
		\node [style=ket] (31) at (-1.875, -0.25) {$H$};
		\node [style=none] (32) at (-1.625, -0.05) {};
		\node [style=none] (33) at (-2.125, -0.05) {};
		\node [style=map] (34) at (-1.5, 0.75) {$\phi$};
		\node [style=map] (35) at (-2.25, 0.75) {$\phi$};
		\node [style=none] (38) at (-2.75, 0) {};
		\node [style=none] (39) at (-1, 0) {};
		\node [style=none] (40) at (-1, 1) {};
		\node [style=none] (41) at (-2.75, 1) {};
		\node [style=none] (42) at (-1.25, 1.375) {};
		\node [style=none] (43) at (-2.5, 1.375) {};
		\node [style=none] (46) at (-2.5, 1.625) {};
		\node [style=none] (47) at (-1.25, 1.625) {};
		\node [style=none] (48) at (1.625, 0.75) {};
		\node [style=none] (49) at (1.125, 0.75) {};
	\end{pgfonlayer}
	\begin{pgfonlayer}{edgelayer}
		\draw [style=a-wire, in=90, out=-90, looseness=1.25] (35) to (33.center);
		\draw [style=a-wire, in=90, out=-90, looseness=1.25] (34) to (32.center);
		\draw [style=x-wire] (38.center) to (41.center);
		\draw [style=x-wire] (39.center) to (40.center);
		\draw [style=x-wire, in=-180, out=90] (41.center) to (43.center);
		\draw [style=x-wire, in=0, out=90] (35) to (43.center);
		\draw [style=x-wire, in=-180, out=90] (34) to (42.center);
		\draw [style=x-wire, in=0, out=90] (40.center) to (42.center);
		\draw [style=x-wire] (42.center) to (47.center);
		\draw [style=x-wire] (43.center) to (46.center);
		\draw [style=x-wire, in=-90, out=90] (29.center) to (39.center);
		\draw [style=x-wire, in=-90, out=90] (30.center) to (38.center);
		\draw [style=x-wire] (21.center) to (48.center);
		\draw [style=x-wire] (22.center) to (49.center);
	\end{pgfonlayer}
\end{tikzpicture}
\enspace.
      \end{equation*}
      Since $\phi \colon V(H) \to V(G)$ is a surjective $*$-homomorphism, $\varphi \coloneqq \phi\adjoint$ is an injective $*$-cohomomorphism and thus by \cref{cor:injclfuncsareinjcohoms} an injective function $V(G) \to V(H)$. By \cref{lem:injqfunciso}, $\varphi$ is moreover an isometry, so the above equation is equivalent to 
      \begin{equation*}
        \begin{tikzpicture}
	\begin{pgfonlayer}{nodelayer}
		\node [style=ket] (0) at (1.375, -0.5) {$G$};
		\node [style=none] (1) at (1.625, -0.3) {};
		\node [style=none] (2) at (1.125, -0.3) {};
		\node [style=none] (3) at (0, 0) {=};
		\node [style=ket] (4) at (-1.875, -1.25) {$G$};
		\node [style=none] (5) at (-1.625, -1.05) {};
		\node [style=none] (6) at (-2.125, -1.05) {};
		\node [style=ket] (7) at (-1.875, -0.25) {$H$};
		\node [style=none] (8) at (-1.625, -0.05) {};
		\node [style=none] (9) at (-2.125, -0.05) {};
		\node [style=map] (10) at (-1.5, 0.75) {$\phi$};
		\node [style=map] (11) at (-2.25, 0.75) {$\phi$};
		\node [style=none] (12) at (-2.75, 0) {};
		\node [style=none] (13) at (-1, 0) {};
		\node [style=none] (14) at (-1, 1) {};
		\node [style=none] (15) at (-2.75, 1) {};
		\node [style=none] (16) at (-1.25, 1.375) {};
		\node [style=none] (17) at (-2.5, 1.375) {};
		\node [style=q-func] (18) at (-2.5, 1.875) {$\varphi$};
		\node [style=q-func] (19) at (-1.25, 1.875) {$\varphi$};
		\node [style=q-func] (20) at (1.75, 0.5) {$\varphi$};
		\node [style=q-func] (21) at (1, 0.5) {$\varphi$};
		\node [style=none] (22) at (-2.5, 2.5) {};
		\node [style=none] (23) at (-1.25, 2.5) {};
		\node [style=none] (24) at (1, 1.25) {};
		\node [style=none] (25) at (1.75, 1.25) {};
		\node [style=none] (26) at (1, 1.25) {};
	\end{pgfonlayer}
	\begin{pgfonlayer}{edgelayer}
		\draw [style=a-wire, in=90, out=-90, looseness=1.25] (11) to (9.center);
		\draw [style=a-wire, in=90, out=-90, looseness=1.25] (10) to (8.center);
		\draw [style=x-wire] (12.center) to (15.center);
		\draw [style=x-wire] (13.center) to (14.center);
		\draw [style=x-wire, in=-180, out=90] (15.center) to (17.center);
		\draw [style=x-wire, in=0, out=90] (11) to (17.center);
		\draw [style=x-wire, in=-180, out=90] (10) to (16.center);
		\draw [style=x-wire, in=0, out=90] (14.center) to (16.center);
		\draw [style=x-wire] (16.center) to (19);
		\draw [style=x-wire] (17.center) to (18);
		\draw [style=x-wire, in=-90, out=90] (5.center) to (13.center);
		\draw [style=x-wire, in=-90, out=90] (6.center) to (12.center);
		\draw [style=x-wire, in=-90, out=90, looseness=1.25] (1.center) to (20);
		\draw [style=x-wire, in=-90, out=90, looseness=1.25] (2.center) to (21);
		\draw [style=a-wire] (19) to (23.center);
		\draw [style=a-wire] (18) to (22.center);
		\draw [style=a-wire] (21) to (26.center);
		\draw [style=a-wire] (20) to (25.center);
	\end{pgfonlayer}
\end{tikzpicture}
\enspace.
      \end{equation*}
      The left-hand side moreover simplifies to yield
      \begin{equation*}
        \begin{tikzpicture}
	\begin{pgfonlayer}{nodelayer}
		\node [style=ket] (0) at (1.375, -0.5) {$G$};
		\node [style=none] (1) at (1.625, -0.3) {};
		\node [style=none] (2) at (1.125, -0.3) {};
		\node [style=none] (3) at (0, 0) {=};
		\node [style=ket] (4) at (-1.875, -1.25) {$G$};
		\node [style=none] (5) at (-1.625, -1.05) {};
		\node [style=none] (6) at (-2.125, -1.05) {};
		\node [style=ket] (7) at (-1.875, 0.25) {$H$};
		\node [style=none] (8) at (-1.625, 0.45) {};
		\node [style=none] (9) at (-2.125, 0.45) {};
		\node [style=none] (12) at (-2.775, -0.25) {};
		\node [style=none] (13) at (-0.975, -0.25) {};
		\node [style=none] (14) at (-0.975, 0.75) {};
		\node [style=none] (15) at (-2.775, 0.75) {};
		\node [style=q-func] (20) at (1.75, 0.5) {$\varphi$};
		\node [style=q-func] (21) at (1, 0.5) {$\varphi$};
		\node [style=none] (22) at (-2.45, 1.5) {};
		\node [style=none] (23) at (-1.3, 1.5) {};
		\node [style=none] (24) at (1, 1.25) {};
		\node [style=none] (25) at (1.75, 1.25) {};
		\node [style=none] (26) at (1, 1.25) {};
		\node [style=q-func] (27) at (-0.975, 0.25) {$\varphi$};
		\node [style=q-func] (28) at (-2.775, 0.25) {$\varphi$};
		\node [style=none] (29) at (-2.125, 0.75) {};
		\node [style=none] (30) at (-1.625, 0.75) {};
		\node [style=none] (31) at (-2.45, 1.075) {};
		\node [style=none] (32) at (-1.3, 1.075) {};
	\end{pgfonlayer}
	\begin{pgfonlayer}{edgelayer}
		\draw [style=x-wire, in=-90, out=90] (5.center) to (13.center);
		\draw [style=x-wire, in=-90, out=90] (6.center) to (12.center);
		\draw [style=x-wire, in=-90, out=90, looseness=1.25] (1.center) to (20);
		\draw [style=x-wire, in=-90, out=90, looseness=1.25] (2.center) to (21);
		\draw [style=a-wire] (21) to (26.center);
		\draw [style=a-wire] (20) to (25.center);
		\draw [style=x-wire] (13.center) to (27);
		\draw [style=x-wire] (12.center) to (28);
		\draw [style=a-wire] (27) to (14.center);
		\draw [style=a-wire] (28) to (15.center);
		\draw [style=a-wire] (8.center) to (30.center);
		\draw [style=a-wire] (9.center) to (29.center);
		\draw [style=a-wire, in=180, out=90] (30.center) to (32.center);
		\draw [style=a-wire, in=0, out=90] (14.center) to (32.center);
		\draw [style=a-wire, in=-180, out=90] (15.center) to (31.center);
		\draw [style=a-wire, in=0, out=90] (29.center) to (31.center);
		\draw [style=a-wire] (31.center) to (22.center);
		\draw [style=a-wire] (32.center) to (23.center);
	\end{pgfonlayer}
\end{tikzpicture}
\enspace.
      \end{equation*}
      Since the two sides of the equation correspond to elements in $V(H) \otimes V(H)\op$, right multiplication by the elements yields equal maps $V(H) \otimes V(H) \to V(H) \otimes V(H)$. Conversely, plugging in units at the bottom recovers equal elements. It follows that the above equation is equivalent to 
      \begin{equation*}
        \begin{tikzpicture}
	\begin{pgfonlayer}{nodelayer}
		\node [style=none] (68) at (3.025, 0) {=};
		\node [style=none] (70) at (-0.4, 0) {=};
		\node [style=ket] (103) at (1.35, -1.5) {$G$};
		\node [style=none] (104) at (1.1, -1.3) {};
		\node [style=none] (105) at (1.6, -1.3) {};
		\node [style=q-func] (106) at (0.975, -0.5) {$\varphi$};
		\node [style=q-func] (107) at (1.725, -0.5) {$\varphi$};
		\node [style=ket] (108) at (1.35, 0.5) {$H$};
		\node [style=none] (109) at (1.1, 0.7) {};
		\node [style=none] (110) at (1.6, 0.7) {};
		\node [style=none] (111) at (1.1, 1) {};
		\node [style=none] (112) at (1.6, 1) {};
		\node [style=none] (115) at (2.1, 0.15) {};
		\node [style=none] (116) at (0.575, 0.175) {};
		\node [style=none] (117) at (0.575, 1) {};
		\node [style=none] (118) at (2.1, 1) {};
		\node [style=none] (119) at (0.85, 1.275) {};
		\node [style=none] (120) at (1.85, 1.275) {};
		\node [style=none] (124) at (0.15, -1.75) {};
		\node [style=none] (128) at (2.475, -1.75) {};
		\node [style=none] (129) at (1.725, -0.25) {};
		\node [style=none] (130) at (0.975, -0.25) {};
		\node [style=none] (131) at (0.15, -0.25) {};
		\node [style=none] (132) at (2.475, -0.25) {};
		\node [style=none] (133) at (1.85, 1.75) {};
		\node [style=none] (134) at (0.85, 1.75) {};
		\node [style=ket] (135) at (-2.025, -1.5) {$G$};
		\node [style=none] (136) at (-2.275, -1.3) {};
		\node [style=none] (137) at (-1.775, -1.3) {};
		\node [style=ket] (140) at (-2.025, 0.5) {$H$};
		\node [style=none] (141) at (-2.275, 0.7) {};
		\node [style=none] (142) at (-1.775, 0.7) {};
		\node [style=none] (143) at (-2.275, 1) {};
		\node [style=none] (144) at (-1.775, 1) {};
		\node [style=none] (145) at (-1.275, -0.35) {};
		\node [style=none] (146) at (-2.8, -0.325) {};
		\node [style=none] (147) at (-2.8, 1) {};
		\node [style=none] (148) at (-1.275, 1) {};
		\node [style=none] (149) at (-2.525, 1.275) {};
		\node [style=none] (150) at (-1.525, 1.275) {};
		\node [style=none] (157) at (-1.525, 1.75) {};
		\node [style=none] (158) at (-2.525, 1.75) {};
		\node [style=q-func] (159) at (-1.275, 0.25) {$\varphi$};
		\node [style=q-func] (160) at (-2.8, 0.25) {$\varphi$};
		\node [style=ket] (161) at (4.95, -1.25) {$G$};
		\node [style=none] (162) at (4.7, -1.05) {};
		\node [style=none] (163) at (5.2, -1.05) {};
		\node [style=ket] (164) at (4.95, 0.25) {$H$};
		\node [style=none] (165) at (4.7, 0.45) {};
		\node [style=none] (166) at (5.2, 0.45) {};
		\node [style=none] (167) at (5.85, -0.25) {};
		\node [style=none] (168) at (4.05, -0.25) {};
		\node [style=none] (169) at (4.05, 0.75) {};
		\node [style=none] (170) at (5.85, 0.75) {};
		\node [style=q-func] (173) at (4.05, 0.25) {$\varphi$};
		\node [style=q-func] (174) at (5.85, 0.25) {$\varphi$};
		\node [style=none] (175) at (5.2, 0.75) {};
		\node [style=none] (176) at (4.7, 0.75) {};
		\node [style=none] (177) at (5.525, 1.075) {};
		\node [style=none] (178) at (4.375, 1.075) {};
		\node [style=none] (195) at (4.375, 1.075) {};
		\node [style=none] (196) at (5.525, 1.075) {};
		\node [style=none] (197) at (3.625, 1.075) {};
		\node [style=none] (198) at (4, 1.4) {};
		\node [style=none] (199) at (4, 1.9) {};
		\node [style=none] (200) at (3.625, -1.75) {};
		\node [style=none] (202) at (6.275, 1.075) {};
		\node [style=none] (203) at (5.9, 1.4) {};
		\node [style=none] (204) at (5.9, 1.9) {};
		\node [style=none] (205) at (6.275, -1.75) {};
		\node [style=none] (206) at (-1.65, -0.775) {};
		\node [style=none] (207) at (-2.4, -0.775) {};
		\node [style=none] (208) at (-0.9, -0.775) {};
		\node [style=none] (209) at (-3.175, -0.775) {};
		\node [style=map] (210) at (-3.175, -1.25) {$\varphi\adjoint$};
		\node [style=map] (211) at (-0.9, -1.25) {$\varphi\adjoint$};
		\node [style=none] (212) at (-3.175, -1.75) {};
		\node [style=none] (213) at (-0.9, -1.75) {};
		\node [style=ket] (214) at (8.225, -1) {$G$};
		\node [style=none] (215) at (8.45, -0.8) {};
		\node [style=none] (216) at (7.975, -0.8) {};
		\node [style=q-func] (217) at (8.6, 0) {$\varphi$};
		\node [style=q-func] (218) at (7.85, 0) {$\varphi$};
		\node [style=none] (219) at (7.85, 0.5) {};
		\node [style=none] (220) at (8.6, 0.5) {};
		\node [style=none] (221) at (9.1, 0.5) {};
		\node [style=none] (222) at (8.85, 0.75) {};
		\node [style=none] (223) at (9.1, -1.25) {};
		\node [style=none] (224) at (8.85, 1.25) {};
		\node [style=none] (225) at (7.35, 0.5) {};
		\node [style=none] (226) at (7.85, 0.5) {};
		\node [style=none] (227) at (7.6, 0.75) {};
		\node [style=none] (228) at (7.6, 1.25) {};
		\node [style=none] (229) at (7.35, -1.25) {};
		\node [style=none] (230) at (9.675, 0) {=};
		\node [style=ket] (231) at (11.225, -1) {$G$};
		\node [style=none] (232) at (11.45, -0.8) {};
		\node [style=none] (233) at (10.975, -0.8) {};
		\node [style=none] (234) at (11.6, 0) {};
		\node [style=none] (235) at (10.85, 0) {};
		\node [style=none] (236) at (10.85, 0) {};
		\node [style=none] (237) at (11.6, 0) {};
		\node [style=none] (238) at (12.1, 0) {};
		\node [style=none] (239) at (11.85, 0.25) {};
		\node [style=map] (240) at (12.1, -0.5) {$\varphi\adjoint$};
		\node [style=q-func] (241) at (11.85, 0.75) {$\varphi$};
		\node [style=none] (242) at (10.35, 0) {};
		\node [style=none] (243) at (10.85, 0) {};
		\node [style=none] (244) at (10.6, 0.25) {};
		\node [style=q-func] (245) at (10.6, 0.75) {$\varphi$};
		\node [style=none] (246) at (10.6, 1.25) {};
		\node [style=none] (247) at (11.85, 1.25) {};
		\node [style=none] (248) at (10.6, 1.25) {};
		\node [style=none] (249) at (12.1, -1.25) {};
		\node [style=map] (250) at (10.35, -0.5) {$\varphi\adjoint$};
		\node [style=none] (251) at (10.35, -1.25) {};
		\node [style=none] (252) at (6.825, 0) {=};
	\end{pgfonlayer}
	\begin{pgfonlayer}{edgelayer}
		\draw [style=x-wire, in=90, out=-90] (107) to (105.center);
		\draw [style=x-wire, in=90, out=-90] (106) to (104.center);
		\draw [style=a-wire] (112.center) to (110.center);
		\draw [style=a-wire] (111.center) to (109.center);
		\draw [style=a-wire] (115.center) to (118.center);
		\draw [style=a-wire] (116.center) to (117.center);
		\draw [style=a-wire, in=0, out=90] (118.center) to (120.center);
		\draw [style=a-wire, in=180, out=90] (112.center) to (120.center);
		\draw [style=a-wire, in=0, out=90] (111.center) to (119.center);
		\draw [style=a-wire, in=180, out=90] (117.center) to (119.center);
		\draw [style=a-wire, in=0, out=90] (130.center) to (116.center);
		\draw [style=a-wire, in=180, out=90] (129.center) to (115.center);
		\draw [style=a-wire, in=180, out=90] (131.center) to (116.center);
		\draw [style=a-wire] (124.center) to (131.center);
		\draw [style=a-wire, in=0, out=90] (132.center) to (115.center);
		\draw [style=a-wire] (128.center) to (132.center);
		\draw [style=a-wire] (119.center) to (134.center);
		\draw [style=a-wire] (120.center) to (133.center);
		\draw [style=a-wire] (144.center) to (142.center);
		\draw [style=a-wire] (143.center) to (141.center);
		\draw [style=a-wire, in=0, out=90] (148.center) to (150.center);
		\draw [style=a-wire, in=180, out=90] (144.center) to (150.center);
		\draw [style=a-wire, in=0, out=90] (143.center) to (149.center);
		\draw [style=a-wire, in=180, out=90] (147.center) to (149.center);
		\draw [style=a-wire] (149.center) to (158.center);
		\draw [style=a-wire] (150.center) to (157.center);
		\draw [style=a-wire] (160) to (147.center);
		\draw [style=x-wire] (146.center) to (160);
		\draw [style=x-wire] (145.center) to (159);
		\draw [style=a-wire] (159) to (148.center);
		\draw [style=x-wire, in=-90, out=90] (162.center) to (168.center);
		\draw [style=x-wire, in=-90, out=90] (163.center) to (167.center);
		\draw [style=x-wire] (168.center) to (173);
		\draw [style=x-wire] (167.center) to (174);
		\draw [style=a-wire] (173) to (169.center);
		\draw [style=a-wire] (174) to (170.center);
		\draw [style=a-wire] (165.center) to (176.center);
		\draw [style=a-wire] (166.center) to (175.center);
		\draw [style=a-wire, in=0, out=90] (176.center) to (178.center);
		\draw [style=a-wire, in=180, out=90] (169.center) to (178.center);
		\draw [style=a-wire, in=0, out=90] (170.center) to (177.center);
		\draw [style=a-wire, in=180, out=90] (175.center) to (177.center);
		\draw [style=a-wire, in=180, out=90] (197.center) to (198.center);
		\draw [style=a-wire] (198.center) to (199.center);
		\draw [style=a-wire] (197.center) to (200.center);
		\draw [style=a-wire, in=0, out=90] (195.center) to (198.center);
		\draw [style=a-wire, in=0, out=90] (202.center) to (203.center);
		\draw [style=a-wire] (203.center) to (204.center);
		\draw [style=a-wire] (202.center) to (205.center);
		\draw [style=a-wire, in=180, out=90] (196.center) to (203.center);
		\draw [style=x-wire, in=-90, out=90, looseness=1.25] (136.center) to (207.center);
		\draw [style=x-wire, in=-90, out=90, looseness=1.25] (137.center) to (206.center);
		\draw [style=x-wire, in=180, out=90] (206.center) to (145.center);
		\draw [style=x-wire, in=0, out=90] (207.center) to (146.center);
		\draw [style=x-wire, in=180, out=90] (209.center) to (146.center);
		\draw [style=x-wire] (210) to (209.center);
		\draw [style=x-wire, in=0, out=90] (208.center) to (145.center);
		\draw [style=x-wire] (211) to (208.center);
		\draw [style=a-gap-wire] (212.center) to (210);
		\draw [style=a-gap-wire] (213.center) to (211);
		\draw [style=x-wire, in=90, out=-90, looseness=1.25] (218) to (216.center);
		\draw [style=x-wire, in=90, out=-90, looseness=1.25] (217) to (215.center);
		\draw [style=a-wire] (217) to (220.center);
		\draw [style=a-wire] (218) to (219.center);
		\draw [style=a-wire, in=-180, out=90] (220.center) to (222.center);
		\draw [style=a-wire, in=0, out=90] (221.center) to (222.center);
		\draw [style=a-wire] (223.center) to (221.center);
		\draw [style=a-wire] (222.center) to (224.center);
		\draw [style=a-wire, in=-180, out=90] (225.center) to (227.center);
		\draw [style=a-wire, in=0, out=90] (226.center) to (227.center);
		\draw [style=a-wire] (227.center) to (228.center);
		\draw [style=a-wire] (229.center) to (225.center);
		\draw [style=x-wire, in=90, out=-90, looseness=1.25] (235.center) to (233.center);
		\draw [style=x-wire, in=90, out=-90, looseness=1.25] (234.center) to (232.center);
		\draw [style=x-gap-wire] (234.center) to (237.center);
		\draw [style=x-gap-wire] (235.center) to (236.center);
		\draw [style=x-wire, in=-180, out=90] (237.center) to (239.center);
		\draw [style=x-wire, in=0, out=90] (238.center) to (239.center);
		\draw [style=x-wire] (240) to (238.center);
		\draw [style=x-wire] (239.center) to (241);
		\draw [style=x-wire, in=-180, out=90] (242.center) to (244.center);
		\draw [style=x-wire, in=0, out=90] (243.center) to (244.center);
		\draw [style=x-gap-wire] (244.center) to (245);
		\draw [style=x-wire] (245) to (248.center);
		\draw [style=x-wire] (241) to (247.center);
		\draw [style=a-wire] (249.center) to (240);
		\draw [style=a-wire] (251.center) to (250);
		\draw [style=x-wire] (250) to (242.center);
	\end{pgfonlayer}
\end{tikzpicture}
.
      \end{equation*}
      Replacing right multiplication by graph states by the corresponding edge projectors and precomposing with the isometry $\varphi \otimes \varphi$ then yields the equivalent condition
      \begin{equation*}
        \input{./diagrams/hom-cond-classical-phi.tikz}\enspace.
      \end{equation*}
      This is just the definition of $\varphi$ being a homomorphism $G \to H$, which completes the proof.
    \end{proof}
  \end{proposition}

  Together with our previous observation, we obtain the following corollary.

  \begin{corollary}\label{cor:subggamecapssubg}
    Let $G$ and $H$ be quantum graphs. There exists a perfect deterministic strategy for the subgraph game $\Lambda_{G \subseteq H}$ if and only if $G$ is a subgraph of $H$.
  \end{corollary} 

  In the spirit of non-local games, \cref{cor:subggamecapssubg} suggests to quantise the notion of subgraphs by calling $G$ a \emph{quantum subgraph} of $H$ if there exists a perfect correlation for the subgraph game arising from a quantum tensor strategy. It follows again from \cref{prop:commprodadd} together with \cref{prop:injgameqcorchar,cor:homqcorsqhomcor} that the resulting notion corresponds to the existence of an injective quantum homomorphism $G \to_\Hilb H$.

  \begin{proposition}
    There is a one-to-one correspondence between perfect correlations for the subgraph game $\Lambda_{G \subseteq H}$ arising from quantum tensor strategies with respect to a cup state and injective quantum homomorphisms $G \to_\Hilb H$.
  \end{proposition}

  \subsection{The Strong Homomorphism Game}
    Let $G$ and $H$ be classical graphs. A \emph{strong} homomorphism $G \to H$ is a function $h\colon V(G) \to V(H)$ that preserves both adjacency and non-adjacency. More formally, we have that
  \begin{equation*}
    x \sim y \enspace\Implies\enspace h(x) \sim h(y) \qquad\qquad x \not\sim y \enspace\Implies\enspace h(x) \not\sim h(y)
  \end{equation*}
  for all $x, y \in V(G)$. This definition is readily quantised and generalised to quantum graphs.

  \begin{definition}\label{def:stricthoms}
    Let $G$ and $H$ be quantum graphs. A quantum function $\varphi \colon V(G) \to_\Hilb V(H)$ is called a \emph{strong quantum homomorphism} if
    \begin{equation*}
      \input{./diagrams/hom-cond-phi.tikz} \qquad\quad\text{and}\quad\qquad \input{./diagrams/comphom-cond-phi.tikz}.
    \end{equation*}
  \end{definition}
  
  As usual, we recover classical strong homomorphism between quantum graphs by letting $\dim \Hilb = 1$. We can also approach the idea of strong homomorphisms from the perspective of games. For that, let us consider the homomorphism game in \cref{def:gamehom} again. Interpreting the rule function in terms of projective subsets, it says that if the players receive an edge in $G$ they must respond with an edge in $H$, and if they receive identical inputs they must respond with identical outputs. Otherwise, they may respond arbitrarily. If $G$ and $H$ are classical, any deterministic strategy will clearly be a homomorphism $G \to H$. To force deterministic strategies to be strong homomorphisms, we need to modify the third case. If the players receive distinct vertices that do not form an edge in $G$, the players must answer with vertices that are also not adjacent in $H$. Abstracting this idea to the quantum setting yields the following definition.

  \begin{definition}\label{def:gamestricthom}
    The \emph{strong homomorphism game} $\Lambda_{G \rightrightarrows H}$ is given by
    \begin{equation*}
      \lambda_{G \rightrightarrows H} \quad=\quad \input{./diagrams/game-stronghom.tikz}
    \end{equation*}
  \end{definition}

  Clearly, $\Lambda_{G \rightrightarrows H}$ is a game. It is also straightforward to verify that it is synchronous.
  As expected, the notion of strong quantum homomorphisms arising from quantum tensor strategies for $\Lambda_{G \rightrightarrows H}$ coincides with that of \cref{def:stricthoms}.

  \begin{proposition}\label{prop:stricthomgamechar}
    There is a one-to-one correspondence between perfect correlations for the strong homomorphism game $\Lambda_{G \rightrightarrows H} $ arising from quantum tensor strategies with respect to a cup state and strong quantum homomorphisms $G \to_\Hilb H$.
    \begin{proof}
      Let $P$ be a perfect correlation for $\Lambda_{G \rightrightarrows H}$ arising from a quantum tensor strategy with respect to a cup state. Then per definition, we have 
      \begin{align*}
        \begin{tikzpicture}
	\begin{pgfonlayer}{nodelayer}
		\node [style=correlation] (0) at (0, 0) {$P$};
		\node [style=none] (1) at (0, 0.75) {};
		\node [style=none] (2) at (0, -0.75) {};
	\end{pgfonlayer}
	\begin{pgfonlayer}{edgelayer}
		\draw [style=xy-wire] (2.center) to (0);
		\draw [style=ab-wire] (0) to (1.center);
	\end{pgfonlayer}
\end{tikzpicture}
 \quad&=\quad \input{./diagrams/sp-gh.tikz} \enspace+\enspace \input{./diagrams/sp-boxbox.tikz} \enspace+\enspace \input{./diagrams/sp-gbhb.tikz} \enspace-\enspace \input{./diagrams/sp-boxhb.tikz}\\
                                   &=\quad \input{./diagrams/p-gh.tikz} \enspace+\quad \input{./diagrams/p-boxbox.tikz} \quad+\enspace \input{./diagrams/p-gbhb.tikz} \enspace-\enspace \input{./diagrams/p-boxhb.tikz}
        \intertext{By synchronicity of $\Lambda_{G \rightrightarrows H}$,  $P$ is also synchronous. We can thus further simplify as}
                                   &=\quad \input{./diagrams/p-gh.tikz} \enspace+\enspace \input{./diagrams/p-gbhb.tikz} \enspace+\enspace \input{./diagrams/p-boxh.tikz}\\
                                   &=\quad \input{./diagrams/p-gh.tikz} \enspace+\enspace \input{./diagrams/p-gbhb.tikz} \enspace+\enspace \input{./diagrams/p-boxbox-h.tikz}\\
                                   &=\quad \input{./diagrams/p-gh.tikz} \enspace+\enspace \input{./diagrams/p-gbhb.tikz}
      \end{align*}
      where the last equality follows from the fact that $H$ has no loops. We can precompose with the complementary projectors $E(G)$ and $E(G)^\bot$ to find that this equation holds if and only if
      \begin{equation*}
        \input{./diagrams/p-gunit.tikz} \quad=\quad \input{./diagrams/p-gh.tikz} \qquad\quad\text{and}\quad\qquad \input{./diagrams/p-gbunit.tikz} \quad=\quad \input{./diagrams/p-gbhb.tikz}.
      \end{equation*}
      Now by synchronicity, the quantum tensor strategy behind $P$ has marginals $\varphi \colon V(G) \to_\Hilb V(H)$ and $\overline{\varphi} \colon V(G)\op \to_{\Hilb^*} V(H)\op$. \cref{thm:qcorsgiveqpstrats} thus implies that we may replace $P$ with two copies of $\varphi$, so we obtain
      \begin{equation}\label{eq:stronghomconds}
        \input{./diagrams/hom-cond-phi.tikz} \qquad\text{and}\qquad \input{./diagrams/comphom-cond-phi.tikz},
      \end{equation}
      and hence $\varphi$ is a strong quantum homomorphism $G \to_\Hilb H$. Conversely, tracing out the Hilbert space wires in (\ref{eq:stronghomconds}) and pulling the right-hand $\varphi$ around the Hilbert space cap recovers a perfect correlation for $\Lambda_{G \rightrightarrows H}$ arising from a quantum tensor strategy and a cup state.
    \end{proof}
  \end{proposition}

  Choosing the Hilbert space wire in the proof of \cref{prop:stricthomgamechar} to be trivial yields the following corollary for deterministic strategies.

  \begin{corollary}\label{cor:stronghomgameclchar}
    There is a one-to-one correspondence between perfect deterministic strategies for the strong homomorphism game $\Lambda_{G \rightrightarrows H}$ and strong homomorphisms $G \to H$.
  \end{corollary}

  \subsection{The Induced Subgraph Game}
  We have seen that we may combine the homomorphism game and the injective function game by means of the commuting product to obtain the subgraph game. The natural next step is to combine the injective function game with the strong homomorphism game. By the same reasoning, this should yield an ``injective strong homomorphism game''. We can again simplify the terminology somewhat, as injective strong homomorphisms $G \to H$ witness precisely that $G$ is an \emph{induced subgraph} of $H$.

\begin{definition}
  The \emph{induced subgraph game} $\Lambda_{G \leq H}$ is given by
  \begin{equation*}
    \lambda_{G \leq H} \quad=\quad \input{./diagrams/game-indsubgraph.tikz}\enspace.
  \end{equation*}
\end{definition}

As with the other games we have seen so far, the rule function is nicely interpretable, but we also indeed obtain it as the commuting product of $\Lambda_{\hookrightarrow}$ and $\Lambda_{G \rightrightarrows H}$.

\begin{proposition}\label{prop:indsubgamecomprod}
  It holds that $\Lambda_{G \leq H} = \Lambda_{G \rightrightarrows H} \star \Lambda_{\hookrightarrow}$.
  \begin{proof}
    Straightforward computation.
  \end{proof}
\end{proposition}

It now follows from \cref{prop:commprodadd} that the perfect deterministic strategies and perfect quantum correlations for $\Lambda_{G \leq H}$ correspond to injective strong homomorphisms and injective strong quantum homomorphisms respectively. 

\begin{proposition}\label{prop:indsubgameclchar}
  There is a one-to-one correspondence between perfect deterministic strategies for the induced subgraph game $\Lambda_{G \leq H}$ and injective strong homomorphisms $G \to H$.
\end{proposition}

\begin{proposition}\label{prop:indsubgameqchar}
  There is a one-to-one correspondence between perfect correlations for the induced subgraph game $\Lambda_{G \leq H}$ arising from quantum tensor strategies with respect to a cup state and injective strong quantum homomorphisms $G \to_\Hilb H$.
\end{proposition}

It remains to justify the name ``induced subgraph game'' by showing that there exists an injective strong homomorphism $G \to H$ if and only if $G$ is an induced subgraph of $H$.
\begin{proposition}
  Let $G$ and $H$ be quantum graphs. Then $G \leq H$ if and only if there exists an injective strong homomorphism $G \to H$.
  \begin{proof}
    Observe that $E(G)^\bot$ and $E(H)^\bot$ define quantum graphs $G^\bot$ and $H^\bot$ with loops at every vertex. \cref{def:stricthoms} thus says that a quantum function $\varphi\colon V(G) \to V(H)$ is a strong homomorphism if and only if it is a homomorphism $G \to H$ and a homomorphism $G^\bot \to H^\bot$. If $\varphi$ is injective, this is equivalent to $G \subseteq H$ and $G^\bot \subseteq H^\bot$. As we have seen in the proof of \cref{prop:injhomequivsubgraph}, this is equivalent to 
    \begin{equation*}
      \input{./diagrams/subgraph-varphi.tikz} \qquad\qquad\qquad \input{./diagrams/subgraph-varphi-compls.tikz}
    \end{equation*}
    and hence to
    \begin{equation*}
      \begin{tikzpicture}
	\begin{pgfonlayer}{nodelayer}
		\node [style=ket] (0) at (1.125, -0.5) {$G$};
		\node [style=none] (1) at (1.375, -0.3) {};
		\node [style=none] (2) at (0.875, -0.3) {};
		\node [style=none] (3) at (0, 0) {=};
		\node [style=ket] (4) at (-1.625, -1.25) {$G$};
		\node [style=none] (5) at (-1.375, -1.05) {};
		\node [style=none] (6) at (-1.875, -1.05) {};
		\node [style=ket] (7) at (-1.625, -0.25) {$H$};
		\node [style=none] (8) at (-1.375, -0.05) {};
		\node [style=none] (9) at (-1.875, -0.05) {};
		\node [style=map] (10) at (-1.25, 0.75) {$\varphi\adjoint$};
		\node [style=map] (11) at (-2, 0.75) {$\varphi\adjoint$};
		\node [style=none] (12) at (-2.5, 0) {};
		\node [style=none] (13) at (-0.75, 0) {};
		\node [style=none] (14) at (-0.75, 1) {};
		\node [style=none] (15) at (-2.5, 1) {};
		\node [style=none] (16) at (-1, 1.375) {};
		\node [style=none] (17) at (-2.25, 1.375) {};
		\node [style=none] (18) at (-2.25, 1.625) {};
		\node [style=none] (19) at (-1, 1.625) {};
		\node [style=none] (20) at (1.375, 0.75) {};
		\node [style=none] (21) at (0.875, 0.75) {};
	\end{pgfonlayer}
	\begin{pgfonlayer}{edgelayer}
		\draw [style=a-wire, in=90, out=-90, looseness=1.25] (11) to (9.center);
		\draw [style=a-wire, in=90, out=-90, looseness=1.25] (10) to (8.center);
		\draw [style=x-wire] (12.center) to (15.center);
		\draw [style=x-wire] (13.center) to (14.center);
		\draw [style=x-wire, in=-180, out=90] (15.center) to (17.center);
		\draw [style=x-wire, in=0, out=90] (11) to (17.center);
		\draw [style=x-wire, in=-180, out=90] (10) to (16.center);
		\draw [style=x-wire, in=0, out=90] (14.center) to (16.center);
		\draw [style=x-wire] (16.center) to (19.center);
		\draw [style=x-wire] (17.center) to (18.center);
		\draw [style=x-wire, in=-90, out=90] (5.center) to (13.center);
		\draw [style=x-wire, in=-90, out=90] (6.center) to (12.center);
		\draw [style=x-wire] (1.center) to (20.center);
		\draw [style=x-wire] (2.center) to (21.center);
	\end{pgfonlayer}
\end{tikzpicture}
 \qquad\qquad\qquad \begin{tikzpicture}
	\begin{pgfonlayer}{nodelayer}
		\node [style={ket_xs}] (0) at (1.125, -0.5) {\scalebox{0.85}{$G^\bot$}};
		\node [style=none] (1) at (1.375, -0.3) {};
		\node [style=none] (2) at (0.875, -0.3) {};
		\node [style=none] (3) at (0, 0) {=};
		\node [style={ket_xs}] (4) at (-1.625, -1.25) {\scalebox{0.85}{$G^\bot$}};
		\node [style=none] (5) at (-1.375, -1.05) {};
		\node [style=none] (6) at (-1.875, -1.05) {};
		\node [style={ket_xs}] (7) at (-1.625, -0.25) {\scalebox{0.85}{$H^\bot$}};
		\node [style=none] (8) at (-1.375, -0.05) {};
		\node [style=none] (9) at (-1.875, -0.05) {};
		\node [style=map] (10) at (-1.25, 0.75) {$\varphi\adjoint$};
		\node [style=map] (11) at (-2, 0.75) {$\varphi\adjoint$};
		\node [style=none] (12) at (-2.5, 0) {};
		\node [style=none] (13) at (-0.75, 0) {};
		\node [style=none] (14) at (-0.75, 1) {};
		\node [style=none] (15) at (-2.5, 1) {};
		\node [style=none] (16) at (-1, 1.375) {};
		\node [style=none] (17) at (-2.25, 1.375) {};
		\node [style=none] (18) at (-2.25, 1.625) {};
		\node [style=none] (19) at (-1, 1.625) {};
		\node [style=none] (20) at (1.375, 0.75) {};
		\node [style=none] (21) at (0.875, 0.75) {};
	\end{pgfonlayer}
	\begin{pgfonlayer}{edgelayer}
		\draw [style=a-wire, in=90, out=-90, looseness=1.25] (11) to (9.center);
		\draw [style=a-wire, in=90, out=-90, looseness=1.25] (10) to (8.center);
		\draw [style=x-wire] (12.center) to (15.center);
		\draw [style=x-wire] (13.center) to (14.center);
		\draw [style=x-wire, in=-180, out=90] (15.center) to (17.center);
		\draw [style=x-wire, in=0, out=90] (11) to (17.center);
		\draw [style=x-wire, in=-180, out=90] (10) to (16.center);
		\draw [style=x-wire, in=0, out=90] (14.center) to (16.center);
		\draw [style=x-wire] (16.center) to (19.center);
		\draw [style=x-wire] (17.center) to (18.center);
		\draw [style=x-wire, in=-90, out=90] (5.center) to (13.center);
		\draw [style=x-wire, in=-90, out=90] (6.center) to (12.center);
		\draw [style=x-wire] (1.center) to (20.center);
		\draw [style=x-wire] (2.center) to (21.center);
	\end{pgfonlayer}
\end{tikzpicture}
\enspace.
    \end{equation*}
    Rewriting the first equation in terms of $G^\bot$ and plugging in the second yields
    \begin{equation*}
      \begin{tikzpicture}
	\begin{pgfonlayer}{nodelayer}
		\node [style=ket] (0) at (-1, -0.5) {$G$};
		\node [style=none] (1) at (-0.75, -0.3) {};
		\node [style=none] (2) at (-1.25, -0.3) {};
		\node [style=none] (3) at (0, 0) {=};
		\node [style=x-frob] (5) at (1.875, -1.3) {};
		\node [style=x-frob] (6) at (1.375, -1.3) {};
		\node [style=ket] (7) at (1.625, -0.5) {$H$};
		\node [style=none] (8) at (1.875, -0.3) {};
		\node [style=none] (9) at (1.375, -0.3) {};
		\node [style=map] (10) at (2, 0.5) {$\varphi\adjoint$};
		\node [style=map] (11) at (1.25, 0.5) {$\varphi\adjoint$};
		\node [style=none] (12) at (0.75, -0.25) {};
		\node [style=none] (13) at (2.5, -0.25) {};
		\node [style=none] (14) at (2.5, 0.75) {};
		\node [style=none] (15) at (0.75, 0.75) {};
		\node [style=none] (16) at (2.25, 1.125) {};
		\node [style=none] (17) at (1, 1.125) {};
		\node [style=none] (18) at (1, 1.375) {};
		\node [style=none] (19) at (2.25, 1.375) {};
		\node [style=none] (20) at (-0.75, 0.75) {};
		\node [style=none] (21) at (-1.25, 0.75) {};
		\node [style={ket_xs}] (22) at (4.875, -1.5) {\scalebox{0.85}{$G^\bot$}};
		\node [style=none] (23) at (5.125, -1.3) {};
		\node [style=none] (24) at (4.625, -1.3) {};
		\node [style=ket] (25) at (4.875, -0.5) {$H$};
		\node [style=none] (26) at (5.125, -0.3) {};
		\node [style=none] (27) at (4.625, -0.3) {};
		\node [style=map] (28) at (5.25, 0.5) {$\varphi\adjoint$};
		\node [style=map] (29) at (4.5, 0.5) {$\varphi\adjoint$};
		\node [style=none] (30) at (4, -0.25) {};
		\node [style=none] (31) at (5.75, -0.25) {};
		\node [style=none] (32) at (5.75, 0.75) {};
		\node [style=none] (33) at (4, 0.75) {};
		\node [style=none] (34) at (5.5, 1.125) {};
		\node [style=none] (35) at (4.25, 1.125) {};
		\node [style=none] (36) at (4.25, 1.375) {};
		\node [style=none] (37) at (5.5, 1.375) {};
		\node [style=none] (38) at (3.25, 0) {$-$};
		\node [style=none] (39) at (6.5, 0) {=};
		\node [style=ket] (42) at (7.875, -0.75) {$H$};
		\node [style=none] (43) at (8.125, -0.55) {};
		\node [style=none] (44) at (7.625, -0.55) {};
		\node [style=map] (45) at (8.25, 0.25) {$\varphi\adjoint$};
		\node [style=map] (46) at (7.5, 0.25) {$\varphi\adjoint$};
		\node [style=ket] (58) at (11, 0.25) {$H$};
		\node [style=none] (59) at (11.25, 0.45) {};
		\node [style=none] (60) at (10.75, 0.45) {};
		\node [style=map] (61) at (11.375, 1.25) {$\varphi\adjoint$};
		\node [style=map] (62) at (10.625, 1.25) {$\varphi\adjoint$};
		\node [style=none] (63) at (10.125, 0.5) {};
		\node [style=none] (64) at (11.875, 0.5) {};
		\node [style=none] (65) at (11.875, 1.5) {};
		\node [style=none] (66) at (10.125, 1.5) {};
		\node [style=none] (67) at (11.625, 1.875) {};
		\node [style=none] (68) at (10.375, 1.875) {};
		\node [style=none] (69) at (10.375, 2.125) {};
		\node [style=none] (70) at (11.625, 2.125) {};
		\node [style=none] (71) at (9.25, 0) {$-$};
		\node [style=none] (72) at (7.5, 1) {};
		\node [style=none] (73) at (8.25, 1) {};
		\node [style={ket_xs}] (74) at (11, -2.5) {\scalebox{0.85}{$G^\bot$}};
		\node [style=none] (75) at (11.25, -2.3) {};
		\node [style=none] (76) at (10.75, -2.3) {};
		\node [style={ket_xs}] (77) at (11, -1.5) {\scalebox{0.85}{$H^\bot$}};
		\node [style=none] (78) at (11.25, -1.3) {};
		\node [style=none] (79) at (10.75, -1.3) {};
		\node [style=map] (80) at (11.375, -0.5) {$\varphi\adjoint$};
		\node [style=map] (81) at (10.625, -0.5) {$\varphi\adjoint$};
		\node [style=none] (82) at (10.125, -1.25) {};
		\node [style=none] (83) at (11.875, -1.25) {};
		\node [style=none] (84) at (11.875, -0.25) {};
		\node [style=none] (85) at (10.125, -0.25) {};
		\node [style=none] (86) at (11.875, 0.375) {};
		\node [style=none] (87) at (10.125, 0.375) {};
	\end{pgfonlayer}
	\begin{pgfonlayer}{edgelayer}
		\draw [style=a-wire, in=90, out=-90, looseness=1.25] (11) to (9.center);
		\draw [style=a-wire, in=90, out=-90, looseness=1.25] (10) to (8.center);
		\draw [style=x-wire] (12.center) to (15.center);
		\draw [style=x-wire] (13.center) to (14.center);
		\draw [style=x-wire, in=-180, out=90] (15.center) to (17.center);
		\draw [style=x-wire, in=0, out=90] (11) to (17.center);
		\draw [style=x-wire, in=-180, out=90] (10) to (16.center);
		\draw [style=x-wire, in=0, out=90] (14.center) to (16.center);
		\draw [style=x-wire] (16.center) to (19.center);
		\draw [style=x-wire] (17.center) to (18.center);
		\draw [style=x-wire, in=-90, out=90] (5) to (13.center);
		\draw [style=x-wire, in=-90, out=90] (6) to (12.center);
		\draw [style=x-wire] (1.center) to (20.center);
		\draw [style=x-wire] (2.center) to (21.center);
		\draw [style=a-wire, in=90, out=-90, looseness=1.25] (29) to (27.center);
		\draw [style=a-wire, in=90, out=-90, looseness=1.25] (28) to (26.center);
		\draw [style=x-wire] (30.center) to (33.center);
		\draw [style=x-wire] (31.center) to (32.center);
		\draw [style=x-wire, in=-180, out=90] (33.center) to (35.center);
		\draw [style=x-wire, in=0, out=90] (29) to (35.center);
		\draw [style=x-wire, in=-180, out=90] (28) to (34.center);
		\draw [style=x-wire, in=0, out=90] (32.center) to (34.center);
		\draw [style=x-wire] (34.center) to (37.center);
		\draw [style=x-wire] (35.center) to (36.center);
		\draw [style=x-wire, in=-90, out=90] (23.center) to (31.center);
		\draw [style=x-wire, in=-90, out=90] (24.center) to (30.center);
		\draw [style=a-wire, in=90, out=-90, looseness=1.25] (46) to (44.center);
		\draw [style=a-wire, in=90, out=-90, looseness=1.25] (45) to (43.center);
		\draw [style=a-wire, in=90, out=-90, looseness=1.25] (62) to (60.center);
		\draw [style=a-wire, in=90, out=-90, looseness=1.25] (61) to (59.center);
		\draw [style=x-wire] (63.center) to (66.center);
		\draw [style=x-wire] (64.center) to (65.center);
		\draw [style=x-wire, in=-180, out=90] (66.center) to (68.center);
		\draw [style=x-wire, in=0, out=90] (62) to (68.center);
		\draw [style=x-wire, in=-180, out=90] (61) to (67.center);
		\draw [style=x-wire, in=0, out=90] (65.center) to (67.center);
		\draw [style=x-wire] (67.center) to (70.center);
		\draw [style=x-wire] (68.center) to (69.center);
		\draw [style=x-wire] (45) to (73.center);
		\draw [style=x-wire] (46) to (72.center);
		\draw [style=a-wire, in=90, out=-90, looseness=1.25] (81) to (79.center);
		\draw [style=a-wire, in=90, out=-90, looseness=1.25] (80) to (78.center);
		\draw [style=x-wire] (82.center) to (85.center);
		\draw [style=x-wire] (83.center) to (84.center);
		\draw [style=x-wire] (85.center) to (87.center);
		\draw [style=x-wire, in=0, out=90] (81) to (87.center);
		\draw [style=x-wire, in=-180, out=90] (80) to (86.center);
		\draw [style=x-wire] (84.center) to (86.center);
		\draw [style=x-wire, in=-90, out=90] (75.center) to (83.center);
		\draw [style=x-wire, in=-90, out=90] (76.center) to (82.center);
		\draw [style=x-wire] (86.center) to (64.center);
		\draw [style=x-wire] (87.center) to (63.center);
	\end{pgfonlayer}
\end{tikzpicture}

    \end{equation*}
    At the same time, we have
    \begin{equation*}
      \begin{tikzpicture}
	\begin{pgfonlayer}{nodelayer}
		\node [style=ket] (0) at (-1.875, 0.25) {$H$};
		\node [style=none] (1) at (-1.625, 0.45) {};
		\node [style=none] (2) at (-2.125, 0.45) {};
		\node [style=map] (3) at (-1.5, 1.25) {$\varphi\adjoint$};
		\node [style=map] (4) at (-2.25, 1.25) {$\varphi\adjoint$};
		\node [style=none] (5) at (-2.75, 0.5) {};
		\node [style=none] (6) at (-1, 0.5) {};
		\node [style=none] (7) at (-1, 1.5) {};
		\node [style=none] (8) at (-2.75, 1.5) {};
		\node [style=none] (9) at (-1.25, 1.875) {};
		\node [style=none] (10) at (-2.5, 1.875) {};
		\node [style=none] (11) at (-2.5, 2.125) {};
		\node [style=none] (12) at (-1.25, 2.125) {};
		\node [style={ket_xs}] (13) at (-1.875, -2.5) {\scalebox{0.85}{$G^\bot$}};
		\node [style=none] (14) at (-1.625, -2.3) {};
		\node [style=none] (15) at (-2.125, -2.3) {};
		\node [style={ket_xs}] (16) at (-1.875, -1.5) {\scalebox{0.85}{$H^\bot$}};
		\node [style=none] (17) at (-1.625, -1.3) {};
		\node [style=none] (18) at (-2.125, -1.3) {};
		\node [style=map] (19) at (-1.5, -0.5) {$\varphi\adjoint$};
		\node [style=map] (20) at (-2.25, -0.5) {$\varphi\adjoint$};
		\node [style=none] (21) at (-2.75, -1.25) {};
		\node [style=none] (22) at (-1, -1.25) {};
		\node [style=none] (23) at (-1, -0.25) {};
		\node [style=none] (24) at (-2.75, -0.25) {};
		\node [style=none] (25) at (-1, 0.375) {};
		\node [style=none] (26) at (-2.75, 0.375) {};
		\node [style=ket] (27) at (2.25, 0.5) {$H$};
		\node [style=none] (28) at (2.5, 0.7) {};
		\node [style=none] (29) at (2, 0.7) {};
		\node [style=map] (30) at (2.625, 1.5) {$\varphi\adjoint$};
		\node [style=map] (31) at (1.875, 1.5) {$\varphi\adjoint$};
		\node [style=none] (34) at (3.375, 1.75) {};
		\node [style=none] (35) at (1.125, 1.75) {};
		\node [style=none] (36) at (3, 2.125) {};
		\node [style=none] (37) at (1.5, 2.125) {};
		\node [style=none] (38) at (1.5, 2.375) {};
		\node [style=none] (39) at (3, 2.375) {};
		\node [style={ket_xs}] (40) at (2.25, -2.75) {\scalebox{0.85}{$G^\bot$}};
		\node [style=none] (41) at (2.5, -2.55) {};
		\node [style=none] (42) at (2, -2.55) {};
		\node [style={ket_xs}] (43) at (2.25, -1.25) {\scalebox{0.85}{$H^\bot$}};
		\node [style=none] (44) at (2.5, -1.05) {};
		\node [style=none] (45) at (2, -1.05) {};
		\node [style=map] (46) at (2.625, -0.25) {$\varphi\adjoint$};
		\node [style=map] (47) at (1.875, -0.25) {$\varphi\adjoint$};
		\node [style=none] (48) at (1.125, -1.5) {};
		\node [style=none] (49) at (3.375, -1.5) {};
		\node [style=none] (52) at (3.375, 0.625) {};
		\node [style=none] (53) at (1.125, 0.625) {};
		\node [style=none] (54) at (0, 0) {=};
		\node [style=map] (55) at (3.375, -0.25) {$\varphi\adjoint$};
		\node [style=q-func] (56) at (3.375, -1.125) {$\varphi$};
		\node [style=map] (57) at (1.125, -0.25) {$\varphi\adjoint$};
		\node [style=q-func] (58) at (1.125, -1.125) {$\varphi$};
		\node [style=ket] (59) at (6.5, 0.25) {$H$};
		\node [style=none] (60) at (6.75, 0.45) {};
		\node [style=none] (61) at (6.25, 0.45) {};
		\node [style=map] (62) at (6.875, 1.25) {$\varphi\adjoint$};
		\node [style=map] (63) at (6.125, 1.25) {$\varphi\adjoint$};
		\node [style=none] (66) at (7.25, 1.875) {};
		\node [style=none] (67) at (5.75, 1.875) {};
		\node [style=none] (68) at (5.75, 2.125) {};
		\node [style=none] (69) at (7.25, 2.125) {};
		\node [style={ket_xs}] (70) at (6.5, -2.5) {\scalebox{0.85}{$G^\bot$}};
		\node [style=none] (71) at (6.75, -2.3) {};
		\node [style=none] (72) at (6.25, -2.3) {};
		\node [style={ket_xs}] (73) at (6.5, -1) {\scalebox{0.85}{$H^\bot$}};
		\node [style=none] (74) at (6.75, -0.8) {};
		\node [style=none] (75) at (6.25, -0.8) {};
		\node [style=none] (78) at (5.375, -1.25) {};
		\node [style=none] (79) at (7.625, -1.25) {};
		\node [style=q-func] (83) at (7.625, -0.75) {$\varphi$};
		\node [style=q-func] (85) at (5.375, -0.75) {$\varphi$};
		\node [style=none] (86) at (4.375, 0) {=};
		\node [style=map] (87) at (7.625, 1.25) {$\varphi\adjoint$};
		\node [style=map] (88) at (5.375, 1.25) {$\varphi\adjoint$};
		\node [style=none] (89) at (6.75, -0.75) {};
		\node [style=none] (90) at (6.25, -0.75) {};
		\node [style=none] (91) at (7.625, 0) {};
		\node [style=none] (92) at (5.375, 0) {};
		\node [style=ket] (93) at (10.5, 0.1) {$H$};
		\node [style=none] (94) at (10.75, 0.3) {};
		\node [style=none] (95) at (10.25, 0.3) {};
		\node [style=none] (96) at (10.875, 0.6) {};
		\node [style=none] (97) at (10.125, 0.6) {};
		\node [style=none] (98) at (11.125, 0.875) {};
		\node [style=none] (99) at (9.9, 0.875) {};
		\node [style=none] (100) at (9.9, 2.1) {};
		\node [style=none] (101) at (11.125, 2.1) {};
		\node [style={ket_xs}] (102) at (10.5, -2.65) {\scalebox{0.85}{$G^\bot$}};
		\node [style=none] (103) at (10.75, -2.45) {};
		\node [style=none] (104) at (10.25, -2.45) {};
		\node [style={ket_xs}] (105) at (10.5, -1.15) {\scalebox{0.85}{$H^\bot$}};
		\node [style=none] (106) at (10.75, -0.95) {};
		\node [style=none] (107) at (10.25, -0.95) {};
		\node [style=none] (108) at (9.65, -1.4) {};
		\node [style=none] (109) at (11.375, -1.4) {};
		\node [style=q-func] (110) at (11.375, -0.9) {$\varphi$};
		\node [style=q-func] (111) at (9.65, -0.9) {$\varphi$};
		\node [style=none] (112) at (11.375, 0.6) {};
		\node [style=none] (113) at (9.65, 0.6) {};
		\node [style=none] (114) at (10.75, -0.9) {};
		\node [style=none] (115) at (10.25, -0.9) {};
		\node [style=none] (116) at (11.375, -0.15) {};
		\node [style=none] (117) at (9.65, -0.15) {};
		\node [style=map] (118) at (9.9, 1.475) {$\varphi\adjoint$};
		\node [style=map] (119) at (11.125, 1.45) {$\varphi\adjoint$};
		\node [style=none] (122) at (8.625, 0) {=};
	\end{pgfonlayer}
	\begin{pgfonlayer}{edgelayer}
		\draw [style=a-wire, in=90, out=-90, looseness=1.25] (4) to (2.center);
		\draw [style=a-wire, in=90, out=-90, looseness=1.25] (3) to (1.center);
		\draw [style=x-wire] (5.center) to (8.center);
		\draw [style=x-wire] (6.center) to (7.center);
		\draw [style=x-wire, in=-180, out=90] (8.center) to (10.center);
		\draw [style=x-wire, in=0, out=90] (4) to (10.center);
		\draw [style=x-wire, in=-180, out=90] (3) to (9.center);
		\draw [style=x-wire, in=0, out=90] (7.center) to (9.center);
		\draw [style=x-wire] (9.center) to (12.center);
		\draw [style=x-wire] (10.center) to (11.center);
		\draw [style=a-wire, in=90, out=-90, looseness=1.25] (20) to (18.center);
		\draw [style=a-wire, in=90, out=-90, looseness=1.25] (19) to (17.center);
		\draw [style=x-wire] (21.center) to (24.center);
		\draw [style=x-wire] (22.center) to (23.center);
		\draw [style=x-wire] (24.center) to (26.center);
		\draw [style=x-wire, in=0, out=90] (20) to (26.center);
		\draw [style=x-wire, in=-180, out=90] (19) to (25.center);
		\draw [style=x-wire] (23.center) to (25.center);
		\draw [style=x-wire, in=-90, out=90] (14.center) to (22.center);
		\draw [style=x-wire, in=-90, out=90] (15.center) to (21.center);
		\draw [style=x-wire] (25.center) to (6.center);
		\draw [style=x-wire] (26.center) to (5.center);
		\draw [style=a-wire, in=90, out=-90, looseness=1.25] (31) to (29.center);
		\draw [style=a-wire, in=90, out=-90, looseness=1.25] (30) to (28.center);
		\draw [style=x-wire, in=-180, out=90] (35.center) to (37.center);
		\draw [style=x-wire, in=0, out=90] (31) to (37.center);
		\draw [style=x-wire, in=-180, out=90] (30) to (36.center);
		\draw [style=x-wire, in=0, out=90] (34.center) to (36.center);
		\draw [style=x-wire] (36.center) to (39.center);
		\draw [style=x-wire] (37.center) to (38.center);
		\draw [style=a-wire, in=90, out=-90, looseness=1.25] (47) to (45.center);
		\draw [style=a-wire, in=90, out=-90, looseness=1.25] (46) to (44.center);
		\draw [style=x-wire, in=0, out=90] (47) to (53.center);
		\draw [style=x-wire, in=-180, out=90] (46) to (52.center);
		\draw [style=x-wire, in=-90, out=90] (41.center) to (49.center);
		\draw [style=x-wire, in=-90, out=90] (42.center) to (48.center);
		\draw [style=x-wire] (52.center) to (34.center);
		\draw [style=x-wire] (53.center) to (35.center);
		\draw [style=x-wire] (55) to (52.center);
		\draw [style=a-wire] (56) to (55);
		\draw [style=x-wire] (49.center) to (56);
		\draw [style=a-wire] (58) to (57);
		\draw [style=x-wire] (57) to (53.center);
		\draw [style=x-wire] (48.center) to (58);
		\draw [style=a-wire, in=90, out=-90, looseness=1.25] (63) to (61.center);
		\draw [style=a-wire, in=90, out=-90, looseness=1.25] (62) to (60.center);
		\draw [style=x-wire, in=0, out=90] (63) to (67.center);
		\draw [style=x-wire, in=-180, out=90] (62) to (66.center);
		\draw [style=x-wire] (66.center) to (69.center);
		\draw [style=x-wire] (67.center) to (68.center);
		\draw [style=x-wire, in=-90, out=90] (71.center) to (79.center);
		\draw [style=x-wire, in=-90, out=90] (72.center) to (78.center);
		\draw [style=x-wire] (79.center) to (83);
		\draw [style=x-wire] (78.center) to (85);
		\draw [style=x-wire, in=180, out=90] (88) to (67.center);
		\draw [style=x-wire, in=0, out=90] (87) to (66.center);
		\draw [style=a-wire] (75.center) to (90.center);
		\draw [style=a-wire] (74.center) to (89.center);
		\draw [style=a-wire, in=180, out=90] (89.center) to (91.center);
		\draw [style=a-wire] (83) to (91.center);
		\draw [style=a-wire] (91.center) to (87);
		\draw [style=a-wire, in=0, out=90] (90.center) to (92.center);
		\draw [style=a-wire] (85) to (92.center);
		\draw [style=a-wire] (92.center) to (88);
		\draw [style=a-wire, in=90, out=-90, looseness=1.25] (97.center) to (95.center);
		\draw [style=a-wire, in=90, out=-90, looseness=1.25] (96.center) to (94.center);
		\draw [style=a-wire, in=0, out=90] (97.center) to (99.center);
		\draw [style=a-wire, in=-180, out=90] (96.center) to (98.center);
		\draw [style=x-wire, in=-90, out=90] (103.center) to (109.center);
		\draw [style=x-wire, in=-90, out=90] (104.center) to (108.center);
		\draw [style=x-wire] (109.center) to (110);
		\draw [style=x-wire] (108.center) to (111);
		\draw [style=a-wire, in=180, out=90] (113.center) to (99.center);
		\draw [style=a-wire, in=0, out=90] (112.center) to (98.center);
		\draw [style=a-wire] (107.center) to (115.center);
		\draw [style=a-wire] (106.center) to (114.center);
		\draw [style=a-wire, in=180, out=90] (114.center) to (116.center);
		\draw [style=a-wire] (110) to (116.center);
		\draw [style=a-wire] (116.center) to (112.center);
		\draw [style=a-wire, in=0, out=90] (115.center) to (117.center);
		\draw [style=a-wire] (111) to (117.center);
		\draw [style=a-wire] (117.center) to (113.center);
		\draw [style=a-wire] (98.center) to (119);
		\draw [style=a-wire] (99.center) to (118);
		\draw [style=x-wire] (118) to (100.center);
		\draw [style=x-wire] (119) to (101.center);
	\end{pgfonlayer}
\end{tikzpicture}
 \quad=\quad 0,
    \end{equation*}
    which yields
    \begin{equation*}
      \input{./diagrams/inducedsubgraph-varphi.tikz}.
    \end{equation*}
    Since $\varphi$ is an injective $*$-cohomomorphism, $\varphi\adjoint$ is a surjective $*$-homomorphism, so this says that $G$ is an induced subgraph of $H$.
  \end{proof}
\end{proposition}

\begin{corollary}
  There exists a perfect deterministic strategy for the induced subgraph game $\Lambda_{G \leq H}$ if and only if $G \leq H$.
\end{corollary}

It turns out that the induced subgraph game has been studied before: Goldberg \cite{goldberg_quantum_2026} calls it the ``isomorphism game'' and shows that perfect deterministic \emph{bistrategies}---strategies that are in some sense reversible---correspond to isomorphisms of quantum graphs \cite[Theorem 5.17]{goldberg_quantum_2026}. We show that this naming is very close to the truth. Namely, if the question and answer sets have the same dimension the game captures both classical and quantum isomorphism. To that end, let us briefly recall the definition of quantum isomorphisms between quantum graphs.

\begin{definition}
  Let $G$ and $H$ be quantum graphs. A \emph{quantum isomorphism} is a quantum bijection $\varphi \colon V(G) \to_\Hilb V(H)$ satisfying
  \begin{equation*}
    \input{./diagrams/qiso.tikz}
  \end{equation*}
\end{definition}

Quantum isomorphisms are closely related to strong homomorphisms. More precisely, they are exactly the bijective strong homomorphisms: First we find, as expected, that every isomorphism is a strong homomorphism.

\begin{proposition}\label{prop:qisoisstronghom}
  A quantum isomorphism $\varphi\colon G \to_\Hilb H$ is a strong quantum homomorphism $G \to_\Hilb H$.
  \begin{proof}
    First note that $\varphi$ is also a quantum isomorphism $G^\bot \to H^\bot$. Indeed, it is not hard to verify that for a quantum graph $X$, the adjacency operator of $X^\bot$ is given by
    \begin{equation*}
      \begin{tikzpicture}
	\begin{pgfonlayer}{nodelayer}
		\node [style=map] (0) at (0, 0) {$X$};
		\node [style=none] (1) at (0, 0.75) {};
		\node [style=none] (2) at (0, -0.75) {};
		\node [style=x-frob] (3) at (-1.375, 0.25) {};
		\node [style=x-frob] (4) at (-1.375, -0.25) {};
		\node [style=none] (5) at (-1.375, -0.75) {};
		\node [style=none] (6) at (-1.375, 0.75) {};
		\node [style=none] (7) at (-0.75, 0) {$-$};
	\end{pgfonlayer}
	\begin{pgfonlayer}{edgelayer}
		\draw [style=x-wire] (2.center) to (0);
		\draw [style=x-wire] (0) to (1.center);
		\draw [style=x-wire] (3) to (6.center);
		\draw [style=x-wire] (4) to (5.center);
	\end{pgfonlayer}
\end{tikzpicture}
\enspace.
    \end{equation*}
    We thus get 
    \begin{equation*}
      \begin{tikzpicture}
	\begin{pgfonlayer}{nodelayer}
		\node [style=map] (0) at (-5.75, -0.5) {$G^\bot$};
		\node [style=none] (1) at (-5.75, -1.25) {};
		\node [style=q-func] (2) at (-5.75, 0.5) {$\varphi$};
		\node [style=none] (3) at (-5.75, 1.25) {};
		\node [style=none] (4) at (-6.5, -1.25) {};
		\node [style=none] (5) at (-5.25, 1.25) {};
		\node [style=none] (6) at (0, 0) {=};
		\node [style=none] (7) at (3.5, -1.225) {};
		\node [style=q-func] (8) at (3.5, -0.5) {$\varphi$};
		\node [style=none] (9) at (3.5, 1.25) {};
		\node [style=none] (10) at (3, -1.225) {};
		\node [style=none] (11) at (4.25, 1.25) {};
		\node [style=map] (12) at (3.5, 0.5) {$H$};
		\node [style=map] (13) at (-1.25, -0.5) {$G$};
		\node [style=none] (14) at (-1.25, -1.25) {};
		\node [style=q-func] (15) at (-1.25, 0.5) {$\varphi$};
		\node [style=none] (16) at (-1.25, 1.25) {};
		\node [style=none] (17) at (-2, -1.25) {};
		\node [style=none] (18) at (-0.75, 1.25) {};
		\node [style=none] (19) at (1.25, -1.225) {};
		\node [style=q-func] (20) at (1.25, -0.5) {$\varphi$};
		\node [style=none] (21) at (1.25, 1.25) {};
		\node [style=none] (22) at (0.75, -1.225) {};
		\node [style=none] (23) at (2, 1.25) {};
		\node [style=none] (26) at (-3.5, -1.25) {};
		\node [style=q-func] (27) at (-3.5, 0.5) {$\varphi$};
		\node [style=none] (28) at (-3.5, 1.25) {};
		\node [style=none] (29) at (-4.25, -1.25) {};
		\node [style=none] (30) at (-3, 1.25) {};
		\node [style=x-frob] (31) at (-3.5, -0.25) {};
		\node [style=x-frob] (32) at (-3.5, -0.75) {};
		\node [style=a-frob] (33) at (1.25, 0.25) {};
		\node [style=a-frob] (34) at (1.25, 0.75) {};
		\node [style=none] (35) at (-4.75, 0) {=};
		\node [style=none] (36) at (-2.5, 0) {$-$};
		\node [style=none] (37) at (2.5, 0) {$-$};
		\node [style=none] (38) at (4.75, 0) {=};
		\node [style=none] (39) at (5.75, -1.225) {};
		\node [style=q-func] (40) at (5.75, -0.5) {$\varphi$};
		\node [style=none] (41) at (5.75, 1.25) {};
		\node [style=none] (42) at (5.25, -1.225) {};
		\node [style=none] (43) at (6.5, 1.25) {};
		\node [style=map] (44) at (5.75, 0.5) {$H^\bot$};
	\end{pgfonlayer}
	\begin{pgfonlayer}{edgelayer}
		\draw [style=x-wire] (1.center) to (0);
		\draw [style=x-wire] (0) to (2);
		\draw [style=a-wire] (2) to (3.center);
		\draw [style=hilbert, in=-150, out=90] (4.center) to (2);
		\draw [style=hilbert, in=-90, out=30] (2) to (5.center);
		\draw [style=hilbert, in=-150, out=90] (10.center) to (8);
		\draw [style=hilbert, in=-90, out=30] (8) to (11.center);
		\draw [style=x-wire] (7.center) to (8);
		\draw [style=a-wire] (8) to (12);
		\draw [style=a-wire] (12) to (9.center);
		\draw [style=x-wire] (14.center) to (13);
		\draw [style=x-wire] (13) to (15);
		\draw [style=a-wire] (15) to (16.center);
		\draw [style=hilbert, in=-150, out=90] (17.center) to (15);
		\draw [style=hilbert, in=-90, out=30] (15) to (18.center);
		\draw [style=hilbert, in=-150, out=90] (22.center) to (20);
		\draw [style=hilbert, in=-90, out=30] (20) to (23.center);
		\draw [style=x-wire] (19.center) to (20);
		\draw [style=a-wire] (27) to (28.center);
		\draw [style=hilbert, in=-150, out=90] (29.center) to (27);
		\draw [style=hilbert, in=-90, out=30] (27) to (30.center);
		\draw [style=x-wire] (26.center) to (32);
		\draw [style=x-wire] (31) to (27);
		\draw [style=a-wire] (34) to (21.center);
		\draw [style=a-wire] (20) to (33);
		\draw [style=hilbert, in=-150, out=90] (42.center) to (40);
		\draw [style=hilbert, in=-90, out=30] (40) to (43.center);
		\draw [style=x-wire] (39.center) to (40);
		\draw [style=a-wire] (40) to (44);
		\draw [style=a-wire] (44) to (41.center);
	\end{pgfonlayer}
\end{tikzpicture}

    \end{equation*}
    by unitality and counitality of $\varphi$. The following derivation thus holds for both $X = G$, $Y = H$ and $X = G^\bot$, $Y = H^\bot$.
    \begin{equation*}
      \begin{tikzpicture}
	\begin{pgfonlayer}{nodelayer}
		\node [style=map] (0) at (-2, -1.125) {$X$};
		\node [style=none] (1) at (-2, -0.875) {};
		\node [style=none] (2) at (-2.375, -0.5) {};
		\node [style=none] (3) at (-2.75, -0.875) {};
		\node [style=none] (4) at (-2, -1.375) {};
		\node [style=none] (5) at (-1.25, -1.375) {};
		\node [style=none] (6) at (-1.625, -1.75) {};
		\node [style=none] (7) at (-1.625, -2) {};
		\node [style=q-func] (8) at (-2.375, 0) {$\varphi$};
		\node [style=none] (9) at (-1.625, -1.75) {};
		\node [style=q-func] (10) at (-1.25, 0.125) {$\varphi$};
		\node [style=none] (11) at (-2.75, -1.875) {};
		\node [style=map] (12) at (-1.625, 1.25) {$Y$};
		\node [style=none] (13) at (-1.625, 1.5) {};
		\node [style=none] (14) at (-2, 1.875) {};
		\node [style=none] (15) at (-2.375, 1.5) {};
		\node [style=none] (16) at (-1.625, 1) {};
		\node [style=none] (17) at (-0.875, 1) {};
		\node [style=none] (18) at (-2, 2.125) {};
		\node [style=none] (19) at (-1.25, 0.625) {};
		\node [style=none] (20) at (-0.875, 2) {};
		\node [style=none] (21) at (-3.375, -2) {};
		\node [style=none] (22) at (-0.25, 2) {};
		\node [style=none] (23) at (-0.25, 0) {=};
		\node [style=map] (24) at (1.25, -1.125) {$X$};
		\node [style=none] (25) at (1.25, -0.875) {};
		\node [style=none] (26) at (0.875, -0.5) {};
		\node [style=none] (27) at (0.5, -0.875) {};
		\node [style=none] (28) at (1.25, -1.375) {};
		\node [style=none] (29) at (2, -1.375) {};
		\node [style=none] (30) at (1.625, -1.75) {};
		\node [style=none] (31) at (1.625, -2) {};
		\node [style=q-func] (32) at (0.875, 0) {$\varphi$};
		\node [style=none] (33) at (1.625, -1.75) {};
		\node [style=none] (35) at (0.5, -1.875) {};
		\node [style=map] (36) at (1.625, 1.125) {$Y$};
		\node [style=none] (37) at (1.625, 1.5) {};
		\node [style=none] (38) at (1.25, 1.875) {};
		\node [style=none] (39) at (0.875, 1.5) {};
		\node [style=none] (40) at (1.625, 0) {};
		\node [style=none] (41) at (2.375, 0) {};
		\node [style=none] (42) at (1.25, 2.125) {};
		\node [style=none] (43) at (2, -0.375) {};
		\node [style=none] (44) at (2.375, 2) {};
		\node [style=none] (45) at (-0.25, -2) {};
		\node [style=none] (46) at (3, 2) {};
		\node [style=q-func] (47) at (1.625, 0.25) {$\varphi$};
		\node [style=q-func] (48) at (2.375, 0.5) {$\varphi$};
		\node [style=map] (49) at (4.625, -1.125) {$X$};
		\node [style=none] (50) at (4.625, -0.875) {};
		\node [style=none] (51) at (4.25, -0.5) {};
		\node [style=none] (52) at (3.875, -0.875) {};
		\node [style=none] (53) at (4.625, -1.375) {};
		\node [style=none] (54) at (5.375, -1.375) {};
		\node [style=none] (55) at (5, -1.75) {};
		\node [style=none] (56) at (5, -2) {};
		\node [style=q-func] (57) at (4.25, 0.875) {$\varphi$};
		\node [style=none] (58) at (5, -1.75) {};
		\node [style=none] (59) at (3.875, -1.875) {};
		\node [style=none] (61) at (5, 1.5) {};
		\node [style=none] (62) at (4.625, 1.875) {};
		\node [style=none] (63) at (4.25, 1.5) {};
		\node [style=none] (64) at (5, 0) {};
		\node [style=none] (65) at (5.75, 0) {};
		\node [style=none] (66) at (4.625, 2.125) {};
		\node [style=none] (67) at (5.375, -0.375) {};
		\node [style=none] (68) at (5.75, 2) {};
		\node [style=none] (69) at (3.25, -2) {};
		\node [style=none] (70) at (6.375, 2) {};
		\node [style=q-func] (71) at (5, 1.125) {$\varphi$};
		\node [style=q-func] (72) at (5.75, 1.375) {$\varphi$};
		\node [style=map] (73) at (5, 0.225) {$X$};
		\node [style=map] (74) at (8, -1.125) {$X$};
		\node [style=none] (75) at (8, -0.875) {};
		\node [style=none] (76) at (7.625, -0.5) {};
		\node [style=none] (77) at (7.25, -0.875) {};
		\node [style=none] (78) at (8, -1.375) {};
		\node [style=none] (79) at (8.75, -1.375) {};
		\node [style=none] (80) at (8.375, -1.75) {};
		\node [style=none] (81) at (8.375, -2) {};
		\node [style=none] (83) at (8.375, -1.75) {};
		\node [style=none] (84) at (7.25, -1.875) {};
		\node [style=none] (85) at (8.375, 0.5) {};
		\node [style=none] (86) at (8, 0.875) {};
		\node [style=none] (87) at (7.625, 0.5) {};
		\node [style=none] (88) at (8.375, 0) {};
		\node [style=none] (89) at (9.125, 0) {};
		\node [style=q-func] (90) at (8, 1.375) {$\varphi$};
		\node [style=none] (91) at (8.75, -0.375) {};
		\node [style=none] (92) at (9.125, 2.25) {};
		\node [style=none] (93) at (6.625, -2) {};
		\node [style=none] (94) at (9.75, 2.25) {};
		\node [style=q-func] (96) at (9.125, 1.675) {$\varphi$};
		\node [style=map] (97) at (8.375, 0.225) {$X$};
		\node [style=none] (98) at (8, 2.25) {};
		\node [style=map] (99) at (11.25, -1.125) {$X$};
		\node [style=none] (100) at (11.25, -0.875) {};
		\node [style=none] (101) at (10.875, -0.5) {};
		\node [style=none] (102) at (10.5, -0.875) {};
		\node [style=none] (103) at (11.25, -1.375) {};
		\node [style=none] (104) at (12, -1.375) {};
		\node [style=none] (105) at (11.625, -1.75) {};
		\node [style=none] (106) at (11.625, -2) {};
		\node [style=q-func] (107) at (10.875, 0) {$\varphi$};
		\node [style=none] (108) at (11.625, -1.75) {};
		\node [style=q-func] (109) at (12, 0.325) {$\varphi$};
		\node [style=none] (110) at (10.5, -1.875) {};
		\node [style=none] (114) at (10.875, 1.75) {};
		\node [style=none] (118) at (12, 1.75) {};
		\node [style=none] (120) at (9.875, -2) {};
		\node [style=none] (121) at (12.875, 1.75) {};
		\node [style=none] (122) at (3, 0) {=};
		\node [style=none] (123) at (6.375, 0) {=};
		\node [style=none] (124) at (9.75, 0) {=};
	\end{pgfonlayer}
	\begin{pgfonlayer}{edgelayer}
		\draw [style=y-wire, in=-90, out=180] (9.center) to (4.center);
		\draw [style=y-wire] (7.center) to (9.center);
		\draw [style=y-wire, in=-90, out=0] (9.center) to (5.center);
		\draw [style=y-wire] (4.center) to (0);
		\draw [style=y-wire] (5.center) to (10);
		\draw [style=y-wire, in=0, out=90] (1.center) to (2.center);
		\draw [style=y-wire, in=90, out=-180] (2.center) to (3.center);
		\draw [style=y-wire] (0) to (1.center);
		\draw [style=y-wire] (2.center) to (8);
		\draw [style=y-wire] (11.center) to (3.center);
		\draw [style=b-wire, in=-90, out=180] (19.center) to (16.center);
		\draw [style=b-wire, in=-90, out=0] (19.center) to (17.center);
		\draw [style=b-wire] (16.center) to (12);
		\draw [style=b-wire] (17.center) to (20.center);
		\draw [style=b-wire, in=0, out=90] (13.center) to (14.center);
		\draw [style=b-wire, in=90, out=-180] (14.center) to (15.center);
		\draw [style=b-wire] (12) to (13.center);
		\draw [style=b-wire] (14.center) to (18.center);
		\draw [style=b-wire] (8) to (15.center);
		\draw [style=b-wire, in=270, out=90] (10) to (19.center);
		\draw [style=hilbert, in=-150, out=90] (21.center) to (8);
		\draw [style=hilbert] (8) to (10);
		\draw [style=hilbert, in=-90, out=15] (10) to (22.center);
		\draw [style=y-wire, in=-90, out=180] (33.center) to (28.center);
		\draw [style=y-wire] (31.center) to (33.center);
		\draw [style=y-wire, in=-90, out=0] (33.center) to (29.center);
		\draw [style=y-wire] (28.center) to (24);
		\draw [style=y-wire, in=0, out=90] (25.center) to (26.center);
		\draw [style=y-wire, in=90, out=-180] (26.center) to (27.center);
		\draw [style=y-wire] (24) to (25.center);
		\draw [style=y-wire] (26.center) to (32);
		\draw [style=y-wire] (35.center) to (27.center);
		\draw [style=y-wire, in=-90, out=180] (43.center) to (40.center);
		\draw [style=y-wire, in=-90, out=0] (43.center) to (41.center);
		\draw [style=b-wire, in=0, out=90] (37.center) to (38.center);
		\draw [style=b-wire, in=90, out=-180] (38.center) to (39.center);
		\draw [style=b-wire] (36) to (37.center);
		\draw [style=b-wire] (38.center) to (42.center);
		\draw [style=b-wire] (32) to (39.center);
		\draw [style=hilbert, in=-165, out=90] (45.center) to (32);
		\draw [style=y-wire] (29.center) to (43.center);
		\draw [style=y-wire] (40.center) to (47);
		\draw [style=y-wire] (41.center) to (48);
		\draw [style=b-wire] (47) to (36);
		\draw [style=b-wire] (48) to (44.center);
		\draw [style=hilbertnoarrow] (32) to (47);
		\draw [style=hilbertnoarrow] (47) to (48);
		\draw [style=hilbert, in=-90, out=30] (48) to (46.center);
		\draw [style=y-wire, in=-90, out=180] (58.center) to (53.center);
		\draw [style=y-wire] (56.center) to (58.center);
		\draw [style=y-wire, in=-90, out=0] (58.center) to (54.center);
		\draw [style=y-wire] (53.center) to (49);
		\draw [style=y-wire, in=0, out=90] (50.center) to (51.center);
		\draw [style=y-wire, in=90, out=-180] (51.center) to (52.center);
		\draw [style=y-wire] (49) to (50.center);
		\draw [style=y-wire] (51.center) to (57);
		\draw [style=y-wire] (59.center) to (52.center);
		\draw [style=y-wire, in=-90, out=180] (67.center) to (64.center);
		\draw [style=y-wire, in=-90, out=0] (67.center) to (65.center);
		\draw [style=b-wire, in=0, out=90] (61.center) to (62.center);
		\draw [style=b-wire, in=90, out=-180] (62.center) to (63.center);
		\draw [style=b-wire] (62.center) to (66.center);
		\draw [style=b-wire] (57) to (63.center);
		\draw [style=hilbert, in=-150, out=90, looseness=0.75] (69.center) to (57);
		\draw [style=y-wire] (54.center) to (67.center);
		\draw [style=y-wire] (65.center) to (72);
		\draw [style=b-wire] (72) to (68.center);
		\draw [style=hilbertnoarrow] (57) to (71);
		\draw [style=hilbertnoarrow] (71) to (72);
		\draw [style=hilbert, in=-90, out=15] (72) to (70.center);
		\draw [style=y-wire] (64.center) to (73);
		\draw [style=y-wire] (73) to (71);
		\draw [style=b-wire] (71) to (61.center);
		\draw [style=y-wire, in=-90, out=180] (83.center) to (78.center);
		\draw [style=y-wire] (81.center) to (83.center);
		\draw [style=y-wire, in=-90, out=0] (83.center) to (79.center);
		\draw [style=y-wire] (78.center) to (74);
		\draw [style=y-wire, in=0, out=90] (75.center) to (76.center);
		\draw [style=y-wire, in=90, out=-180] (76.center) to (77.center);
		\draw [style=y-wire] (74) to (75.center);
		\draw [style=y-wire] (84.center) to (77.center);
		\draw [style=y-wire, in=-90, out=180] (91.center) to (88.center);
		\draw [style=y-wire, in=-90, out=0] (91.center) to (89.center);
		\draw [style=y-wire, in=0, out=90] (85.center) to (86.center);
		\draw [style=y-wire, in=90, out=-180] (86.center) to (87.center);
		\draw [style=y-wire] (86.center) to (90);
		\draw [style=y-wire] (79.center) to (91.center);
		\draw [style=y-wire] (89.center) to (96);
		\draw [style=b-wire] (96) to (92.center);
		\draw [style=hilbert, in=-90, out=15] (96) to (94.center);
		\draw [style=y-wire] (88.center) to (97);
		\draw [style=y-wire] (76.center) to (87.center);
		\draw [style=y-wire] (97) to (85.center);
		\draw [style=b-wire] (90) to (98.center);
		\draw [style=hilbert] (90) to (96);
		\draw [style=hilbert, in=-150, out=90] (93.center) to (90);
		\draw [style=y-wire, in=-90, out=180] (108.center) to (103.center);
		\draw [style=y-wire] (106.center) to (108.center);
		\draw [style=y-wire, in=-90, out=0] (108.center) to (104.center);
		\draw [style=y-wire] (103.center) to (99);
		\draw [style=y-wire] (104.center) to (109);
		\draw [style=y-wire, in=0, out=90] (100.center) to (101.center);
		\draw [style=y-wire, in=90, out=-180] (101.center) to (102.center);
		\draw [style=y-wire] (99) to (100.center);
		\draw [style=y-wire] (101.center) to (107);
		\draw [style=y-wire] (110.center) to (102.center);
		\draw [style=b-wire] (107) to (114.center);
		\draw [style=b-wire, in=270, out=90] (109) to (118.center);
		\draw [style=hilbert, in=-150, out=90] (120.center) to (107);
		\draw [style=hilbert] (107) to (109);
		\draw [style=hilbert, in=-90, out=15] (109) to (121.center);
	\end{pgfonlayer}
\end{tikzpicture}

    \end{equation*}
    This says that $\varphi$ is both a homomorphism $G \to H$ and a homomorphism $G^\bot \to H^\bot$, and thus a strong quantum homomorphism $G \to H$.
  \end{proof}
\end{proposition}

Conversely, a bijective strong quantum homomorphism is a quantum isomorphism.

\begin{proposition}\label{prop:qisosarebijstrhoms}
  A strong quantum homomorphism $\varphi \colon G \to_\Hilb H$ is a quantum isomorphism if and only if it is bijective. 
  \begin{proof}
    A quantum isomorphism is bijective by definition, so we have to show that a bijective strong quantum homomorphism is a quantum isomorphism. To that end, we write the second condition of \cref{def:stricthoms} in terms of $E(G)$ and $E(H)$ as 
    \begin{equation*}
      \begin{tikzpicture}
	\begin{pgfonlayer}{nodelayer}
		\node [style=pselfadj] (0) at (-7.025, -0.925) {$E(G)$};
		\node [style=pselfadj] (1) at (-7.025, 0.925) {$E(H)$};
		\node [style=none] (2) at (-7.4, 1.5) {};
		\node [style=none] (3) at (-6.625, 1.5) {};
		\node [style=none] (4) at (-6.625, 0.675) {};
		\node [style=none] (5) at (-7.4, 1.175) {};
		\node [style=none] (6) at (-6.625, 1.175) {};
		\node [style=none] (7) at (-7.4, 0.675) {};
		\node [style=none] (8) at (-6.625, -0.675) {};
		\node [style=none] (9) at (-7.4, -0.675) {};
		\node [style=none] (10) at (-7.4, -1.175) {};
		\node [style=none] (11) at (-7.4, -1.5) {};
		\node [style=none] (12) at (-6.65, -1.5) {};
		\node [style=none] (13) at (-6.65, -1.175) {};
		\node [style=q-func] (14) at (-7.4, -0.075) {$\varphi$};
		\node [style=q-func] (15) at (-6.625, 0.075) {$\varphi$};
		\node [style=none] (16) at (-5.875, 1.5) {};
		\node [style=none] (17) at (-8.125, -1.5) {};
		\node [style=pselfadj] (18) at (4.225, -0.925) {$E(G)$};
		\node [style=none] (19) at (4.625, 1.5) {};
		\node [style=none] (20) at (3.85, 1.5) {};
		\node [style=none] (21) at (4.625, -0.675) {};
		\node [style=none] (22) at (3.85, -0.675) {};
		\node [style=none] (23) at (3.85, -1.175) {};
		\node [style=none] (24) at (3.85, -1.5) {};
		\node [style=none] (25) at (4.625, -1.5) {};
		\node [style=none] (26) at (4.625, -1.175) {};
		\node [style=q-func] (27) at (3.85, -0.075) {$\varphi$};
		\node [style=q-func] (28) at (4.625, 0.075) {$\varphi$};
		\node [style=none] (29) at (5.375, 1.5) {};
		\node [style=none] (30) at (3.125, -1.5) {};
		\node [style=none] (31) at (0, 0) {=};
		\node [style=none] (33) at (-9.375, 1.5) {};
		\node [style=none] (34) at (-10.15, 1.5) {};
		\node [style=none] (35) at (-9.375, -1.425) {};
		\node [style=none] (36) at (-10.15, -1.425) {};
		\node [style=q-func] (41) at (-10.15, -0.075) {$\varphi$};
		\node [style=q-func] (42) at (-9.375, 0.075) {$\varphi$};
		\node [style=none] (43) at (-8.625, 1.5) {};
		\node [style=none] (44) at (-10.875, -1.5) {};
		\node [style=none] (45) at (1.875, 1.5) {};
		\node [style=none] (46) at (1.1, 1.5) {};
		\node [style=none] (47) at (1.875, -1.425) {};
		\node [style=none] (48) at (1.1, -1.425) {};
		\node [style=q-func] (49) at (1.1, -0.075) {$\varphi$};
		\node [style=q-func] (50) at (1.875, 0.075) {$\varphi$};
		\node [style=none] (51) at (2.625, 1.5) {};
		\node [style=none] (52) at (0.375, -1.5) {};
		\node [style=pselfadj] (54) at (-1.525, 0.925) {$E(H)$};
		\node [style=none] (55) at (-1.9, 1.5) {};
		\node [style=none] (56) at (-1.125, 1.5) {};
		\node [style=none] (57) at (-1.125, 0.675) {};
		\node [style=none] (58) at (-1.9, 1.175) {};
		\node [style=none] (59) at (-1.125, 1.175) {};
		\node [style=none] (60) at (-1.9, 0.675) {};
		\node [style=none] (61) at (-1.125, -1.5) {};
		\node [style=none] (62) at (-1.9, -1.5) {};
		\node [style=q-func] (67) at (-1.9, -0.075) {$\varphi$};
		\node [style=q-func] (68) at (-1.125, 0.075) {$\varphi$};
		\node [style=none] (69) at (-0.375, 1.5) {};
		\node [style=none] (70) at (-2.625, -1.5) {};
		\node [style=none] (71) at (-8.375, 0) {+};
		\node [style=none] (72) at (-5.625, 0) {$-$};
		\node [style=pselfadj] (73) at (-4.275, -0.925) {$E(G)$};
		\node [style=none] (74) at (-3.875, 1.5) {};
		\node [style=none] (75) at (-4.65, 1.5) {};
		\node [style=none] (76) at (-3.875, -0.675) {};
		\node [style=none] (77) at (-4.65, -0.675) {};
		\node [style=none] (78) at (-4.65, -1.175) {};
		\node [style=none] (79) at (-4.65, -1.5) {};
		\node [style=none] (80) at (-3.875, -1.5) {};
		\node [style=none] (81) at (-3.875, -1.175) {};
		\node [style=q-func] (82) at (-4.65, -0.075) {$\varphi$};
		\node [style=q-func] (83) at (-3.875, 0.075) {$\varphi$};
		\node [style=none] (84) at (-3.125, 1.5) {};
		\node [style=none] (85) at (-5.375, -1.5) {};
		\node [style=none] (86) at (-2.875, 0) {$-$};
		\node [style=none] (87) at (2.875, 0) {$-$};
	\end{pgfonlayer}
	\begin{pgfonlayer}{edgelayer}
		\draw [style=a-wire] (5.center) to (2.center);
		\draw [style=a-wire] (6.center) to (3.center);
		\draw [style=x-wire] (12.center) to (13.center);
		\draw [style=x-wire] (11.center) to (10.center);
		\draw [style=a-wire] (15) to (4.center);
		\draw [style=x-wire] (9.center) to (14);
		\draw [style=x-wire] (8.center) to (15);
		\draw [style=a-wire] (14) to (7.center);
		\draw [style=hilbert, in=-150, out=90] (17.center) to (14);
		\draw [style=hilbert, in=-90, out=15] (15) to (16.center);
		\draw [style=dir-b-wire] (14) to (15);
		\draw [style=x-wire] (25.center) to (26.center);
		\draw [style=x-wire] (24.center) to (23.center);
		\draw [style=a-wire] (28) to (19.center);
		\draw [style=x-wire] (22.center) to (27);
		\draw [style=x-wire] (21.center) to (28);
		\draw [style=a-wire] (27) to (20.center);
		\draw [style=hilbert, in=-150, out=90] (30.center) to (27);
		\draw [style=hilbert, in=-90, out=15] (28) to (29.center);
		\draw [style=dir-b-wire] (27) to (28);
		\draw [style=a-wire] (42) to (33.center);
		\draw [style=x-wire] (36.center) to (41);
		\draw [style=x-wire] (35.center) to (42);
		\draw [style=a-wire] (41) to (34.center);
		\draw [style=hilbert, in=-150, out=90] (44.center) to (41);
		\draw [style=hilbert, in=-90, out=15] (42) to (43.center);
		\draw [style=dir-b-wire] (41) to (42);
		\draw [style=a-wire] (50) to (45.center);
		\draw [style=x-wire] (48.center) to (49);
		\draw [style=x-wire] (47.center) to (50);
		\draw [style=a-wire] (49) to (46.center);
		\draw [style=hilbert, in=-150, out=90] (52.center) to (49);
		\draw [style=hilbert, in=-90, out=15] (50) to (51.center);
		\draw [style=dir-b-wire] (49) to (50);
		\draw [style=a-wire] (58.center) to (55.center);
		\draw [style=a-wire] (59.center) to (56.center);
		\draw [style=a-wire] (68) to (57.center);
		\draw [style=x-wire] (62.center) to (67);
		\draw [style=x-wire] (61.center) to (68);
		\draw [style=a-wire] (67) to (60.center);
		\draw [style=hilbert, in=-150, out=90] (70.center) to (67);
		\draw [style=hilbert, in=-90, out=15] (68) to (69.center);
		\draw [style=dir-b-wire] (67) to (68);
		\draw [style=x-wire] (80.center) to (81.center);
		\draw [style=x-wire] (79.center) to (78.center);
		\draw [style=a-wire] (83) to (74.center);
		\draw [style=x-wire] (77.center) to (82);
		\draw [style=x-wire] (76.center) to (83);
		\draw [style=a-wire] (82) to (75.center);
		\draw [style=hilbert, in=-150, out=90] (85.center) to (82);
		\draw [style=hilbert, in=-90, out=15] (83) to (84.center);
		\draw [style=dir-b-wire] (82) to (83);
	\end{pgfonlayer}
\end{tikzpicture}

    \end{equation*}
    Simplifying and rearranging then yields 
    \begin{equation*}
      \begin{tikzpicture}
	\begin{pgfonlayer}{nodelayer}
		\node [style=pselfadj] (0) at (-1.65, -0.925) {$E(G)$};
		\node [style=pselfadj] (1) at (-1.65, 0.925) {$E(H)$};
		\node [style=none] (2) at (-2.025, 1.5) {};
		\node [style=none] (3) at (-1.25, 1.5) {};
		\node [style=none] (4) at (-1.25, 0.675) {};
		\node [style=none] (5) at (-2.025, 1.175) {};
		\node [style=none] (6) at (-1.25, 1.175) {};
		\node [style=none] (7) at (-2.025, 0.675) {};
		\node [style=none] (8) at (-1.25, -0.675) {};
		\node [style=none] (9) at (-2.025, -0.675) {};
		\node [style=none] (10) at (-2.025, -1.175) {};
		\node [style=none] (11) at (-2.025, -1.5) {};
		\node [style=none] (12) at (-1.275, -1.5) {};
		\node [style=none] (13) at (-1.275, -1.175) {};
		\node [style=q-func] (14) at (-2.025, -0.075) {$\varphi$};
		\node [style=q-func] (15) at (-1.25, 0.075) {$\varphi$};
		\node [style=none] (16) at (-0.5, 1.5) {};
		\node [style=none] (17) at (-2.75, -1.5) {};
		\node [style=pselfadj] (18) at (1.6, 0.925) {$E(H)$};
		\node [style=none] (19) at (1.225, 1.5) {};
		\node [style=none] (20) at (2, 1.5) {};
		\node [style=none] (21) at (2, 0.675) {};
		\node [style=none] (22) at (1.225, 1.175) {};
		\node [style=none] (23) at (2, 1.175) {};
		\node [style=none] (24) at (1.225, 0.675) {};
		\node [style=none] (25) at (2, -1.5) {};
		\node [style=none] (26) at (1.225, -1.5) {};
		\node [style=q-func] (27) at (1.225, -0.075) {$\varphi$};
		\node [style=q-func] (28) at (2, 0.075) {$\varphi$};
		\node [style=none] (29) at (2.75, 1.5) {};
		\node [style=none] (30) at (0.5, -1.5) {};
		\node [style=none] (31) at (0, 0) {=};
	\end{pgfonlayer}
	\begin{pgfonlayer}{edgelayer}
		\draw [style=a-wire] (5.center) to (2.center);
		\draw [style=a-wire] (6.center) to (3.center);
		\draw [style=x-wire] (12.center) to (13.center);
		\draw [style=x-wire] (11.center) to (10.center);
		\draw [style=a-wire] (15) to (4.center);
		\draw [style=x-wire] (9.center) to (14);
		\draw [style=x-wire] (8.center) to (15);
		\draw [style=a-wire] (14) to (7.center);
		\draw [style=hilbert, in=-150, out=90] (17.center) to (14);
		\draw [style=hilbert, in=-90, out=15] (15) to (16.center);
		\draw [style=dir-b-wire] (14) to (15);
		\draw [style=a-wire] (22.center) to (19.center);
		\draw [style=a-wire] (23.center) to (20.center);
		\draw [style=a-wire] (28) to (21.center);
		\draw [style=x-wire] (26.center) to (27);
		\draw [style=x-wire] (25.center) to (28);
		\draw [style=a-wire] (27) to (24.center);
		\draw [style=hilbert, in=-150, out=90] (30.center) to (27);
		\draw [style=hilbert, in=-90, out=15] (28) to (29.center);
		\draw [style=dir-b-wire] (27) to (28);
	\end{pgfonlayer}
\end{tikzpicture}

    \end{equation*}
    Combining this with the first condition and writing the edge relations in terms of the adjacency operators gives
    \begin{equation*}
      \begin{tikzpicture}
	\begin{pgfonlayer}{nodelayer}
		\node [style=map] (0) at (-3.75, -0.625) {$G$};
		\node [style=none] (1) at (-3.75, -0.375) {};
		\node [style=none] (2) at (-4.125, 0) {};
		\node [style=none] (3) at (-4.5, -0.375) {};
		\node [style=none] (4) at (-3.75, -0.875) {};
		\node [style=none] (5) at (-3, -0.875) {};
		\node [style=none] (6) at (-3.375, -1.25) {};
		\node [style=none] (7) at (-3.375, -1.5) {};
		\node [style=none] (9) at (-3.375, -1.25) {};
		\node [style=x-frob] (11) at (-4.5, -1.375) {};
		\node [style=map] (12) at (3.5, 0.5) {$H$};
		\node [style=none] (13) at (3.5, 0.75) {};
		\node [style=none] (14) at (3.125, 1.125) {};
		\node [style=none] (15) at (2.75, 0.75) {};
		\node [style=none] (16) at (3.5, 0.25) {};
		\node [style=none] (17) at (4.25, 0.25) {};
		\node [style=none] (20) at (3.125, 1.375) {};
		\node [style=none] (21) at (3.875, -0.125) {};
		\node [style=a-frob] (22) at (4.25, 1.25) {};
		\node [style=map] (24) at (-0.25, -1.125) {$G$};
		\node [style=none] (25) at (-0.25, -0.875) {};
		\node [style=none] (26) at (-0.625, -0.5) {};
		\node [style=none] (27) at (-1, -0.875) {};
		\node [style=none] (28) at (-0.25, -1.375) {};
		\node [style=none] (29) at (0.5, -1.375) {};
		\node [style=none] (30) at (0.125, -1.75) {};
		\node [style=none] (31) at (0.125, -2) {};
		\node [style=q-func] (32) at (-0.625, 0) {$\varphi$};
		\node [style=none] (33) at (0.125, -1.75) {};
		\node [style=q-func] (34) at (0.5, 0.125) {$\varphi$};
		\node [style=x-frob] (35) at (-1, -1.875) {};
		\node [style=map] (36) at (0.125, 1.25) {$H$};
		\node [style=none] (37) at (0.125, 1.5) {};
		\node [style=none] (38) at (-0.25, 1.875) {};
		\node [style=none] (39) at (-0.625, 1.5) {};
		\node [style=none] (40) at (0.125, 1) {};
		\node [style=none] (41) at (0.875, 1) {};
		\node [style=none] (43) at (-0.25, 2.125) {};
		\node [style=none] (44) at (0.5, 0.625) {};
		\node [style=a-frob] (45) at (0.875, 2) {};
		\node [style=none] (46) at (-1.75, -2) {};
		\node [style=none] (47) at (1.5, 2) {};
		\node [style=q-func] (48) at (-4.125, 0.5) {$\varphi$};
		\node [style=q-func] (49) at (-3, 0.625) {$\varphi$};
		\node [style=a-frob] (50) at (-3, 1.25) {};
		\node [style=none] (51) at (-4.125, 1.375) {};
		\node [style=none] (52) at (-2.25, 1.75) {};
		\node [style=none] (53) at (-5.25, -1.5) {};
		\node [style=map] (54) at (-6.75, -0.5) {$G$};
		\node [style=none] (56) at (-6.75, -1.25) {};
		\node [style=q-func] (57) at (-6.75, 0.5) {$\varphi$};
		\node [style=none] (58) at (-6.75, 1.25) {};
		\node [style=none] (59) at (-7.5, -1.25) {};
		\node [style=none] (60) at (-6.25, 1.25) {};
		\node [style=none] (62) at (6.5, -1.225) {};
		\node [style=q-func] (63) at (6.5, -0.5) {$\varphi$};
		\node [style=none] (64) at (6.5, 1.25) {};
		\node [style=none] (65) at (6, -1.225) {};
		\node [style=none] (66) at (7.25, 1.25) {};
		\node [style=map] (67) at (6.5, 0.5) {$H$};
		\node [style=q-func] (68) at (2.75, -0.75) {$\varphi$};
		\node [style=q-func] (69) at (3.875, -0.625) {$\varphi$};
		\node [style=none] (70) at (3.875, -1.5) {};
		\node [style=x-frob] (71) at (2.75, -1.375) {};
		\node [style=none] (72) at (5, 1.75) {};
		\node [style=none] (73) at (2, -1.5) {};
		\node [style=none] (74) at (5.5, 0) {=};
		\node [style=none] (75) at (1.75, 0) {=};
		\node [style=none] (76) at (-2, 0) {=};
		\node [style=none] (77) at (-5.75, 0) {=};
	\end{pgfonlayer}
	\begin{pgfonlayer}{edgelayer}
		\draw [style=x-wire, in=-90, out=180] (9.center) to (4.center);
		\draw [style=x-wire] (7.center) to (9.center);
		\draw [style=x-wire, in=-90, out=0] (9.center) to (5.center);
		\draw [style=x-wire] (4.center) to (0);
		\draw [style=x-wire, in=0, out=90] (1.center) to (2.center);
		\draw [style=x-wire, in=90, out=-180] (2.center) to (3.center);
		\draw [style=x-wire] (0) to (1.center);
		\draw [style=x-wire] (11) to (3.center);
		\draw [style=a-wire, in=-90, out=180] (21.center) to (16.center);
		\draw [style=a-wire, in=-90, out=0] (21.center) to (17.center);
		\draw [style=a-wire] (16.center) to (12);
		\draw [style=a-wire] (17.center) to (22);
		\draw [style=a-wire, in=0, out=90] (13.center) to (14.center);
		\draw [style=a-wire, in=90, out=-180] (14.center) to (15.center);
		\draw [style=a-wire] (12) to (13.center);
		\draw [style=a-wire] (14.center) to (20.center);
		\draw [style=x-wire, in=-90, out=180] (33.center) to (28.center);
		\draw [style=x-wire] (31.center) to (33.center);
		\draw [style=x-wire, in=-90, out=0] (33.center) to (29.center);
		\draw [style=x-wire] (28.center) to (24);
		\draw [style=x-wire] (29.center) to (34);
		\draw [style=x-wire, in=0, out=90] (25.center) to (26.center);
		\draw [style=x-wire, in=90, out=-180] (26.center) to (27.center);
		\draw [style=x-wire] (24) to (25.center);
		\draw [style=x-wire] (26.center) to (32);
		\draw [style=x-wire] (35) to (27.center);
		\draw [style=a-wire, in=-90, out=180] (44.center) to (40.center);
		\draw [style=a-wire, in=-90, out=0] (44.center) to (41.center);
		\draw [style=a-wire] (40.center) to (36);
		\draw [style=a-wire] (41.center) to (45);
		\draw [style=a-wire, in=0, out=90] (37.center) to (38.center);
		\draw [style=a-wire, in=90, out=-180] (38.center) to (39.center);
		\draw [style=a-wire] (36) to (37.center);
		\draw [style=a-wire] (38.center) to (43.center);
		\draw [style=a-wire] (32) to (39.center);
		\draw [style=a-wire] (34) to (44.center);
		\draw [style=hilbert, in=-165, out=90] (46.center) to (32);
		\draw [style=hilbert] (32) to (34);
		\draw [style=hilbert, in=-90, out=15] (34) to (47.center);
		\draw [style=hilbert] (48) to (49);
		\draw [style=x-wire] (2.center) to (48);
		\draw [style=x-wire] (5.center) to (49);
		\draw [style=a-wire] (48) to (51.center);
		\draw [style=a-wire] (49) to (50);
		\draw [style=hilbert, in=-165, out=90] (53.center) to (48);
		\draw [style=hilbert, in=-90, out=15] (49) to (52.center);
		\draw [style=x-wire] (56.center) to (54);
		\draw [style=x-wire] (54) to (57);
		\draw [style=a-wire] (57) to (58.center);
		\draw [style=hilbert, in=-150, out=90] (59.center) to (57);
		\draw [style=hilbert, in=-90, out=30] (57) to (60.center);
		\draw [style=hilbert, in=-150, out=90] (65.center) to (63);
		\draw [style=hilbert, in=-90, out=30] (63) to (66.center);
		\draw [style=x-wire] (62.center) to (63);
		\draw [style=a-wire] (63) to (67);
		\draw [style=a-wire] (67) to (64.center);
		\draw [style=hilbert] (68) to (69);
		\draw [style=x-wire] (71) to (68);
		\draw [style=x-wire] (70.center) to (69);
		\draw [style=a-wire] (69) to (21.center);
		\draw [style=a-wire] (68) to (15.center);
		\draw [style=hilbert, in=-165, out=90] (73.center) to (68);
		\draw [style=hilbert, in=-90, out=15] (69) to (72.center);
	\end{pgfonlayer}
\end{tikzpicture}
,
    \end{equation*}
    where the last equality follows from the fact that quantum bijections are unital.
  \end{proof}
\end{proposition}

This characterisation allows us to prove that the induced subgraph game captures both classical and quantum isomorphism if the question and answer sets have the same size.

\begin{proposition}
  Let $G$ and $H$ be quantum graphs with $\abs{V(G)} = \abs{V(H)}$. Then there is a one-to-one correspondence between
  \begin{enumerate}
    \item perfect deterministic strategies for $\Lambda_{G \leq H}$ and isomorphisms $G \to H$.
    \item perfect correlations for $\Lambda_{G \leq H}$ arising from quantum tensor strategies with respect to a cup state and quantum isomorphisms $G \to_\Hilb H$.
  \end{enumerate}
  \begin{proof}
    We show that injective strong quantum homomorphisms between quantum sets of the same dimension are quantum isomorphisms. It then follows that injective strong homomorphisms are isomorphisms and \cref{prop:indsubgameclchar,prop:indsubgameqchar} then imply the proposition.
    Indeed, recall that by \cref{lem:injqfunciso} an injective quantum function $\varphi \colon V(G) \to_\Hilb V(H)$ is an isometry $\Hilb \otimes V(G) \to V(H) \otimes \Hilb$. By assumption, we have $\dim \Hilb \otimes V(G) = \dim V(H) \otimes \Hilb$, so $\varphi$ must be unitary. By \cite[Theorem IV.8]{musto_compositional_2018}, this is equivalent to $\varphi$ being a quantum bijection, so \cref{prop:qisosarebijstrhoms} implies the claim.
  \end{proof}
\end{proposition}

  \subsection{The Isomorphism Game}\label{ssec:isogame}
    We have seen in the previous section that Goldberg's isomorphism game is really the induced subgraph game, and does not capture isomorphism if the question and answer sets differ. The obvious question is how we may recover a more robust notion of an isomorphism game. Viewing the induced subgraph game through the lens of compositionality of games, it is obvious that the missing constraint is \emph{surjectivity}. Indeed, perfect correlations for the induced subgraph game correspond to injective strong (quantum) homomorphisms. If we could guarantee that they are also surjective, then by \cref{prop:injsurimpliesbij} they would be bijective and thus correspond to (quantum) isomorphisms.

  Unfortunately, imposing surjectivity is already difficult in the fully classical case. Since the players only play one round, it is impossible for the referee to verify whether there exist elements of the answer set that the players never respond with. If the game allows randomised strategies, this would even be impossible to verify in an arbitrary finite number of rounds.

  In \cite{atserias_quantum_2019}, the problem was solved by extending the question and answer sets. Instead of having questions in $V(G)$ and answers in $V(H)$, the game now has both questions and answers in $V(G) \sqcup V(H)$. Given an element of $V(G)$, the players have to answer with an element in $V(H)$ and vice versa. After the players answer, the referee has access to four vertices $g_1, g_2 \in V(G)$ and $h_1, h_2 \in V(H)$. The players win if 
  \begin{equation}\label{eq:clisogamecond}
    \operatorname{rel}(g_1, g_2) = \operatorname{rel}(h_1, h_2),
    \tag{$\star$}
  \end{equation}
  where $\operatorname{rel}(x, y) \in \{=, \neq, \sim, \not\sim\}$ encodes the possible relations between two vertices. It is then possible to establish surjectivity, since when receiving an element of $x \in V(H)$, the players intuitively have to answer with a preimage of $x$. Condition (\ref{eq:clisogamecond}) then guarantees that the answers are consistent: If Alice receives $h_1$ and answers with $g_1$, and Bob receives $g_1$, then he has to answer with $h_1$.

  We can extend this idea to quantum questions and answers. The disjoint union of quantum sets is given by the direct sum, while (\ref{eq:clisogamecond}) can be translated similarly to the induced subgraph game. The idea is to treat the four possible cases of question and answer combinations separately. For any fixed combination, the constraints are the same as for the induced subgraph game. The only difference between combinations is which elements count as inputs and which as outputs. Graphically, this corresponds to permutations of dangling wires, which suggests the following definition in terms of the partial transposes $(\argp)\prtranspose$, $(\argp)\pltranspose$.
  
  \begin{definition}
    The \emph{isomorphism game} $\Lambda_{G \cong H}$ is defined by the rule function
    \begin{equation*}
      \lambda_{G \cong H} = \lambda_{G \leq H} \oplus \lambda_{G \leq H}\prtranspose \oplus \lambda_{G \leq H}\pltranspose \oplus \lambda_{G \leq H}\transpose
    \end{equation*}
    with question set
    \begin{equation*}
      [V(G) \otimes V(G)\op] \oplus [V(G) \otimes V(H)] \oplus [V(H) \otimes V(G)] \oplus [V(H) \otimes V(H)\op]
    \end{equation*}
    and answer set
    \begin{equation*}
      [V(H) \otimes V(H)\op] \oplus [V(H) \otimes V(G)] \oplus [V(G) \otimes V(H)] \oplus [V(G) \otimes V(G)\op].
    \end{equation*}
  \end{definition}
  
  \begin{remark}
    The reader may wonder why the middle summands of the question and answer sets do not make use of the opposite algebras $V(G)\op$ and $V(H)\op$, such that the question and answer sets simplify to $(V(G) \oplus V(H)) \otimes (V(G) \oplus V(H))\op$. This would be the expected type of a synchronous game played on the disjoint union of $V(G)$ and $V(H)$. The reason is that the corresponding terms of $\lambda_{G \cong H}$ compare Alice's questions to Bob's answers or vice versa. This would then mean comparing elements of an algebra to elements of its opposite. Although these spaces are equal as vector spaces, they should nevertheless be seen as different ``languages''. It turns out that ignoring this problem would yield a game that fails to capture classical isomorphism of quantum graphs. 
  \end{remark}

  The choice of opposite convention is moreover justified by the following lemma.
  
  \begin{lemma}\label{lem:partrschurcommute}
    Let $X, Y$ be quantum sets and let $E, F\colon X \otimes X \to Y \otimes Y$ be linear maps. Then it holds that
    \begin{equation*}
      E\prtranspose \star F \prtranspose = (E \ast F)\prtranspose \qquad\text{and}\qquad 
      E\pltranspose \star F \pltranspose = (E \ast F)\pltranspose
    \end{equation*}
    where $\star$ denotes the Schur product on $X \otimes Y \to Y \otimes X$ and $\ast$ denotes the Schur product on  $X \otimes X\op \to Y \otimes Y\op$.
    \begin{proof}
      We show this for the right-hand partial transpose. The other case follows from the same argument. We have
      \begin{equation}\label{eq:schurproddoublepartr}
        \begin{tikzpicture}
	\begin{pgfonlayer}{nodelayer}
		\node [style=map] (0) at (-3.625, 0) {$E$};
		\node [style=none] (2) at (-3.875, 0.25) {};
		\node [style=none] (3) at (-3.375, 0.25) {};
		\node [style=none] (4) at (-3.875, -0.25) {};
		\node [style=none] (5) at (-3.375, -0.25) {};
		\node [style=none] (10) at (-3, -0.25) {};
		\node [style=none] (11) at (-3, 0.25) {};
		\node [style=none] (12) at (-2.875, 0.5) {};
		\node [style=none] (13) at (-2.875, -0.5) {};
		\node [style=map] (14) at (-2.125, 0) {$F$};
		\node [style=none] (15) at (-2.375, 0.25) {};
		\node [style=none] (16) at (-1.875, 0.25) {};
		\node [style=none] (17) at (-2.375, -0.25) {};
		\node [style=none] (18) at (-1.875, -0.25) {};
		\node [style=none] (19) at (-1.5, -0.25) {};
		\node [style=none] (20) at (-1.5, 0.25) {};
		\node [style=none] (21) at (-1.375, 0.5) {};
		\node [style=none] (22) at (-1.375, -0.5) {};
		\node [style=none] (23) at (-2.375, 0.5) {};
		\node [style=none] (24) at (-2.375, -0.5) {};
		\node [style=none] (25) at (-3.875, 0.5) {};
		\node [style=none] (26) at (-3.875, -0.5) {};
		\node [style=none] (27) at (-1.375, 0.5) {};
		\node [style=none] (28) at (-2.875, 0.5) {};
		\node [style=none] (29) at (-3.125, 1.25) {};
		\node [style=none] (31) at (-2.125, 1.25) {};
		\node [style=none] (32) at (-3.125, 1.75) {};
		\node [style=none] (33) at (-2.125, 1.375) {};
		\node [style=none] (34) at (-1.375, -0.5) {};
		\node [style=none] (35) at (-2.875, -0.5) {};
		\node [style=none] (36) at (-3.125, -1.25) {};
		\node [style=none] (37) at (-2.125, -1.25) {};
		\node [style=none] (38) at (-3.125, -1.75) {};
		\node [style=none] (39) at (-2.125, -1.375) {};
		\node [style=none] (40) at (-1.375, -1.375) {};
		\node [style=none] (41) at (-0.875, 1.75) {};
		\node [style=none] (42) at (-0.875, -1.75) {};
		\node [style=none] (43) at (-1.375, 1.375) {};
		\node [style=map] (44) at (1.25, 0) {$E$};
		\node [style=none] (45) at (1, 0.25) {};
		\node [style=none] (46) at (1.5, 0.25) {};
		\node [style=map] (51) at (2.75, 0) {$F$};
		\node [style=none] (52) at (2.5, 0.25) {};
		\node [style=none] (53) at (3, 0.25) {};
		\node [style=none] (56) at (2.25, 1.75) {};
		\node [style=none] (57) at (2, 1.5) {};
		\node [style=none] (58) at (2.5, 1.5) {};
		\node [style=none] (59) at (2.25, 2) {};
		\node [style=none] (63) at (1.75, 2) {};
		\node [style=none] (65) at (1.75, 1) {};
		\node [style=none] (66) at (0, 0) {=};
		\node [style=none] (67) at (1, -0.25) {};
		\node [style=none] (68) at (1.5, -0.25) {};
		\node [style=none] (69) at (2.5, -0.25) {};
		\node [style=none] (70) at (3, -0.25) {};
		\node [style=none] (71) at (2.25, -1.75) {};
		\node [style=none] (72) at (2, -1.5) {};
		\node [style=none] (73) at (2.5, -1.5) {};
		\node [style=none] (74) at (2.25, -2) {};
		\node [style=none] (75) at (1.75, -2) {};
		\node [style=none] (76) at (1.75, -1) {};
	\end{pgfonlayer}
	\begin{pgfonlayer}{edgelayer}
		\draw [style=x-wire, in=-90, out=-90, looseness=2.00] (10.center) to (5.center);
		\draw [style=a-wire, in=90, out=90, looseness=2.00] (3.center) to (11.center);
		\draw [style=a-gap-wire, in=90, out=-90] (11.center) to (13.center);
		\draw [style=x-gap-wire, in=270, out=90] (10.center) to (12.center);
		\draw [style=x-wire, in=-90, out=-90, looseness=2.00] (19.center) to (18.center);
		\draw [style=a-wire, in=90, out=90, looseness=2.00] (16.center) to (20.center);
		\draw [style=a-gap-wire, in=90, out=-90] (20.center) to (22.center);
		\draw [style=x-gap-wire, in=270, out=90] (19.center) to (21.center);
		\draw [style=x-gap-wire] (21.center) to (27.center);
		\draw [style=x-gap-wire] (24.center) to (17.center);
		\draw [style=x-gap-wire] (26.center) to (4.center);
		\draw [style=a-wire] (2.center) to (25.center);
		\draw [style=x-wire] (12.center) to (28.center);
		\draw [style=a-wire] (15.center) to (23.center);
		\draw [style=a-wire, in=0, out=90] (23.center) to (29.center);
		\draw [style=a-wire, in=-180, out=90] (25.center) to (29.center);
		\draw [style=x-wire, in=0, out=90] (27.center) to (31.center);
		\draw [style=x-wire, in=90, out=-180] (31.center) to (28.center);
		\draw [style=x-wire] (31.center) to (33.center);
		\draw [style=a-wire] (29.center) to (32.center);
		\draw [style=a-wire] (35.center) to (13.center);
		\draw [style=a-wire] (34.center) to (22.center);
		\draw [style=x-wire, in=180, out=-90] (26.center) to (36.center);
		\draw [style=x-wire, in=-90, out=0] (36.center) to (24.center);
		\draw [style=x-wire] (38.center) to (36.center);
		\draw [style=a-wire, in=180, out=-90] (35.center) to (37.center);
		\draw [style=a-wire, in=-90, out=0] (37.center) to (34.center);
		\draw [style=a-wire] (37.center) to (39.center);
		\draw [style=a-wire, in=-105, out=-90, looseness=1.50] (39.center) to (40.center);
		\draw [style=a-gap-wire, in=-90, out=75] (40.center) to (41.center);
		\draw [style=x-wire, in=105, out=90, looseness=1.50] (33.center) to (43.center);
		\draw [style=x-gap-wire, in=-75, out=90] (42.center) to (43.center);
		\draw [style=a-wire, in=-180, out=90] (57.center) to (56.center);
		\draw [style=a-wire] (56.center) to (59.center);
		\draw [style=a-wire, in=0, out=90] (58.center) to (56.center);
		\draw [style=a-gap-wire, in=90, out=-90, looseness=0.75] (57.center) to (53.center);
		\draw [style=a-wire, in=180, out=90] (45.center) to (65.center);
		\draw [style=a-wire, in=0, out=90] (52.center) to (65.center);
		\draw [style=a-wire] (65.center) to (63.center);
		\draw [style=a-gap-wire, in=90, out=-90, looseness=0.75] (58.center) to (46.center);
		\draw [style=x-wire, in=180, out=-90] (72.center) to (71.center);
		\draw [style=x-wire] (71.center) to (74.center);
		\draw [style=x-wire, in=0, out=-90] (73.center) to (71.center);
		\draw [style=x-gap-wire, in=-90, out=90, looseness=0.75] (72.center) to (70.center);
		\draw [style=x-wire, in=-180, out=-90] (67.center) to (76.center);
		\draw [style=x-wire, in=0, out=-90] (69.center) to (76.center);
		\draw [style=x-wire] (76.center) to (75.center);
		\draw [style=x-gap-wire, in=-90, out=90, looseness=0.75] (73.center) to (68.center);
	\end{pgfonlayer}
\end{tikzpicture}

      \end{equation}
      since
      \begin{equation*}
        \begin{tikzpicture}
	\begin{pgfonlayer}{nodelayer}
		\node [style=none] (0) at (-2, -0.25) {};
		\node [style=none] (1) at (-1.25, -0.25) {};
		\node [style=none] (2) at (-2.5, -0.25) {};
		\node [style=none] (3) at (-3.25, -0.25) {};
		\node [style=none] (4) at (-1.625, 0.125) {};
		\node [style=none] (5) at (-1.625, 0.25) {};
		\node [style=none] (6) at (-0.75, -0.75) {};
		\node [style=none] (7) at (-0.75, 0.25) {};
		\node [style=none] (8) at (-2.5, 0.75) {};
		\node [style=none] (9) at (-3.25, 0.75) {};
		\node [style=none] (10) at (0, 0) {=};
		\node [style=none] (11) at (0.75, 0.75) {};
		\node [style=none] (12) at (1.5, 0.75) {};
		\node [style=none] (13) at (1.125, -0.5) {};
		\node [style=none] (14) at (0.75, -0.125) {};
		\node [style=none] (15) at (1.5, -0.125) {};
		\node [style=none] (16) at (1.125, -0.75) {};
	\end{pgfonlayer}
	\begin{pgfonlayer}{edgelayer}
		\draw [style=x-gap-wire, in=-90, out=-90, looseness=1.50] (2.center) to (1.center);
		\draw [style=x-wire, in=-90, out=-90, looseness=1.50] (0.center) to (3.center);
		\draw [style=x-wire, in=0, out=90] (1.center) to (4.center);
		\draw [style=x-wire, in=-180, out=90] (0.center) to (4.center);
		\draw [style=x-wire] (4.center) to (5.center);
		\draw [style=x-wire, in=90, out=90, looseness=1.75] (5.center) to (7.center);
		\draw [style=x-wire] (6.center) to (7.center);
		\draw [style=x-wire] (3.center) to (9.center);
		\draw [style=x-wire] (2.center) to (8.center);
		\draw [style=x-wire, in=180, out=-90] (14.center) to (13.center);
		\draw [style=x-wire] (13.center) to (16.center);
		\draw [style=x-wire, in=0, out=-90] (15.center) to (13.center);
		\draw [style=x-gap-wire, in=-90, out=90, looseness=0.75] (14.center) to (12.center);
		\draw [style=x-gap-wire, in=-90, out=90, looseness=0.75] (15.center) to (11.center);
	\end{pgfonlayer}
\end{tikzpicture}
 \qquad\quad\text{and}\quad\qquad \begin{tikzpicture}
	\begin{pgfonlayer}{nodelayer}
		\node [style=none] (0) at (1.75, 0.25) {};
		\node [style=none] (1) at (2.5, 0.25) {};
		\node [style=none] (2) at (1.25, 0.25) {};
		\node [style=none] (3) at (0.5, 0.25) {};
		\node [style=none] (4) at (2.125, -0.125) {};
		\node [style=none] (5) at (2.125, -0.25) {};
		\node [style=none] (6) at (3, 0.75) {};
		\node [style=none] (7) at (3, -0.25) {};
		\node [style=none] (8) at (1.25, -0.75) {};
		\node [style=none] (9) at (0.5, -0.75) {};
		\node [style=none] (10) at (3.75, 0) {=};
		\node [style=none] (11) at (4.5, -0.75) {};
		\node [style=none] (12) at (5.25, -0.75) {};
		\node [style=none] (13) at (4.875, 0.5) {};
		\node [style=none] (14) at (4.5, 0.125) {};
		\node [style=none] (15) at (5.25, 0.125) {};
		\node [style=none] (16) at (4.875, 0.75) {};
	\end{pgfonlayer}
	\begin{pgfonlayer}{edgelayer}
		\draw [style=a-gap-wire, in=90, out=90, looseness=1.50] (2.center) to (1.center);
		\draw [style=a-gap-wire, in=90, out=90, looseness=1.50] (0.center) to (3.center);
		\draw [style=a-wire, in=0, out=-90] (1.center) to (4.center);
		\draw [style=a-wire, in=180, out=-90] (0.center) to (4.center);
		\draw [style=a-wire] (4.center) to (5.center);
		\draw [style=a-wire, in=-90, out=-90, looseness=1.75] (5.center) to (7.center);
		\draw [style=a-wire, in=-270, out=-90] (6.center) to (7.center);
		\draw [style=a-wire] (3.center) to (9.center);
		\draw [style=a-wire] (2.center) to (8.center);
		\draw [style=a-wire, in=-180, out=90] (14.center) to (13.center);
		\draw [style=a-wire] (13.center) to (16.center);
		\draw [style=a-wire, in=0, out=90] (15.center) to (13.center);
		\draw [style=a-gap-wire, in=90, out=-90, looseness=0.75] (14.center) to (12.center);
		\draw [style=a-gap-wire, in=90, out=-90, looseness=0.75] (15.center) to (11.center);
	\end{pgfonlayer}
\end{tikzpicture}
.
      \end{equation*}
      Taking the partial transpose of both sides of \cref{eq:schurproddoublepartr} then recovers the statement of the lemma.
    \end{proof}
  \end{lemma}

  We can use \cref{lem:partrschurcommute} to prove that $\Lambda_{G \cong H}$ is indeed a game.

  \begin{proposition}
    The isomorphism game is a game.
    \begin{proof}
      It suffices to show that all the summands are games. For the first summand this is clear. The last summand follows from reality of $\lambda_{G \leq H}$: We have $\lambda_{G \leq H}\transpose = \lambda_{G \leq H}\adjoint = \lambda_{H \leq G}$. The remaining two summands follow from \cref{lem:partrschurcommute}. Clearly, the partial transpose preserves realness, and the lemma shows that $\lambda_{G \leq H}\prtranspose$ and $\lambda_{G \leq H}\pltranspose$ are Schur idempotent since $\lambda_{G \leq H}$ is.
    \end{proof}
  \end{proposition}

  Moreover, we can show that the isomorphism game is synchronous.

  \begin{proposition}\label{prop:isogamesync}
    The isomorphism game is synchronous.  
    \begin{proof}
      We have to show that $\lambda_{G \cong H}$, viewed as a map 
      \begin{equation*}
        (V(G) \oplus V(H)) \otimes (V(G) \oplus V(H)) \to (V(H) \oplus V(G)) \otimes (V(H) \oplus V(G))
      \end{equation*}
      satisfies 
      \begin{equation}\label{eq:isogamesynccond}
        \input{./diagrams/game-iso-sync-cond.tikz}
      \end{equation}
      where the sharing maps are of $V(G) \oplus V(H)$ and $V(H) \oplus V(G)$ respectively. We first decompose $(V(G) \oplus V(H)) \otimes (V(G) \oplus V(H))$ as 
      \begin{equation*}
        [V(G) \otimes V(G)\op] \oplus [V(G) \otimes V(H)] \oplus [V(H) \otimes V(G)] \oplus [V(H) \otimes V(H)\op]
      \end{equation*}
      so we can make use of the direct sum decomposition of $\lambda_{G \cong H}$. Since comultiplication is summandwise, the off-diagonal summands are zero on both sides of \cref{eq:isogamesynccond}. On the $V(G) \otimes V(G)$ summand, the two sides are equal by synchronicity of $\lambda_{G \leq H}$. For the $V(H) \otimes V(H)$ summand, note that $\lambda_{G \leq H}\transpose = \lambda_{G \leq H}\adjoint = \lambda_{H \leq G}$ which is synchronous. It follows that \cref{eq:isogamesynccond} holds and thus $\lambda_{G \cong H}$ is synchronous.
    \end{proof}
  \end{proposition}
  
  We can also show that the game indeed captures classical isomorphism of quantum graphs. To that end, we will consider the summands individually. We have seen that the summands are all games, so a natural first question is what their perfect strategies correspond to. We have seen this for the first summand, which is just the induced subgraph game $\Lambda_{G \leq H}$, and the last summand, which turns out to be the induced subgraph game $\Lambda_{H \leq G}$. It remains to consider the summands $\lambda_{G \leq H}\pltranspose$ and $\lambda_{G \leq H}\prtranspose$. Since $\Lambda_{G \leq H}$ is the commuting product of $\Lambda_{\hookrightarrow}$ and $\Lambda_{G \rightrightarrows H}$, it follows by \cref{lem:partrschurcommute} that $\Lambda_{G \leq H}\prtranspose$ is the commuting product of $\Lambda_{\hookrightarrow}\prtranspose$ and $\Lambda_{G \rightrightarrows H}\prtranspose$. An analogous result holds for $\Lambda_{G \leq H}\pltranspose$. It thus suffices to understand the perfect deterministic strategies of $\Lambda_{\hookrightarrow}\prtranspose$ and $\Lambda_{G \rightrightarrows H}\prtranspose$. We begin with the former.

  \begin{lemma}\label{lem:indsubgamepartrchar}
     Let $\varphi_1\colon V(G) \to V(H)$ and $\varphi_2\colon V(H) \to V(G)$ be classical functions. Then the following are equivalent.
     \begin{enumerate}
       \item $\varphi_1 \otimes \varphi_2$ is perfect for $\Lambda_{\hookrightarrow}\prtranspose$,
       \item $\varphi_2 \otimes \varphi_1$ is perfect for $\Lambda_{\hookrightarrow}\pltranspose$,
       \item $\varphi_1$ and $\varphi_2$ are bijections with $\varphi_2 = \varphi_1\adjoint$.
     \end{enumerate}
     \begin{proof}
       Suppose that $\varphi_1$ and $\varphi_2$ are bijections with $\varphi_2 = \varphi_1\adjoint$. Then $\varphi_1$ is in particular an injective classical function, so by \cref{prop:injfuncgameclcorresp} $\varphi_1 \otimes \varphi_1$ is a perfect strategy for $\Lambda_{\hookrightarrow}$. Per definition, we thus have
       \begin{equation*}
         (\varphi_1 \otimes \varphi_1) \ast \lambda_{\hookrightarrow} = \varphi_1 \otimes \varphi_1.
       \end{equation*}
       By \cref{lem:partrschurcommute}, this is equivalent to
       \begin{equation*}
         (\varphi_1 \otimes \varphi_1)\prtranspose \star \lambda_{\hookrightarrow}\prtranspose = (\varphi_1 \otimes \varphi_1)\prtranspose.
       \end{equation*}
       By reality of $\varphi_1$, we have 
       \begin{equation*}
         (\varphi_1 \otimes \varphi_1)\prtranspose = \varphi_1 \otimes \varphi_1\adjoint = \varphi_1 \otimes \varphi_2,
       \end{equation*}
       so $\varphi_1 \otimes \varphi_2$ is perfect for $\Lambda_{\hookrightarrow}\prtranspose$. 
       The converse is slightly more involved. We may compute $\lambda_{\hookrightarrow}\prtranspose$ explicitly as
       \begin{equation*}
         \input{./diagrams/game-inj-func-ptr.tikz}
       \end{equation*}
       Denote
       \begin{equation*}
         \input{./diagrams/lem-injfunc-ptr-char/r1-def.tikz} \qquad\quad\text{and}\quad\qquad \input{./diagrams/lem-injfunc-ptr-char/r2-def.tikz} 
       \end{equation*}
       such that 
       \begin{equation*}
         \lambda_{\hookrightarrow}\prtranspose \quad=\quad \input{./diagrams/lem-injfunc-ptr-char/game-inj-func-ptr-rewr.tikz}
       \end{equation*}
       Since the first term is the Schur product unit, it follows that $\varphi_1 \otimes \varphi_2$ is perfect for $\Lambda_{\hookrightarrow}\prtranspose$ if and only if
       \begin{equation}\label{eq:injfuncgameptrcondeq}
         (\varphi_1 \otimes \varphi_2) \star (R_1 + R_2) = 0.
       \end{equation}

       A routine computation shows that $R_1 \star R_1 = R_1$, $R_2 \star R_2 = R_2$, and $R_1 \star R_2 = R_2 \star R_1 = 0$. Schur multiplying \cref{eq:injfuncgameptrcondeq} from the right with $R_1$ and $R_2$ yields the two conditions 
       \begin{equation*}
         (\varphi_1 \otimes \varphi_2) \star R_1 = 0 \qquad\text{and}\qquad (\varphi_1 \otimes \varphi_2) \star R_2 = 0
       \end{equation*}
       and hence $(\varphi_1 \otimes \varphi_2) \star R_1 = (\varphi_1 \otimes \varphi_2) \star R_2$. Graphically, the condition reads
       \begin{equation*}
         \input{./diagrams/lem-injfunc-ptr-char/win-cond-r.tikz}\enspace.
       \end{equation*}
       Cancelling equal terms and applying counits at the top then yields
       \begin{equation*}
         \input{./diagrams/lem-injfunc-ptr-char/win-cond-r-rewr.tikz}
       \end{equation*}
       by counitality of quantum functions.
       Finally, bending the right-hand wire upwards then yields
       \begin{equation*}
         \input{./diagrams/lem-injfunc-ptr-char/phi-transposes.tikz}
       \end{equation*}
       Since $\varphi_1$ is a quantum function, we have $\varphi_2\transpose = \varphi_2\adjoint$, and since $\varphi_2 = \varphi_1\adjoint$ is a quantum function, $\varphi_1$ and $\varphi_2$ must be quantum bijections. The case for the opposite partial transpose is completely analogous.
     \end{proof}
  \end{lemma}

  For $\Lambda_{G \rightrightarrows H}\prtranspose$ we will only need sufficient conditions on perfect strategies.
  
  \begin{lemma}\label{lem:ptrstronghomgamesufcond}
    Let $G$ and $H$ be quantum graphs and $\varphi\colon G \to H$ an isomorphism. Then 
    \begin{enumerate}
      \item $\varphi \otimes \varphi\adjoint$ is a perfect deterministic strategy for $\Lambda_{G \rightrightarrows H}\prtranspose$,
      \item $\varphi\adjoint \otimes \varphi$ is a perfect deterministic strategy for $\Lambda_{G \rightrightarrows H}\pltranspose$.
    \end{enumerate}
    \begin{proof}
      Again, we show this only for the right-hand partial transpose. The other case is analogous. Since $\varphi$ is an isomorphism, it is in particular a strong homomorphism. By \cref{cor:stronghomgameclchar}, it follows that $\varphi \otimes \varphi$ is a perfect deterministic strategy for $\Lambda_{G \rightrightarrows H}$, that is
      \begin{equation*}
        (\varphi \otimes \varphi) \ast \lambda_{G \rightrightarrows H} = \varphi \otimes \varphi.
      \end{equation*}
      \cref{lem:partrschurcommute} then implies
      \begin{equation*}
        (\varphi \otimes \varphi)\prtranspose \star \lambda_{G \rightrightarrows H}\prtranspose = (\varphi \otimes \varphi)\prtranspose
      \end{equation*}
      from where
      \begin{equation*}
        (\varphi \otimes \varphi)\prtranspose = \varphi \otimes \varphi\adjoint
      \end{equation*}
      implies the statement of the lemma.
    \end{proof}
  \end{lemma}

  We later want to show that the marginals of perfect deterministic strategies for $\Lambda_{G \cong H}$ are given by block off-diagonal maps
  \begin{equation*}
    \Phi = \begin{pmatrix}
      0 & \psi\\
      \vartheta & 0
    \end{pmatrix}.
  \end{equation*}
  where $\psi$ and $\vartheta$ are classical functions. The four possible tensor product combinations of $\psi$ and $\vartheta$ will then distribute nicely over the four games. Since the marginals of deterministic strategies must be classical functions, we need to show that this is well-defined.

  \begin{lemma}\label{lem:clfuncblocksum}
    Let $X$ and $Y$ be quantum sets. A linear map $\Phi\colon X \oplus Y \to X \oplus Y$ of the form
    \begin{equation*}
    \begin{pmatrix}
      0 & \psi\\
      \vartheta & 0
    \end{pmatrix}
    \end{equation*}
    is a classical function if and only if $\psi\colon Y \to X$ and $\vartheta\colon X \to Y$ are classical functions.
    \begin{proof}
      Consider the canonical isometries $\iota_X \colon X \to X \oplus Y$ and $\iota_Y \colon Y \to X \oplus Y$ embedding $X$ and $Y$ into their direct sum. The corresponding coisometries simply drop one of the summands. This implies that the isometries are counital (trace-preserving) non-unital $*$-homomorphisms, while the coisometries are (unital) $*$-homomorphisms. Since they are each others adjoints, the isometries are moreover $*$-cohomomorphisms, while the coisometries are unital non-counital $*$-cohomomorphisms. Moreover, the property of being $*$-preserving is equivalent to being real, so we have $\iota_X\adjoint = \iota_X\transpose$ and $\iota_Y\adjoint = \iota_Y\transpose$. 

      We now show the slightly stronger statement that the equivalence claimed in the lemma holds for the properties of comultiplicativity, counitality, and reality individually. First note that we can write $\Phi$ in terms of the isometries as
      \begin{equation*}
        \Phi = \iota_X \circ  \psi \circ \iota_Y\adjoint + \iota_Y \circ \vartheta \circ \iota_X\adjoint.
      \end{equation*}
      It then follows that $\Phi$ is comultiplicative if and only if $\psi$ and $\vartheta$ are. The forward direction follows from the following chain of equations.
      \begin{equation*}
        \input{./diagrams/lem-qfunc-dsum/sum-comult-to-summand-comult.tikz}
      \end{equation*}
      The case for $\vartheta$ is completely analogous. For the converse, we have
      \allowdisplaybreaks
      \begin{align*}
        \input{./diagrams/lem-qfunc-dsum/summand-comult-to-sum-comult-0.tikz} \quad&=\quad \input{./diagrams/lem-qfunc-dsum/summand-comult-to-sum-comult.tikz}\\
                                                                     &=\quad \input{./diagrams/lem-qfunc-dsum/summand-comult-to-sum-comult-2.tikz}\\
                                                                     &=\quad \input{./diagrams/lem-qfunc-dsum/summand-comult-to-sum-comult-3.tikz}\\
                                                                     &=\quad \input{./diagrams/lem-qfunc-dsum/summand-comult-to-sum-comult-4.tikz}
      \end{align*}
      The cross terms are zero since
      \begin{equation*}
        \input{./diagrams/lem-qfunc-dsum/iso-annihilation.tikz} \quad=\quad 0.
      \end{equation*}
      Proving that $\Phi$ is counital if and only if $\psi$ and $\vartheta$ are requires a slightly more nuanced argument. The backward direction is clear: We have
      \begin{equation*}
        \input{./diagrams/lem-qfunc-dsum/summand-counit-to-sum-counit.tikz}
      \end{equation*}
      For the forward direction, note that $\Phi \circ \iota_Y = \iota_X \circ \psi$ has no $X$ component. On this fragment $\iota_Y\adjoint$ is counital, so we get
      \begin{equation*}
        \input{./diagrams/lem-qfunc-dsum/sum-counit-to-summand-counit.tikz}
      \end{equation*}
      as desired. The same argument works for $\vartheta$.
      Finally, the case for reality is clear from the block decomposition of $\Phi$.
    \end{proof}
  \end{lemma}

  We can now prove the following characterisation of perfect deterministic strategies for the isomorphism game.

  \begin{proposition}\label{prop:isogameclstratcor}
    There is a one-to-one correspondence between perfect deterministic strategies for the isomorphism game $\Lambda_{G \cong H}$ and isomorphisms $G \to H$.
    \begin{proof}
      We first prove that any isomorphism $\varphi\colon G \to H$ gives rise to a perfect deterministic strategy. We define a map $\Phi\colon V(G) \oplus V(H) \to V(G) \oplus V(H)$ by
      \begin{equation*}
        \Phi \coloneqq \begin{pmatrix}
          0 & \varphi\adjoint\\
          \varphi & 0 
        \end{pmatrix}.
      \end{equation*}
      Now $\varphi$ is a bijective classical function, which means that $\varphi\colon V(G) \to V(H)$ is a classical function and $\varphi\adjoint \colon V(H) \to V(G)$ is a classical function. It follows from \cref{lem:clfuncblocksum} that $\Phi$ is a classical function. It follows that $\Phi \otimes \Phi$ is also a classical function, both 
      \begin{equation*}
        (V(G) \oplus V(H)) \otimes (V(G) \oplus V(H)) \to (V(G) \oplus V(H)) \otimes (V(G) \oplus V(H))
      \end{equation*}
      and 
      \begin{align*}
      &[V(G) \otimes V(G)\op] \oplus [V(G) \otimes V(H)] \oplus [V(H) \otimes V(G)] \oplus [V(H) \otimes V(H)\op]\\
      \to~ &[V(H) \otimes V(H)\op] \oplus [V(H) \otimes V(G)] \oplus [V(G) \otimes V(H)] \oplus [V(G) \otimes V(G)\op].
    \end{align*}
    It is thus a valid candidate to be a perfect strategy for $\Lambda_{G \cong H}$. Now recall that $\Phi \otimes \Phi$ is a perfect strategy for $\Lambda_{G \cong H}$ if
      \begin{equation}\label{eq:isogameperfstrat}
        \input{./diagrams/prop-isogame-detstrats/wincond.tikz}.
      \end{equation}
      Comparing the two sides summand-wise shows that \cref{eq:isogameperfstrat} holds if and only if
      \begin{equation}\label{eq:isogameperfstratdecomp}
        \begin{aligned}\input{./diagrams/prop-isogame-detstrats/wincond-nn.tikz} \qquad&\qquad \input{./diagrams/prop-isogame-detstrats/wincond-na.tikz}\\ 
          \input{./diagrams/prop-isogame-detstrats/wincond-an.tikz} \qquad&\qquad \input{./diagrams/prop-isogame-detstrats/wincond-aa.tikz}\enspace.
        \end{aligned}
      \end{equation}
      By \cref{prop:indsubgameclchar} the first equation holds if and only if $\varphi$ is an injective strong homomorphism $G \to H$. This holds by \cref{prop:qisoisstronghom}. By reality of rule functions, the last equation is the adjoint of the first and thus also holds. 
      To show that \cref{eq:isogameperfstrat} holds, it remains to consider the summands $\lambda_{G \leq H}\prtranspose$ and $\lambda_{G \leq H}\pltranspose$. We consider the former, the latter is completely analogous. We have seen that $\Lambda_{G \leq H}\prtranspose$ is the commuting product of $\Lambda_{G \rightrightarrows H}\prtranspose$ and $\Lambda_{\hookrightarrow}\prtranspose$. It thus suffices by \cref{prop:commprodadd} that $\varphi \otimes \varphi\adjoint$ is a perfect strategy for both of them, which follows from \cref{lem:indsubgamepartrchar,lem:ptrstronghomgamesufcond}.

      The backward direction proceeds along the same lines. It suffices to show that any perfect deterministic strategy $\Phi$ for $\Lambda_{G \cong H}$ is of the form
      \begin{equation*}
        \Phi = \begin{pmatrix}
          0 & \psi\\
          \vartheta & 0
        \end{pmatrix}
      \end{equation*}
      \cref{eq:isogameperfstrat} then decomposes as in (\ref{eq:isogameperfstratdecomp}), with $\vartheta$ replacing $\varphi$ and $\psi$ replacing $\varphi\adjoint$. Moreover, by \cref{lem:clfuncblocksum}, $\psi$ and $\vartheta$ are classical functions. By \cref{lem:indsubgamepartrchar}, the middle terms then force $\psi = \vartheta\adjoint$ and that $\vartheta$ is a bijection, while the first term forces $\vartheta$ to be an injective strong homomorphism $G \to H$. \cref{prop:qisosarebijstrhoms} then implies that $\vartheta$ must be an isomorphism $G \to H$. 
      To show that $\Phi$ is indeed of the desired form, we plug in units and counits in the right-hand legs of \cref{eq:isogameperfstrat}. By counitality of $\Phi$ this implies that
      \begin{equation*}
        \input{./diagrams/prop-isogame-detstrats/Phi-from-lambda.tikz}\enspace.
      \end{equation*}
      It suffices to show that $\iota_{V(G)}\adjoint \circ \Phi \circ \iota_{V(G)} = 0$ and $\iota_{V(H)}\adjoint \circ \Phi \circ \iota_{V(H)} = 0$. Indeed, abbreviating $\iota_G \coloneqq \iota_{V(G)}$ and $\iota_H \coloneqq \iota_{V(H)}$, we find that
      \begin{equation*}
        \input{./diagrams/prop-isogame-detstrats/Phi-nodiag-blocks.tikz} \quad=\quad 0,
      \end{equation*}
      since
      \begin{equation*}
        \input{./diagrams/prop-isogame-detstrats/lambda-iso-sandwich.tikz} \quad=\quad 0.
      \end{equation*}
      The other equation follows analogously. This completes the proof.
    \end{proof}
  \end{proposition}
  
  It would be desirable if \cref{prop:isogameclstratcor} could be extended to quantum strategies, recovering the quantum isomorphisms of Musto, Reutter, and Verdon, that is bijective strong quantum homomorphisms $G \to H$. We fully expect this to be the case. Unfortunately, the following result poses an obstruction to proving it here.
  
  \begin{proposition}\label{prop:isogamenotpar}
    The isomorphism game is not parallelisable.
    \begin{proof}
      It suffices to show that the equation in \cref{def:parallelisable} fails for $\lambda_{G \cong H}$ for some choice of $G, H$. We show that it fails for $G = H = 0$, the empty quantum graphs.
      Observe that both the flip and the comultiplication are component-wise on the direct sum
      \begin{equation*}
      [V(G) \otimes V(G)\op] \oplus [V(G) \otimes V(H)] \oplus [V(H) \otimes V(G)] \oplus [V(H) \otimes V(H)\op].
      \end{equation*}
      It thus further suffices to show that it fails for one of the summands. We show that it fails for $\lambda_{G \leq H}\prtranspose \colon V(G) \otimes V(H) \to V(H) \otimes V(G)$. 

      \begin{claim}
        There exist non-classical quantum sets $V(G), V(H)$ such that $\lambda_{G \leq H}\prtranspose$ is invertible.  
      \end{claim}
      \begin{subproof}
        For notational convenience, let $X = V(G)$ and $Y = V(H)$.
        Composition with the flip map yields 
        \begin{equation*}
          \mu \enspace\coloneqq\enspace \Sigma \circ \lambda_{G \leq H}\prtranspose \quad=\quad \begin{tikzpicture}
	\begin{pgfonlayer}{nodelayer}
		\node [style=none] (0) at (-1.5, 0.75) {};
		\node [style=none] (1) at (-0.75, -0.75) {};
		\node [style=none] (2) at (-1.5, -0.75) {};
		\node [style=none] (3) at (-0.75, 0.75) {};
		\node [style=none] (4) at (0, 0) {$-$};
		\node [style=none] (5) at (-2, 0) {$2$};
		\node [style=none] (6) at (0.75, 0.75) {};
		\node [style=none] (7) at (1.5, -0.75) {};
		\node [style=none] (8) at (0.75, -0.75) {};
		\node [style=none] (9) at (1.5, 0.75) {};
		\node [style=x-frob] (10) at (0.75, -0.25) {};
		\node [style=x-frob] (11) at (0.75, 0.25) {};
		\node [style=none] (12) at (3.75, 0.75) {};
		\node [style=none] (13) at (3, -0.75) {};
		\node [style=none] (14) at (3.75, -0.75) {};
		\node [style=none] (15) at (3, 0.75) {};
		\node [style=a-frob] (16) at (3.75, -0.25) {};
		\node [style=a-frob] (17) at (3.75, 0.25) {};
		\node [style=none] (18) at (2.25, 0) {$-$};
		\node [style=none] (19) at (5.25, 0.75) {};
		\node [style=none] (20) at (5.25, -0.75) {};
		\node [style=x-frob] (21) at (5.25, -0.25) {};
		\node [style=x-frob] (22) at (5.25, 0.25) {};
		\node [style=none] (23) at (6, 0.75) {};
		\node [style=none] (24) at (6, -0.75) {};
		\node [style=a-frob] (25) at (6, -0.25) {};
		\node [style=a-frob] (26) at (6, 0.25) {};
		\node [style=none] (27) at (4.5, 0) {+};
	\end{pgfonlayer}
	\begin{pgfonlayer}{edgelayer}
		\draw [style=x-wire, in=-90, out=90] (2.center) to (0.center);
		\draw [style=a-gap-wire, in=-90, out=90] (1.center) to (3.center);
		\draw [style=a-gap-wire, in=-90, out=90] (7.center) to (9.center);
		\draw [style=x-wire] (11) to (6.center);
		\draw [style=x-wire] (8.center) to (10);
		\draw [style=x-wire, in=-90, out=90] (13.center) to (15.center);
		\draw [style=a-wire] (17) to (12.center);
		\draw [style=a-wire] (14.center) to (16);
		\draw [style=x-wire] (22) to (19.center);
		\draw [style=x-wire] (20.center) to (21);
		\draw [style=a-wire] (26) to (23.center);
		\draw [style=a-wire] (24.center) to (25);
	\end{pgfonlayer}
\end{tikzpicture}

        \end{equation*}
        which is a map $X \otimes Y \to X \otimes Y$.
        Note that this is a linear combination of mutually commuting projectors. Consequently, we can partition $X \otimes Y$ into four subspaces on which $\mu$ acts as a scalar: $X_0 \otimes Y_0$, $\C\mathbf{1} \otimes Y_0$, $X_0 \otimes \C\mathbf{1}$, $\C\mathbf{1} \otimes \C\mathbf{1}$, where $X_0 = \ker u_{X}\adjoint$, $Y_0 = \ker u_Y\adjoint$. The scalars can be determined by plugging in elements of the respective subspaces as $2, 2 - \dim X, 2 - \dim Y$ and $(\dim X - 1)(\dim Y - 1) + 1$. These scalars are non-zero whenever $\dim X \neq 2$ and $\dim Y \neq 2$. Consequently, there exists a choice of non-classical $X = V(G)$ and $Y = V(H)$ for which $\mu$ is invertible, and thus also $\lambda_{G \leq H}\prtranspose = \Sigma \mu$ is invertible.
      \end{subproof}

      The result now follows from the claim. Assume the equation in \cref{def:parallelisable} held. Multiplying both sides by $(\lambda_{G \leq H}\prtranspose)\inverse \otimes (\lambda_{G \leq H}\prtranspose)\inverse$ yields $m\adjoint = \sigma m\adjoint$. But if $V(G)$ and $V(H)$ are non-classical, the comultiplication cannot be cocommutative, contradiction.
    \end{proof}
  \end{proposition}
  
  \cref{prop:isogamenotpar} prevents us from applying the same proof strategy we used for the other games we have looked at. In particular, \cref{thm:qcorsgiveqpstrats} does not apply. We nevertheless expect that a similar approach as in the proof of the theorem can be used to prove the following conjecture. We leave this for future work.
  
  \begin{conjecture}
    There is a one-to-one correspondence between perfect correlations for the isomorphism game $\Lambda_{G \cong H}$ arising from quantum tensor strategies with respect to a cup state and quantum isomorphisms $G \to_\Hilb H$.
  \end{conjecture}

  We conclude this section by remarking that if $G$ and $H$ are the empty graph, the isomorphisms $G \to H$ are precisely the bijective functions $V(G) \to V(H)$. Plugging this into the definition of the isomorphism game yields the bijective function game.

  \begin{definition}
    The \emph{bijective function game} $\Lambda_{\leftrightarrow}$ is defined by the rule function
    \begin{equation*}
      \lambda_{\leftrightarrow} = \lambda_{\hookrightarrow} \oplus \lambda_{\hookrightarrow}\prtranspose \oplus \lambda_{\hookrightarrow}\pltranspose \oplus \lambda_{\hookrightarrow}\transpose
    \end{equation*}
    with question set
    \begin{equation*}
      (X \otimes X\op) \oplus (X \otimes Y) \oplus (Y \otimes X) \oplus (Y \otimes Y\op)
    \end{equation*}
    and answer set
    \begin{equation*}
      (Y \otimes Y\op) \oplus (Y \otimes X) \oplus (X \otimes Y) \oplus (X \otimes X\op).
    \end{equation*}
  \end{definition}

  \begin{proposition}
    There is a one-to-one correspondence between perfect deterministic strategies for the bijective function game $\Lambda_{\leftrightarrow}$ and bijections $X \to Y$.
    \begin{proof}
      Immediate corollary of \cref{prop:isogameclstratcor}.
    \end{proof}
  \end{proposition}

  \subsection{The Colouring Game}\label{ssec:colouring}
    The final game we will consider here is the colouring game. The colouring game was one of the first non-local games studied on graphs \cite{cleve_2004_consequences}. The idea is that Alice and Bob respectively receive a vertex of the graph and need to answer with its colour. They win if their colours are compatible, that is if the players receive the same vertex they need to answer with the same colour, and if the vertices are adjacent they need to answer with different colours. We can generalise this idea to the quantum setting through the following definition.

  \begin{definition}
    The \emph{colouring game} $\Lambda_{\chi, G, k}$ has as question set $V(G)$ and as answer set the classical set of $k$ elements. Its rule function is given by
    \begin{equation*}
      \lambda_{\chi, G, k} \quad=\quad \input{./diagrams/game-colouring.tikz}.
    \end{equation*}
  \end{definition}

  This is not the first time the colouring game has been defined for quantum graphs. A different approach was taken in \cite{brannan_quantumclassical_2022}, which is of a much more operator-algebraic flavour. Their version of the colouring game was then used to define the notion of \emph{quantum colourings} for quantum graphs. To understand this definition, we recall that a quantum graph $G$ may equivalently be seen as an operator space $S \subseteq M_n$ that is a bimodule over the commutant of $V(G)$. We can work with this definition in the graphical formalism by considering the projector onto $S$. It turns out that this projector is closely related to the edge relation of the quantum graph, see \cite[Section 4]{spitzer_unification_2026}. We will denote it by $\pproj{E(G)}$ to be consistent with the notation of that paper. We can now state the definitions of classical and quantum colourings of quantum graphs.

  \begin{definition}[Definition 2.15 in \cite{ganesan_spectral_2023}]\label{def:colouring}
    Let $G$ be a quantum graph with associated operator space $S$. Then $G$ admits a 
    \begin{itemize}
      \item \emph{classical $k$-colouring} if there exist projections $p_1, \dots, p_k \in V(G)$ with $\sum_s p_s = \identity_{V(G)}$ such that 
        \begin{equation*}
          p_s S p_s = 0
        \end{equation*}
    for all $s \in [k]$.
      \item \emph{quantum $k$-colouring} if there exists a finite-dimensional von Neumann algebra $\mathcal{N}$ and projections $p_1, \dots, p_k \in \mathcal{N} \otimes V(G)$ satisfying $\sum_s p_s = \identity_{\mathcal{N} \otimes V(G)}$ such that
        \begin{equation*}
          p_s (\identity_\mathcal{N} \otimes S) p_s = 0
        \end{equation*}
    for all $s \in [k]$.
    \end{itemize}
  \end{definition}

  Our version of the colouring game suggests another definition of quantum colourings. Namely, a quantum graph $G$ admits a quantum $k$-colouring in our sense if there exists a perfect correlation for $\Lambda_{\chi, G, k}$ realised by a quantum tensor strategy. Surprisingly, it turns out that the two definitions coincide.
  To see this, first observe that the element 
  \begin{equation*}
    \input{./diagrams/kn-graph-state.tikz}
  \end{equation*}
  in our definition of the colouring game is precisely the graph state corresponding to the complete classical graph on $k$ vertices. It follows that $\Lambda_{\chi, G, k}$ is equal to the homomorphism game $\Lambda_{G \to K_k}$.  \cref{cor:homqcorsqhomcor} thus implies that perfect correlations for $\Lambda_{\chi,G,k}$ realised by quantum tensor strategies correspond to quantum homomorphisms $G \to_\Hilb K_k$. It was already shown in \cite{spitzer_unification_2026} that classical homomorphisms $G \to K_k$ correspond to classical $k$-colourings of $G$. We further show here that quantum homomorphisms $G \to_\Hilb K_k$ yield quantum $k$-colourings of $G$.

  We begin by proving the following technical lemma, which is a straightforward consequence of linearity in the case where $\dim \Hilb = 1$, but requires some bookkeeping to prove for non-trivial $\Hilb$.
  
  \begin{lemma}\label{lem:algelemmapiso}
    Let $X$ be a quantum set and $\Hilb$ a finite-dimensional Hilbert space. There is a one-to-one correspondence between sets $\{x_1, \dots, x_k\} \subset B(\Hilb) \otimes X$ and linear maps $\psi\colon \C^k \otimes \Hilb \to \Hilb \otimes X$. The map $\psi$ is
    \begin{enumerate}
      \item multiplicative if and only if the elements satisfy $x_s x_t = \delta_{st} x_s$,
      \item real if and only if $x_s^* = x_s$,
      \item unital if and only if $\sum_s x_s = \identity_{B(\Hilb) \otimes X}$.
    \end{enumerate}
    \begin{proof}
      The first observation is that $B(\Hilb)$ is a \Cstar-algebra and can thus be represented as a $\dagger$-SSFM in $\FdHilb$. In particular, its multiplication is given by the pair of pants map and its unit by an $\Hilb$ cup. Now given a function $\psi \colon \C^k \otimes \Hilb \to \Hilb \otimes X$, we let 
      \begin{equation*}
        \input{./diagrams/elems-from-map.tikz}\enspace.
      \end{equation*}
      Conversely, given a set $\{x_1, \dots, x_k \} \subset B(\Hilb) \otimes X$ there exists by linearity a unique map $\psi'\colon \C^k \to B(\Hilb) \otimes X$ such that $\psi' \ket{i} = x_i$. Based on this, we let
      \begin{equation*}
        \input{./diagrams/map-from-elems.tikz}\enspace.
      \end{equation*}
      Clearly the two constructions are mutually inverse.
      Now $\psi$ is multiplicative if
      \begin{equation*}
        \input{./diagrams/map-multiplicative.tikz}.
      \end{equation*}
      Point 1 thus follows by linearity from the following chain of equations:
      \begin{equation*}
        \input{./diagrams/map-multiplicative-deriv.tikz}\enspace.
      \end{equation*}
      Further, $\psi$ is real if 
      \begin{equation*}
        \input{./diagrams/map-real.tikz}\enspace.
      \end{equation*}
      Recall that the \Cstar-involution is represented in the corresponding $\dagger$-SSFM by comultiplying the unit and applying the effect corresponding to the algebra element on one of the legs. Point 2 thus follows from the next chain of equations:
      \begin{equation*}
        \input{./diagrams/map-real-deriv.tikz}\enspace.
      \end{equation*}
      Finally, $\psi$ is unital if
      \begin{equation*}
        \input{./diagrams/map-unital.tikz}\enspace, 
      \end{equation*}
      so the equalities
      \begin{equation*}
        \input{./diagrams/psi-unit.tikz} \quad=\quad \sum_{i = 1}^k\quad \input{./diagrams/psi-elem.tikz} \quad=\quad \sum_{i = 1}^k\quad \input{./diagrams/xi-elem.tikz} \quad=\quad \input{./diagrams/unit-wire.tikz}\enspace.
      \end{equation*}
      imply Point 3.
    \end{proof}
  \end{lemma}

  We can now prove the desired correspondence. 
  The proof is essentially the same as in \cite{spitzer_unification_2026}. However, the additional Hilbert space wire proves a source of difficulty for our presentation. The proof of the classical case makes use of the ``double-wire formalism'', where a single quantum set wire is replaced by two parallel wires, refining the graphical calculus. For arbitrary quantum sets, this requires passing to the bicategorical setting of shaded string diagrams---see \cite{verdon_covariant_2024}---where horizontal juxtaposition represents horizontal composition of $1$-morphisms instead of the tensor product. On the other hand, our quantum homomorphisms of interest are maps on genuine tensor product spaces. The bicategory $\TFdHilb$ does admit a monoidal product which restricts to the ordinary tensor product of SSFMs on $\End(\C)$, but the corresponding diagrams become three-dimensional, see for example \cite[Equation 60]{verdon_covariant_2024}. To avoid complicated typesetting, we draw the additional Hilbert space wires in the same plane as the quantum set structure, and keep in mind that it should formally live in a separate plane parallel to it. In the case of $M_n$, this separation is not necessary, and ignoring the shading immediately yields a proof of this special case. We refrain from formally introducing the bicategorical setting here and instead refer to the expositional treatment in \cite{verdon_covariant_2024} and \cite{spitzer_unification_2026}.

  \begin{proposition}\label{prop:qcolourhoms}
  There is a one-to-one correspondence between quantum homomorphisms $G \to_\Hilb K_k$ and quantum $k$-colourings of $G$.
\end{proposition}
\begin{proof}
  The conditions of \cref{def:colouring} can be nicely expressed graphically. Note that as a finite-dimensional von Neumann algebra, $\mathcal{N}$ is isomorphic to a unital subalgebra of $B(\Hilb)$ for some finite-dimensional Hilbert space $\Hilb$. In particular, any choice of projectors witnessing a quantum $k$-colouring can be seen as projections in this larger algebra while leaving the conditions invariant. It follows that we may assume without loss of generality that $\mathcal{N} = \Hilb \otimes \Hilb^*$. Further recalling that $S = \img \pproj{E(G)}$ and unvectorising shows that $p_1, \dots, p_k \in \mathcal{N} \otimes V(G)$ is a quantum colouring if and only if the following diagrammatic equation holds.
  \begin{equation}\label{eq:colourcond}
    \input{./diagrams/colouring-cond.tikz} \quad=\quad 0
  \end{equation}
  Now by \cref{lem:algelemmapiso} there is a one-to-one correspondence between sets $\{p_1, \dots, p_k\} \subset \mathcal{N} \otimes V(G)$ of mutually orthogonal projections summing to the identity and real multiplicative unital maps $\psi \colon \C^k \otimes \Hilb \to \Hilb \otimes V(G)$. The dagger functor then witnesses another one-to-one correspondence between such maps and real comultiplicative counital maps $\varphi \colon \Hilb \otimes X \to \C^k \otimes \Hilb$, which are precisely quantum functions $\varphi \colon X \to_\Hilb \C^k$.

  Now the condition that $\varphi$ is a graph homomorphism from $G$ to $K_k$ is 
  \begin{equation*}
    \input{./diagrams/kn-hom-cond.tikz}
  \end{equation*}
  which is equivalent to 
  \begin{equation}\label{eq:homcondequiv}
    \input{./diagrams/kn-hom-cond-equiv.tikz}.
  \end{equation}
  On the other hand, plugging in the definition of $p_s$ in terms of $\psi = \varphi\adjoint$ into \cref{eq:colourcond} and bending down the top-right wire yields

  \begin{equation*}
    \input{./diagrams/colouring-cond-rewr.tikz} \enspace\quad=\enspace \input{./diagrams/colouring-cond-rewr-2.tikz}
  \end{equation*}
  where we used that
  \begin{equation*}
    \input{./diagrams/opspace-proj-def.tikz}
  \end{equation*}
  as was shown in \cite[Section 3.1]{spitzer_unification_2026}.

  Now the last diagram is precisely the one in \cref{eq:homcondequiv}, coevaluated at $s \otimes s$. Consequently, if $\varphi$ is a quantum homomorphism $G \to_\Hilb K_k$ then it is equal to zero and the $p_s$ form a quantum colouring. Conversely, if it is equal to zero, then the map itself is zero since it is always zero at $s \otimes t$ for $s \neq t$. It follows that \cref{eq:homcondequiv} holds and hence $\varphi$ is a quantum homomorphism $G \to_\Hilb K_k$.
\end{proof}

We may thus conclude with the following statement about games.

\begin{corollary}
  There is a one-to-one correspondence between perfect correlations for the colouring game $\Lambda_{\chi, G, k}$ arising from quantum-tensor strategies with respect to a cup state and quantum $k$-colourings of $G$.
\end{corollary}

  \section{Conclusion}\label{sec:conclusion}
  In this work, we have taken a deep dive into Goldberg's framework for non-local games with quantum questions and quantum answers. We have identified a subclass of quantum games---parallelisable games---that contains many games of interest and is particularly amenable to study. Our \cref{thm:qcorsgiveqpstrats} shows that perfect correlations for these games impose strong constraints on the strategies that realise them. Building on this result, we were able to close a gap in the characterisation of the homomorphism game, showing that perfect quantum strategies correspond to quantum homomorphisms in the sense of \cite{musto_compositional_2018}. We then introduced and studied derivatives of the homomorphism game: the subgraph game, the strong homomorphism game, and the induced subgraph game. We found that they arise either by adding natural constraints to the rule function or by composing games via the commuting product. We also proposed a definition of an isomorphism game mirroring the classical definition of \cite{atserias_quantum_2019}, and studied the colouring game as a special case of the homomorphism game $\Lambda_{G \to H}$ for $H = K_k$.

An interesting observation is that we have worked almost exclusively in the diagrammatic formalism of $\dagger$-SSFMs in $\dagger$-compact (additive) categories. This means that the results translate immediately to other such categories beyond $\FdHilb$. An example would be the representation categories of quantum groups, which would result in a covariant theory of quantum games analogous to \cite{verdon_covariant_2024}.

The reader might wonder why we did not consider the quantum clique and quantum independent set games as special cases of the homomorphism game $\Lambda_{G \to H}$ for $G = K_n$. The short answer is that there do not exist any homomorphisms in the sense of \cite{musto_compositional_2018} from a classical graph to a non-classical graph, so there is no hope of recovering the notions of cliques and independent sets of quantum graphs introduced in \cite{weaver_quantum_2017} or \cite{spitzer_unification_2026}. There do exist such homomorphisms in the sense of Stahlke \cite{stahlke_quantum_2016}, which are essentially a ``mixed'' version of our ``pure'' homomorphisms.  Interestingly, it is this notion of homomorphism that Brannan, Ganesan, and Harris \cite{brannan_quantumclassical_2022} use to characterise the winning strategies of their quantum-to-classical homomorphism game and their resulting notion of the (quantum) chromatic number. Contrary to cliques and independent sets, we have seen in \cref{prop:qcolourhoms} that restricting to pure homomorphisms does not change the classical-, or the quantum chromatic number. It would be interesting to investigate more closely why mixedness is an advantage in one setting but not in the other.

A question that remains concerns the isomorphism game $\Lambda_{G \cong H}$. We have shown that its perfect deterministic strategies correspond to classical isomorphisms between $G$ and $H$. However, we left open whether perfect correlations arising from quantum tensor strategies correspond to quantum isomorphisms. The proof technique we employed for the other games falls short: \cref{thm:qcorsgiveqpstrats} does not apply since $\Lambda_{G \cong H}$ is not parallelisable.

  \medskip

  \paragraph{Acknowledgements.} The author acknowledges support from the CNRS 80Prime grant ``QuantGraphe''.

  \paragraph{AI Statement.} \cref{prop:homqcorsgiveqhoms} was initially proved by an LLM using operator-algebraic tools. The proof contained the idea of considering the ``correlation state'' $\corstate_\Lambda$, which the author then adapted to prove the more general \cref{thm:qcorsgiveqpstrats}. Furthermore, discussions with an LLM took place to arrive at the characterisation of \cref{prop:nicegameschar}. The author takes full responsibility for both proofs. No AI was used for the remaining results. No AI was used in the preparation of the manuscript. 

  \printbibliography

\end{document}